\documentclass[a4paper, 11pt]{article}
\usepackage{amsmath,amssymb,esint,amscd,xspace,fancyhdr,color,authblk,srcltx,fontenc,bbm}
\usepackage{hyperref}
\usepackage{cite}

\newtheorem{theorem}{Theorem}[section]

\newtheorem{definition}[theorem]{Definition}
\newtheorem{lemma}[theorem]{Lemma}

\newtheorem{remark}[theorem]{Remark}
\newenvironment{proof}[1][Proof]{\textbf{#1.} }{\hfill\rule{0.5em}{0.5em}}
{\catcode`\@=11\global\let\AddToReset=\@addtoreset
\AddToReset{equation}{section}

\AddToReset{theorem}{section}

\linespread{1}

\title{\textsc{Elliptic systems with variable $p(x)$-growth and complex coefficients: existence, uniqueness and global Calder\'on-Zygmund estimates}}

\author{Van-Chuong Quach\thanks{$^1$Department of Mathematics and Physics, University of Information Technology, Ho Chi Minh City, Vietnam; $^2$Vietnam National University, Ho Chi Minh City, Vietnam;  \texttt{chuongqv@uit.edu.vn}}; Thanh-Nhan Nguyen\thanks{Group of Analysis and Applied Mathematics, Department of Mathematics, Ho Chi Minh City University of Education, Ho Chi Minh city, Vietnam; \texttt{nhannt@hcmue.edu.vn}}; Minh-Phuong Tran\footnote{Corresponding author} \thanks{Applied Analysis Research Group, Faculty of Mathematics and Statistics, Ton Duc Thang University, Ho Chi Minh city, Vietnam; \texttt{tranminhphuong@tdtu.edu.vn}}}

\date{\today}

\begin{document}

\maketitle
\begin{abstract}
We study a class of elliptic systems with complex coefficients of bounded mean oscillation (BMO) type and variable $p(x)$-growth. The complex-valued structure of the coefficients poses substantial difficulties for establishing existence, uniqueness, and gradient regularity, particularly when developing monotonicity arguments and comparison techniques in the variable-exponent setting. We first establish the existence and uniqueness of weak solutions in the corresponding variable-exponent Sobolev spaces, thereby extending the existing $p$-growth theory for elliptic systems with complex coefficients. We then derive global Calder\'on-Zygmund-type estimates for weak solutions, showing that, for every doubling increasing function $\mathcal{H}$, the fractional maximal function of $|\mathrm{D}\mathbf{u}|^{p(x)}$ is controlled in a general Orlicz-type modular sense by that of the prescribed data, under suitable and natural regularity assumptions on the domain and the coefficients.

\medskip

\noindent \textbf{Keywords.} Elliptic systems; $p(x)$-Laplacian; Complex coefficients;    Existence and Uniqueness; Calder\'on-Zygmund estimates; Reifenberg flat domain.

\medskip

\noindent  \textbf{2020 Mathematics Subject Classification.} 35D30, 35J92, 32W50, 35B65, 46E30.

\end{abstract}
\maketitle

\tableofcontents
\section{Objective and main results}
\label{sec:intro}

In this paper, we investigate weak solutions to a class of possibly degenerate elliptic systems with variable $p(x)$-growth and complex-valued coefficients. As a prototypical model for our analysis, we consider the following system:
\begin{align}\label{eq-main}
-\mathrm{div}\left({\alpha}(x)\mathbb{A}_{p(\cdot)}^{\mu}(x,\mathrm{D}\mathbf{u})\right) = -\mathrm{div}\left(|\mathbf{F}|^{p(x)-2}\mathbf{F}\right)  \mbox{ in } \Omega,
\end{align}
subject to the nonhomogeneous Dirichlet boundary condition  $\mathbf{u} = \mathbf{g}$ on $\partial\Omega$. Here, we assume that $\Omega \subset \mathbb{R}^n$ is an open bounded set with $n \ge 2$; and prescribed data $\mathbf{F}\in L^{p(\cdot)}(\Omega;\mathbb{C}^{N\times n})$, $\mathbf{g}\in W^{1,p(\cdot)}(\Omega;\mathbb{C}^{N})$, where $N\ge1$ (see Section~\ref{sec:pre} for relevant definitions). The variable exponent $p: \Omega \to \mathbb{R}^+$ is measurable and satisfies the basic assumptions
\begin{align}\label{eq:pMm}
1 < p_m \le p(\cdot) \le p_M < \infty,
\end{align}
where $p_m := \inf_{x \in \Omega} p(x)$ and $p_M := \sup_{x \in \Omega} p(x)$. Moreover, the principal coefficient ${\alpha}: \Omega \to \mathbb{C}$ is assumed to be bounded and measurable, while the structural operator associated with the $p(x)$-growth is defined by  
\begin{align}\label{def-Vps}
\mathbb{A}_{p(\cdot)}^{\mu}(x,\eta) = (\mu^2 + |\eta|^{2})^{\frac{p(x)-2}{2}}\eta, \quad x \in \Omega, \, \eta \in \mathbb{C}^{N\times n}, 
\end{align}
where the parameter $\mu \in [0,1]$ distinguishes  the non-degenerate case ($\mu >0$) from the degenerate case ($\mu =0$). In the particular case $\mu=0$, when $p(\cdot) \equiv p$ and ${\alpha} \equiv 1$, the operator on the left-hand side reduces to the classical $p$-Laplacian.

The extension from constant $p$-growth to variable-exponent $p(x)$-growth is naturally motivated by a variety of applications arising in the modeling of electrorheological or thermorheological fluids (often referred to as ``smart'' fluids) and other nonhomogeneous materials. In such models, the material response may vary across the domain, naturally leading to a growth exponent that depends on the spatial variable. This feature has motivated an extensive line of research on problems with variable exponents and, more generally, on functionals and operators with nonstandard growth.  We refer the reader to~\cite{RR1996, Ruzicka2000, AM2001} for the physical derivation of these models, as well as to~\cite{DHHR2011, CF2013} for the analysis of Lebesgue and Sobolev spaces with variable exponent. In a different context, variable exponent spaces also find applications in image reconstruction and denoising, where the exponent $p(x)$ can be adapted to the local smoothness, edge information, and noise level of the image; see, e.g.,~\cite{CLR2006, LLP2010}. 

From a mathematical standpoint, the $p(x)$-Laplacian system falls within the more general class of problems with $(p,q)$-growth, whose theory dates back to the pioneering works of Marcellini~\cite{Marcellini1989, Marcellini1991} in the late 1980s. A distinctive feature of this class is its nonuniform ellipticity, which can be characterized through the pointwise (and nonlocal) ellipticity ratios introduced in~\cite{DM2021}. This structure has contributed to increasing interest in problems with both $p(x)$- and $(p,q)$-growth, particularly in the study of regularity and qualitative properties of nonlinear elliptic equations over the past few decades. The literature on models with variable exponents is therefore too vast, we have not attempted to list  all existing literature but refer the readers to selected works~\cite{AM2005, DHHR2011, Diening2004, Hasto2005, DR2003, CF2013, BY2017, Ok2016, MP2020}, and the references therein.

To the best of our knowledge, the existence and regularity theory for nonlinear equations with complex-valued coefficients remains far less developed than that for real-valued equations. When ${\alpha}$ is complex-valued, the standard coercivity condition for the differential operator, typically formulated in terms of its real part, may no longer be directly applicable.  Moreover, the monotonicity of the associated operator, and consequently the well-posedness of the corresponding Dirichlet problem, will depend on a structural relation between $\mathtt{Re}({\alpha})$ and $\mathtt{Im}({\alpha})$. Indeed, even in the linear case $p=2$, Maz'ya, Nazarov, and Plamenevskii~\cite{MNP1982} constructed explicit examples showing that weak solutions to elliptic equations with a constant complex coefficient matrix may fail to be bounded or continuous. Motivated by this observation, the study of elliptic operators with complex-valued coefficients has been carried out through a series of works by Dindo\v{s}, Pipher, and their collaborators. In~\cite{DP2019}, the authors developed a regularity theory for second-order elliptic operators with complex coefficients and established solvability of the corresponding $L^p$ Dirichlet boundary value problem on Lipschitz domains, under a suitable structural condition relating the real and imaginary parts of the coefficient matrix. This result was subsequently extended by Dindo\v{s}, Hwang, and Mitrea~\cite{DHM2021} from scalar equations to systems with rough complex-valued coefficients. These interesting works on well-posedness theory in the linear setting naturally motivate extending the analysis to nonlinear systems. 

The nonlinear counterpart of this theory has only very recently begun to receive attention. A notable contribution in this direction is due to Kim and Vestberg~\cite{KV25}, who studied $p$-Laplace systems with complex-valued coefficients with a constant exponent $p \in(1,\infty)$. Their analysis is based on the structural assumption, where the complex-valued map ${\alpha}$ is decomposed into its real and imaginary parts, and there exist $0<\nu<L<\infty$ such that
\begin{align}\label{eq:cona_KV}
\begin{cases}
\mathtt{Re}({\alpha}(x)) - \displaystyle{\frac{c_2}{c_1}}|\mathtt{Im}({\alpha}(x))| >\nu; \\
\mathtt{Re}({\alpha}(x)) + |\mathtt{Im}({\alpha}(x))| < L,
\end{cases}
\end{align}
for almost every $x \in \Omega$, with constants $c_2>c_1>0$ arising from the monotonicity properties of the real-valued $p$-Laplace operator (see~\cite[Lemmas~4.2, 4.3]{KV25}). Under these conditions, the authors established existence and
uniqueness of weak solutions to the associated Dirichlet problem via monotone operator theory. Moreover, they also derived a Schauder-type estimate ensuring local H\"older continuity of the gradient when the coefficient ${\alpha}$ and the source term are H\"older continuous. 

More recently, in our study~\cite{CNP-27}, we investigated the same class of $p$-Laplace systems with complex-valued coefficients, working under a less restrictive structural condition than the strong accretivity condition considered in~\eqref{eq:cona_KV}.  Specifically, in place of the constant $c_2/c_1$ appearing in~\eqref{eq:cona_KV}, we required
 \begin{align}\label{new-cond-NP} 
\mathtt{Re}({\alpha}(x)) - \sqrt{\left(\frac{c_2}{c_1}\right)^2-1} \ |\mathtt{Im}({\alpha}(x))| \ge \gamma_0, 
\end{align}
for almost every $x\in\Omega$ and some $\gamma_0>0$. It is worth emphasizing the precise sense in which condition~\eqref{new-cond-NP} improves upon~\eqref{eq:cona_KV}. Since $c_0 :=\sqrt{(c_2/c_1)^2-1} < c_2/c_1$, condition~\eqref{new-cond-NP} allows for a larger admissible range of $\mathtt{Im}({\alpha})$ relative to the real part $\mathtt{Re}({\alpha})$, for the same pair of structural constants $c_1,c_2$. Geometrically, this condition can be interpreted as restricting the values of ${\alpha}$ to a sectorial region of the complex plane around the positive real axis, whose aperture is determined by $c_0$. This sectorial constraint provides the control on the imaginary part of ${\alpha}$ that is required to preserve the monotonicity of the differential operator on the left-hand side; closely related to the dissipativity condition in the sense of Cialdea and Maz'ya~\cite{CM2005}. As such, it offers a natural and less restrictive structural framework for the analysis of elliptic systems with complex coefficients. Under this improved structural assumption, we established a global Calder\'on-Zygmund-type gradient estimate for weak solutions, imposing a sufficiently small bounded mean oscillation (BMO) seminorm of ${\alpha}$ and Reifenberg flatness of the domain. 

The works~\cite{KV25, CNP-27} established existence and regularity results for $p$-Laplacian systems with complex-valued coefficients only in the case of a constant exponent $p$. In this paper, we take a further step in this line of research by studying the corresponding variable-exponent $p(x)$-Laplacian systems~\eqref{eq-main}. Notably, in this setting, due to the structural difficulties arising from the complex-valued coefficient ${\alpha}$ together with the nonstandard growth, the existence theory for weak solutions is far from a trivial extension and must therefore be revisited. To this end, we develop the Minty-Browder-type argument for monotone operators adapted to the variable-exponent setting and establish the existence and uniqueness of weak solutions in the corresponding Sobolev spaces under suitable and natural regularity assumptions on $p(\cdot)$. Building on this well-posedness theory, we also establish global Calder\'on-Zygmund-type estimates in the spirit of~\cite{CNP-27}. These estimates provide quantitative higher integrability of the gradient in terms of the integrability of the datum $\mathbf{F}$ and, in particular, extend the corresponding regularity results from the constant-exponent setting to the variable-exponent case.\\

\noindent
\textbf{1.1. Main assumptions}. We now specify the precise structural assumptions imposed on the data and coefficients in problem~\eqref{eq-main}.\\
\fbox{\textit{Assumption on variable exponent.}} The function $p: \Omega \to \mathbb{R}^+$ satisfies~\eqref{eq:pMm} as well as the \emph{log-H\"older continuity} condition in $\Omega$ in the sense that there exist a non-decreasing continuous modulus $\omega : [0,\infty) \rightarrow [0,\infty)$, $\omega(0) = 0$, a number $r_0 \in (0, 1)$, and a constant $\kappa>0$ such that
\begin{align}\label{eq-log-holder}
|p(x) - p(x')| \le \omega(|x - x'|), \quad \text{for every } x, x' \in \Omega,
\end{align}
and
\begin{align}\label{eq-kappa}
\sup_{0 < r \le r_0} \omega(r) \ln\left(\frac{1}{r}\right) \le \kappa.
\end{align}
This assumption allows us to control the local oscillation of the exponent $p(\cdot)$. Note that it is weaker than H\"older continuity, for which one has $\omega(r)\lesssim r^{\theta}$ for some $\theta \in (0,1]$, and hence $\omega(r)\ln(1/r)\to0$ as $r \to 0^+$. Moreover, the log-H\"older condition enables us to compare the variable exponent with a constant exponent on small balls. Such a condition is standard in the analysis of variable-exponent spaces and plays a crucial role in controlling the spatial variability of the growth rate in the operator $\mathbb{A}_{p(\cdot)}^\mu$, particularly in our regularity estimates below.\\[5pt]
\fbox{\textit{Assumption on domain $\Omega$.}} Since we aim to establish global gradient estimates, we work under a minimal geometric requirement on $\partial\Omega$, namely, that $\Omega$ is $(\epsilon_0,r_0)$-Reifenberg flat for some $r_0>0$ and a
sufficiently small $\epsilon_0\in(0,1)$. More precisely, at every
boundary point $x_0\in\partial\Omega$ and every scale
$0<r<(1-\epsilon_0)r_0$, there exists a coordinate system
$\{\xi_1,\xi_2,\dots,\xi_n\}$, with new origin $\mathbf{0}\in\Omega$, such that
\begin{align*}
x_0 = \left(0,0,\dots,0,-\epsilon_0^{\prime} r\right), \mbox{ and } B_r(\mathbf{0})\cap\left\{\xi_n>-2\epsilon_0^{\prime} r\right\} \supset \Omega \cap B_r(\mathbf{0}) \supset \big[B_r(\mathbf{0})\big]^+,
\end{align*}
where, $\epsilon_0^{\prime} := \frac{\epsilon_0}{1-\epsilon_0}$ and $\big[B_r(\mathbf{0})\big]^+ := B_r(\mathbf{0})\cap\{\xi_n>0\}$. Here, for brevity, we write $\{\xi_n>c\}$ in place of $\{\xi=(\xi_1,\xi_2,\dots,\xi_n) \in \mathbb{R}^n: \, \xi_n> c\}$ for any $c \in \mathbb{R}$. It is worth pointing out that a Reifenberg flat domain is a natural generalization of  Lipschitz domains with a sufficiently small Lipschitz constant, where its boundary need not be smooth, but is required to be well approximated by a hyperplane at every boundary point and at every scale. The use of Reifenberg flatness goes back to the works of Byun and Wang~\cite{BW2004, BW2008}, and has since become a standard geometric framework for obtaining global estimates under minimal boundary regularity.\\[5pt]
\fbox{\textit{Elliptic and accretive structure of the coefficient ${\alpha}$.}} Corresponding to the standard ellipticity and growth conditions imposed on the differential operator on the left-hand side, modeled on the real-valued counterpart, it requires $\mathtt{Re}({\alpha})$ to be uniformly bounded, namely,
\begin{align}\label{elip-cond}
\gamma_1 \le \mathtt{Re}({\alpha}(x)) \le \gamma_2, \mbox{ for a.e. } x \in \Omega,
\end{align}
where $\gamma_1, \gamma_2$ are positive constants. In addition, ${\alpha}:\Omega\to\mathbb{C}$ satisfies the sectorial accretivity condition~\eqref{new-cond}. As discussed above, this sectorial-type condition has a natural geometric interpretation: ${\alpha}(x)$ takes values in a sectorial region of the complex plane around the positive real axis. The precise value of the sectorial constant $c_0$, determined by the structural constants $c_1, c_2$ and depending only on $n$, $N$, $p_m$, and $p_M$, will be clarified in the proof of Theorem~\ref{theo-exist} below. \\[5pt]
\fbox{\textit{Bounded mean oscillation (BMO) assumption on ${\alpha}$.}} To establish the desired Calder\'on-Zygmund gradient estimates for solutions, we further assume that the coefficient ${\alpha}$ has a sufficiently small BMO seminorm at the same scale $r_0>0$ as in the Reifenberg flatness condition above: there exists a constant $d_{\mathrm{BMO}}>0$, depending
only on $N,n,\gamma_1,\gamma_2,p_m, p_M$, such that
\begin{align}\label{eq:BMO}
[{\alpha}]^{r_0}_{\mathrm{BMO}} \le d_{\mathrm{BMO}},
\end{align}
where the BMO seminorm of ${\alpha}$ is defined by
\begin{align}\notag
[{\alpha}]^{r_0}_{\mathrm{BMO}} := \sup_{y\in\mathbb{R}^n,\, 0<\xi\le r_0} \left(\fint_{B_\xi(y)\cap\Omega} |{\alpha}(x) - ({\alpha})_{B_\xi(y)\cap \Omega}|\,dx\right).
\end{align}
Here, $({\alpha})_{B_\xi(y)\cap \Omega}$ stands for the integral average of ${\alpha}$ over $B_\xi(y)\cap\Omega$, as in~\eqref{def-fint}.\\
\fbox{\textit{The unified structural  assumption.}} In the present paper, for the global Calder\'on-Zygmund estimates, to avoid unnecessary complexity in the parameters, we collect the preceding structural and geometric assumptions into a single unified hypothesis, referred to as assumption~$(\mathtt{AH})$. We say that $(\mathtt{AH})$ holds if there exist positive and sufficiently small constants $$d_{\mathrm{BMO}} = d_{\mathrm{BMO}}(\texttt{data}), \ \kappa = \kappa(\texttt{data}), \ \epsilon_0 = \epsilon_0(\texttt{data})>0,$$ 
and a radius $0<r_0<\mathrm{diam}(\Omega)$ such that the following statements are satisfied: (i)~$p$ satisfies the log-H\"older condition~\eqref{eq-log-holder}-\eqref{eq-kappa} with the pair $(\kappa,r_0)$; (ii)~$\Omega$ is $(\epsilon_0,r_0)$-Reifenberg flat; (iii)~$\alpha$ has small BMO seminorm in the sense of~\eqref{eq:BMO}, with the pair $(d_{\mathrm{BMO}},r_0)$. Here and in what follows, $\mathtt{data}$ denotes the collection of basic parameters intervening in our problem, specified in~\eqref{eq:data}. \\

\noindent
\textbf{1.2. Principal results of this paper.} With the above assumptions in place, we shall state our main results in this paper. The first one concerns the existence of a solution to~\eqref{eq-main} in the weak sense, which we define as follows. 

\begin{definition}\label{def-weak-sol}
A function $\mathbf{u} \in \mathbf{g} + W^{1,p(\cdot)}_0(\Omega; \mathbb{C}^N)$ is called a weak solution of~\eqref{eq-main} provided that it satisfies the integral identity
\begin{align}\label{weak-solution}
\int_{\Omega} {\alpha}(x) \langle \mathbb{A}_{p(\cdot)}^{\mu}(x,\mathrm{D}\mathbf{u}), \mathrm{D}\boldsymbol{\varphi} \rangle  dx
= \int_{\Omega} \langle |\mathbf{F}|^{p(x)-2}\mathbf{F} , \mathrm{D}\boldsymbol{\varphi} \rangle  dx
\end{align}
for every test function $\boldsymbol{\varphi} \in W^{1,p(\cdot)}_0(\Omega;\mathbb{C}^{N})$.
\end{definition}

Here, $\langle \cdot, \cdot \rangle$ denotes the complex inner product of vectors or matrices (see Section~\ref{sec:pre} for the definitions), and $W^{1,p(\cdot)}_0(\Omega;\mathbb{C}^{N})$ denotes the variable-exponent Sobolev space, whose precise definition is recalled in the next section. Our first main result establishes the existence and uniqueness of weak solutions and provides a global energy estimate.

\begin{theorem}\label{theo-exist}
Assume that $p$ satisfies~\eqref{eq:pMm} and is log-H\"older continuous, and let $\mu\in[0,1]$. Let $\mathbf{F}\in L^{p(\cdot)}(\Omega;\mathbb{C}^{N\times n})$, $\mathbf{g}\in W^{1,p(\cdot)}(\Omega;\mathbb{C}^{N})$, and ${\alpha}: \Omega \to \mathbb{C}$ be a complex-valued function satisfying condition~\eqref{elip-cond}. Then, there exists a constant $c_0 = c_0(n,N,p_M,p_m)>0$ such that if
\begin{align}\label{new-cond}
\mathtt{Re}({\alpha}(x))-c_0|\mathtt{Im}({\alpha}(x))| \ge \gamma_0, \ \text{ for a.e. } x \in \Omega,
\end{align}
for some $\gamma_0 \in (0,\gamma_2]$, then the problem~\eqref{eq-main} admits a unique weak solution $\mathbf{u}\in\mathbf{g}+W^{1,p(\cdot)}_0(\Omega;\mathbb{C}^{N})$. Moreover, there exists a constant $C(\mathtt{data})>0$, depending only on the structural data, such that
\begin{align}\label{eq-global}
\int_{\Omega}|\mathrm{D}\mathbf{u}|^{p(x)} dx \le C(\mathtt{data}) \int_{\Omega} \left(|\mathbf{F}|^{p(x)} + |\mathrm{D}\mathbf{g}|^{p(x)} + 1\right) dx.
\end{align}
\end{theorem}

Theorem~\ref{theo-exist} extends the existence and uniqueness result of~\cite{KV25} to the variable-exponent setting, under the weaker condition~\eqref{new-cond-NP} introduced in~\cite{CNP-27}. The main idea of the proof, which relies on an argument in the spirit of the Minty-Browder theorem, is presented in Section~\ref{sec:exist}. The second result of this paper deals with a global Calder\'on-Zygmund estimate for such a weak solution, which reads as follows.

\begin{theorem}[Global Calder\'on-Zygmund estimate]\label{theo-CZ-Lp}
Assume that $p$ satisfies~\eqref{eq:pMm}, and let $\mu\in[0,1]$. Let $\mathbf{u} \in \mathbf{g} + W_0^{1,p(\cdot)}(\Omega;\mathbb{C}^{N})$ be a weak solution to~\eqref{eq-main} under assumptions of Theorem~\ref{theo-exist}. Then, for every $\gamma>1$, if assumption $(\mathtt{AH})$ satisfies then the following quantitative estimate holds:
\begin{align}\label{CZ-Lp}
\int_{\Omega} |\mathrm{D}\mathbf{u}|^{\gamma p(x)} dx \le C(\gamma,\mathtt{data}) \left[\int_{\Omega}\big(|\mathbf{F}|^{\gamma p(x)} + |\mathrm{D}\mathbf{g}|^{\gamma p(x)}\big)dx  + 1\right].
\end{align}
\end{theorem}

Beyond their interest as extensions of classical Calder\'on-Zygmund theory to non-standard growth and to the complex-valued setting, this result is a key tool for the regularity analysis of the nonlinear systems with complex-valued coefficients arising in the aforementioned fluid-mechanical problems. To the best of our knowledge, it yields a new quantitative Calder\'on-Zygmund-type bound for such systems, accommodating both variable-exponent growth and a broad class of generalized function spaces. More precisely, by establishing a decay estimate for the relevant level sets, from which we derive the desired regularity, transferring the integrability properties of the data to the gradient $\mathrm{D}\mathbf{u}$ of the solution.

The next theorem establishes a global gradient estimate for weak solutions to~\eqref{eq-main} in terms of the fractional maximal function $\mathbf{M}_\beta$ (with $\beta \in [0,n)$), defined for $f \in L^1_{\mathrm{loc}}(\mathbb{R}^n;\mathbb{R})$ and $y \in \mathbb{R}^n$ by
\begin{align}\label{Mbeta}
\mathbf{M}_\beta (f)(y) = \sup_{\rho>0}{\left(\rho^{\beta} \fint_{B_\rho(y)} |f(x)| dx\right)}, 
\end{align}
where functions defined only on $\Omega$ are extended by zero to $\mathbb{R}^n$.

\begin{theorem}\label{theo-CZ-Orlicz}
Let $\mu\in [0,1]$, $\beta \in[0,n)$ and assume that $p$ satisfies~\eqref{eq:pMm}. Let $\mathbf{u} \in \mathbf{g} + W_0^{1,p(\cdot)}(\Omega;\mathbb{C}^{N})$ be a weak solution to~\eqref{eq-main} under assumptions of Theorem~\ref{theo-exist} and a function $\mathcal{H}:[0,\infty) \to [0,\infty)$ be a strictly increasing and continuous function satisfying the following conditions:
\begin{align}\label{Phi-cond}
\mathcal{H}(0)=0, \ \lim_{\tau \to \infty} \mathcal{H}(\tau) = \infty, \ \mbox{ and } \ \mathcal{H}(2\tau) \le c_\mathcal{H} \mathcal{H}(\tau), \quad \tau \ge 0,
\end{align}
for some constant $c_\mathcal{H} > 1$. Then, if assumption $(\mathtt{AH})$ satisfies then the following quantitative estimate holds:
\begin{align}\label{CZ-Mbeta-ineq}
\int_{\Omega} \mathcal{H}\left(\mathbf{M}_{\beta}\big(|\mathrm{D}\mathbf{u}|^{p(x)}\big)\right)dx \le C\big(\beta,c_\mathcal{H},\mathtt{data}\big) \left[\int_{\Omega} \mathcal{H}\left(\mathbf{M}_{\beta}\big(|\mathbf{F}|^{p(x)} + |\mathrm{D}\mathbf{g}|^{p(x)}\big)\right)dx  + 1\right].
\end{align}
\end{theorem}

Theorem~\ref{theo-CZ-Orlicz} appears to be new, at least for systems with complex-valued coefficients, even in the constant-exponent case. For real-valued problems with $p(\cdot)$-growth, the estimates of this type are available in the literature; however, the complex-valued setting presents additional analytical difficulties, as the standard monotonicity and comparison arguments cannot be applied directly and require suitable adaptations. A further feature of~\eqref{CZ-Mbeta-ineq} is its unified result in terms of the fractional maximal operator $\mathbf{M}_\beta$ and a general increasing function $\mathcal{H}$ satisfying only the doubling condition~\eqref{Phi-cond}. By choosing $\mathcal{H}$ appropriately, one recovers the estimates in Lebesgue, Orlicz, Morrey-type, and related spaces for $|\mathrm{D}\mathbf{u}|^{p(\cdot)}$. In addition, the structural assumptions on the data are minimal: the coefficient ${\alpha}$ is only required to have a sufficiently small BMO seminorm, the exponent $p(\cdot)$ is log-H\"older continuous, and the domain $\Omega$ is Reifenberg flat, rather than having a smooth boundary.\\

\noindent
\textbf{1.3. Main difficulties and strategy of the proof.} We shall highlight the main difficulties arising in our analysis and describe the key ideas used to overcome them. We then provide a brief sketch of the proofs of the main theorems. 

The existence theory for problem~\eqref{eq-main} involves two closely related difficulties. The first stems from the transition from constant to variable growth, which requires an existence argument adapted to the variable-exponent Sobolev setting. For systems with real-valued coefficients, the theory with variable exponents is by now well developed, and the standard technique is to impose a log-H\"older continuity condition on $p(\cdot)$. It is therefore natural to ask whether the same condition suffices when the coefficient is complex-valued. The second concerns the structural assumptions on the complex-valued coefficient $\alpha(\cdot)$. As discussed in~\cite{CNP-27}, for $p$-Laplace systems, condition~\eqref{new-cond-NP} is, to the best of our knowledge, the weakest assumption in the literature that guarantees the existence of solutions. The central question is therefore whether its variable-exponent counterpart, coupled with the condition on $p(\cdot)$, remains sufficient to establish existence, or whether the interaction between variable growth and complex-valued coefficients requires additional assumptions on $\alpha(\cdot)$.

Our first main result affirms that the log-H\"older continuity assumption on $p(\cdot)$, together with condition~\eqref{new-cond} on $\alpha(\cdot)$, is indeed sufficient to guarantee the existence of weak solutions to~\eqref{eq-main}; see Theorem~\ref{theo-exist}. The proof combines a Galerkin approximation scheme with a Minty-Browder-type argument adapted to the complex-valued setting; see Lemma~\ref{l_exist}.  The key point is to establish the monotonicity of the operator $\alpha(\cdot)\mathbb{A}_{p(\cdot)}^{\mu}$ with respect to the real part of the duality pairing. In the complex-valued setting, the imaginary part of $\alpha(\cdot)$ gives rise to a term with no definite sign, and must therefore be controlled by the positive contribution of $\operatorname{Re}\alpha(\cdot)$. Condition~\eqref{new-cond} provides precisely this control, thus allowing us to recover the monotonicity needed for the existence argument. Moreover, it is consistent with the constant-exponent case, to which it reduces when $p(\cdot)\equiv p$. The motivation behind~\eqref{new-cond} is explained in detail in Step~1 of the proof of Theorem~\ref{theo-exist}.

To establish Calder\'on-Zygmund estimates for system~\eqref{eq-main}, a further difficulty is to construct a suitable complex-valued comparison map whose gradient enjoys higher integrability and to control its difference from $\mathrm{D}\mathbf{u}$. The unified assumption $(\mathtt{AH})$, stated in Theorems~\ref{theo-CZ-Lp} and~\ref{theo-CZ-Orlicz}, is imposed for this purpose. Our proof follows the approach developed in~\cite{NP-20, PNJFA, AM2007} for elliptic equations in the real-valued setting, which we adapt to systems with complex-valued coefficients. The key ingredient in the proofs of Theorems~\ref{theo-CZ-Lp} and~\ref{theo-CZ-Orlicz} is a local level-set estimate (Theorem~\ref{theo-LV}) that controls the distribution of the gradient $|\mathrm{D}\mathbf{u}|^{p(\cdot)}$ locally by those of the data, through the fractional maximal operators $\mathbf{M}_\beta$. The proof proceeds in several steps. A further difficulty in the complex-valued setting is to control the interaction between $\mathtt{Re}{(\alpha)}$ and $\mathtt{Im}{(\alpha)}$, where condition~\eqref{new-cond} provides the monotonicity needed to derive the comparison estimates underlying the level-set argument. 

The proof follows a standard scheme, and we shall sketch the main steps for the reader's convenience. We first establish higher integrability of the gradient, which is needed to carry out the subsequent comparison arguments. Under the log-H\"older continuity assumption on $p(\cdot)$, a Caccioppoli-type inequality and Sobolev-Poincar\'e inequality in variable exponent spaces yield higher integrability of $\mathrm{D}\mathbf{u}$, to which Gehring's lemma applies. On sufficiently small balls, we next derive a two-step comparison strategy both in the interior and near the boundary of Reifenberg flat domains: first a homogeneous problem, and then a problem with frozen exponent and frozen coefficients. These estimates, under the smallness of the BMO oscillation of ${\alpha}$, the log-H\"older continuity of $p(\cdot)$, and the Reifenberg flatness of $\Omega$, quantify the local approximation of $\mathrm{D}\mathbf{u}$ by the gradient of reference solutions. Combining the final comparison maps with the local Lipschitz-type gradient bounds for the reference problems, we derive the local level-set inequality for $\mathrm{D}\mathbf{u}$. Combining the higher-integrability and comparison estimates with a covering argument, we obtain the decay estimate for the level sets of $\mathrm{D}\mathbf{u}$ in terms of the level sets of $\mathbf{M}_\beta\big(|\mathbf{F}|^{p(\cdot)}+|\mathrm{D}\mathbf{g}|^{p(\cdot)}\big)$; see Theorem~\ref{theo-LV}. This estimate presents the relationship between the gradient of the solution and the data in the variable-exponent and complex-valued settings.  Next, by exploiting the characterization of the relevant quasi-norms in terms of distribution functions, it allows us to transfer the level-set estimate into global gradient estimates. This yields the Calder\'on-Zygmund estimates in the variable exponent Lebesgue spaces as well as the corresponding estimates in the other function spaces. \\

\noindent
\textbf{1.4. Organization of the paper.} The content of the present paper is as follows. In Section~\ref{sec:pre}, we collect the definitions and auxiliary tools used throughout our investigation. We also summarize and revisit a few preliminary results tailored to our later needs. Section~\ref{sec:exist} is devoted to the proof of Theorem~\ref{theo-exist}. Section~\ref{sec:CP} is the technical core of the paper: it establishes a local higher integrability result, together with interior and boundary comparison estimates involving suitable problems with frozen coefficient and frozen exponent. The proofs of the remaining results are accomplished in Section~\ref{sec:proof}. More precisely, the above technical estimates lead to the level-set inequality~\eqref{LV-ineq}, stated in Theorem~\ref{theo-LV}, which in turn yields the Calder\'on-Zygmund-type estimates in variable exponent Lebesgue and Orlicz spaces, stated in Theorems~\ref{theo-CZ-Lp} and~\ref{theo-CZ-Orlicz}, respectively.

\section{Notation and Basic definitions}
\label{sec:pre}

In this section, we first recall the basic notation and definitions concerning complex-valued functions that are used throughout the paper, and then introduce the function spaces and analytical tools needed for the subsequent sections. \\[5pt]
\textbf{2.1. Notation.} In this paper, $\mathbb{K} \in \{\mathbb{R}, \mathbb{C}\}$ denotes the ground field of real or complex numbers, as appropriate, and $i$ denotes the imaginary unit satisfying $i^2=-1$. Every $z\in\mathbb{C}$ is written uniquely as $z=\mathtt{Re}(z)+i\mathtt{Im}(z)$, where $\mathtt{Re}(z) \in\mathbb{R}$ and $\mathtt{Im}(z) \in \mathbb{R}$ are the real and imaginary parts of $z$, respectively. More generally, for $m \ge 1$ and a vector $\mathbf{Y}=(Y_1,Y_2,\cdots,Y_m) \in \mathbb{C}^m$, we also set
\begin{align*}
\mathtt{Re}(\mathbf{Y}) = (\mathtt{Re}(Y_1),\mathtt{Re}(Y_2),\dots,\mathtt{Re}(Y_m)), \ \mathtt{Im}(\mathbf{Y}) = (\mathtt{Im}(Y_1),\mathtt{Im}(Y_2),\dots,\mathtt{Im}(Y_m)) \in \mathbb{R}^m,
\end{align*}
as its real and imaginary parts. The same convention applies entrywise to matrices $\mathbf{X} \in\mathbb{C}^{N\times n}$ and, pointwise, to functions with values in $\mathbb{C}^N$ or $\mathbb{C}^{N\times n}$.

For a vector-valued function $\mathbf{h}: \Omega \to \mathbb{C}^N$ with $\mathbf{h} = (h_1, h_2, \cdots, h_N)$, we denote by $\mathrm{D}\mathbf{h}$ its \emph{gradient} (or Jacobian matrix), that is, the $N \times n$ matrix
\begin{align*}
\mathrm{D}\mathbf{h} = \big[\partial_j h_k\big]_{j \in \mathbb{I}_n, \, k \in \mathbb{I}_N},
\end{align*}
where  $\displaystyle{\partial_j h_k = \frac{\partial h_k}{\partial x_j}}: \Omega \to \mathbb{C}$ is the weak partial derivative, for each $j \in \mathbb{I}_n := \{1,2,\cdots,n\}$ and $k \in \mathbb{I}_N := \{1,2,\cdots,N\}$. More precisely, writing $h_k=\mathtt{Re}(h_k) + i\mathtt{Im}(h_k)$, we define
\begin{align}\notag 
\partial_j h_k = \partial_j \mathtt{Re}(h_k) + i \partial_j \mathtt{Im}(h_k), \mbox{ for } j \in \mathbb{I}_n, \mbox{ and } k \in \mathbb{I}_N.
\end{align}

Here and in the present paper, $B_R(x_0)$ denotes the ball of center $x_0 \in \mathbb{R}^n$ and radius $R>0$, and and we write $\Omega_R(x_0):=\Omega\cap B_R(x_0)$ for the portion of the ball lying in $\Omega$. The Lebesgue measure of a measurable set $\mathcal{Q}$ is abbreviated by $|\mathcal{Q}|$. Also if the function $\psi: \mathcal{Q} \to \mathbb{K}$ is integrable, its integral over $\mathcal{Q}$ is defined component-wise by
\begin{align*}
\int_{\mathcal{Q}} \psi(x) dx = \int_{\mathcal{Q}} \mathtt{Re}(\psi(x)) dx + i \int_{\mathcal{Q}} \mathtt{Im}(\psi(x)) dx.
\end{align*} 
In addition, given any measurable subset $\mathcal{Q} \subset \Omega$ with $0 < \vert{}\mathcal{Q}\vert{} < \infty$ and any function $\psi \in L^1(\mathcal{Q}; \mathbb{K})$, we denote the integral average of $\psi$ over $\mathcal{Q}$ by 
\begin{align}\label{def-fint}
(\psi)_{\mathcal{Q}} := \fint_{\mathcal{Q}} \psi(x) dx = \frac{1}{|\mathcal{Q}|} \int_{\mathcal{Q}} \psi(x) dx.
\end{align}

Generic positive constants are denoted by $C$, and their value may differ from line to line. We make no effort whatsoever to pick optimal constants, and in our estimates, we often write as $C(\cdot)$, where the parentheses list the parameters on which the constant depends. To simplify the notation, we collect the structural parameters of the problem into a set $\texttt{data}$, defined by
\begin{align}\label{eq:data}
\texttt{data} := \{n,N,p_m,p_M,\mu,\gamma_0,\gamma_1,\gamma_2, r_0,\mathrm{diam}(\Omega)\}.
\end{align}
\textbf{2.2. Inner product in complex setting.} Let us first recall the canonical inner product defined on $\mathbb{R}^{N \times n}$. For any matrices $\mathbf{X} = (\mathbf{X}^1, \mathbf{X}^2, \dots, \mathbf{X}^{N})^T$ and
$\mathbf{Y} = (\mathbf{Y}^1, \mathbf{Y}^2, \dots, \mathbf{Y}^{N})^T \in \mathbb{R}^{N \times n}$, with $\mathbf{X}^k, \mathbf{Y}^k \in \mathbb{R}^n$, we equip the canonical inner product 
\begin{align}\label{inner-real}
\mathbf{X} : \mathbf{Y} = \sum_{k \in \mathbb{I}_N} \mathbf{X}^k \cdot \mathbf{Y}^k,
\end{align}
where the dot product $\cdot$ on the right-hand side refers to the standard inner product in $\mathbb{R}^n$. This inner product generates the associated matrix norm
\begin{align*}
|\mathbf{X}|_{\mathbb{R}^{N \times n}} = \sqrt{\mathbf{X} : \mathbf{X}}
= \left(\sum_{k \in \mathbb{I}_N} |\mathbf{X}^k|^2\right)^{\frac{1}{2}},
\end{align*}
where $|\mathbf{X}^k|$ represents the usual Euclidean length of the $k$-th row $\mathbf{X}^k \in \mathbb{R}^n$.

For subsequent use, we associate with each $\mathbf{Y} \in\mathbb{C}^{N\times n}$ the following two real-valued matrices: 
\begin{align}\label{eq:Z}
\widehat{\mathbf{Y}} = \begin{bmatrix}
\mathtt{Re}(\mathbf{Y}) \\ \mathtt{Im}(\mathbf{Y})
\end{bmatrix}, \quad \mbox{ and } \quad  \overset{\sim}{\mathbf{Y}} = \begin{bmatrix} -\mathtt{Im}(\mathbf{Y}) \\ \mathtt{Re}(\mathbf{Y})) \end{bmatrix} \in \mathbb{R}^{2N \times n}.
\end{align}
In terms of these notations, the complex inner product on $\mathbb{C}^{N \times n}$ can be expressed as
\begin{align}\label{inner-C}
\langle \mathbf{X}, \mathbf{Y} \rangle
= \widehat{\mathbf{X}} : \widehat{\mathbf{Y}} + i \widehat{\mathbf{X}} : \widetilde{\mathbf{Y}}, \quad \mbox{ for } \mathbf{X}, \mathbf{Y} \in \mathbb{C}^{N \times n}.
\end{align}
The associated norm is then given by $|\mathbf{Y}|_{\mathbb{C}^{N \times n}} = \sqrt{\langle \mathbf{Y}, \mathbf{Y} \rangle}$. By the real inner product in~\eqref{inner-real}, we readily verify that $\widehat{\mathbf{Y}} : \widetilde{\mathbf{Y}} = 0$ for every $\mathbf{Y} \in \mathbb{C}^{N \times n}$. Moreover, we have
\begin{align*}
|\mathbf{Y}|_{\mathbb{C}^{N \times n}} = |\widehat{\mathbf{Y}}|_{\mathbb{R}^{2N \times n}} = |\overset{\sim}{\mathbf{Y}}|_{\mathbb{R}^{2N \times n}} = \left( |\mathtt{Re}(\mathbf{Y})|^2_{\mathbb{R}^{N \times n}} + |\mathtt{Im}(\mathbf{Y})|^2_{\mathbb{R}^{N \times n}} \right)^{\frac{1}{2}}, 
\end{align*}
and whenever no confusion can arise, we omit the subscripts and simply write $|\mathbf{Y}|$ for these norms.\\[5pt]
\textbf{2.3. Function spaces.} 
%
Given a variable function $p(\cdot)$ satisfying condition~\eqref{eq:pMm} and $m \in \mathbb{N}$, then the variable Lebesgue space $L^{p(\cdot)}(\Omega;\mathbb{K}^m)$ is defined by the set of all measurable functions $f: \Omega \to \mathbb{K}^m$ for which $\int_{\Omega} |f(x)|^{p(x)} dx$ is finite. Moreover, $L^{p(\cdot)}(\Omega;\mathbb{K}^m)$ is endowed with the Luxemburg norm given by
\begin{align*}
\|f\|_{L^{p(\cdot)}(\Omega;\mathbb{K}^m)} := \inf \left\{s>0: \ \int_{\Omega} \left(\frac{|f(x)|}{s}\right)^{p(x)} dx \le 1 \right\}.
\end{align*}
We further define the variable exponent Sobolev space $W^{1,p(\cdot)}(\Omega;\mathbb{K}^m)$, as follows
\begin{align*}
W^{1,p(\cdot)}(\Omega;\mathbb{K}^m) = \left\{f \in L^{p(\cdot)}(\Omega;\mathbb{K}^m): \, \mathrm{D} f \in L^{p(\cdot)}(\Omega;\mathbb{K}^{m \times n}) \right\},
\end{align*}
and this space is also endowed with the norm 
$$\|f\|_{W^{1,p(\cdot)}(\Omega;\mathbb{K}^m)} = \|f\|_{L^{p(\cdot)}(\Omega;\mathbb{K}^m)} + \|\mathrm{D} f\|_{L^{p(\cdot)}(\Omega;\mathbb{K}^{m\times n})}.$$ 
We also write $W^{1,p(\cdot)}_{0}(\Omega;\mathbb{K}^m)$ the closure of $C_0^{\infty}(\Omega;\mathbb{K}^{m})$ in $W^{1,p(\cdot)}(\Omega;\mathbb{K}^m)$.  

%
%
%

\section{Existence and Uniqueness theory}
\label{sec:exist}

Once the questions on the existence and uniqueness of solutions to problems with standard $p$-growth have been well understood, our purpose is to extend these results to the variable-exponent setting. In this section, we revisit and establish the key ingredients of the Minty-Browder argument that are necessary for the proof of Theorem~\ref{theo-exist}. The proof of this theorem is then presented at the end of the section.

\subsection{Semi-monotoncity of the real part}

\begin{lemma}\label{lem-Psi-z}
Let ${\alpha}: \Omega \to \mathbb{C}$ satisfy condition~\eqref{elip-cond} and  $\mathbb{A}_{p(\cdot)}^{\mu}$ be the operator defined by~\eqref{def-Vps}, where $p$ satisfies~\eqref{eq:pMm}. Then there exists a constant $C>1$, depending only on $\texttt{data}$, such that the following inequality
\begin{align}
\mathtt{Re}& \left( \int_{\Omega}  \left[{\alpha}(x)\langle\mathbb{A}_{p(\cdot)}^{\mu}(x,\eta),\eta - \zeta \rangle - \langle |\mathbf{F}|^{p(x)-2}\mathbf{F}, \eta - \zeta \rangle \right] dx\right) \notag \\
 & \qquad \qquad \ge\frac{1}{C}\int_{\Omega}   
|\eta - \zeta|^{p(x)}  dx -C\int_{\Omega} \left( |\mathbf{F}|^{p(x)} + |\zeta|^{p(x)} +\mu^{p(x)} \right) dx \label{est-lem-Psi}
\end{align}
holds for every $\mathbf{F}, \eta, \zeta \in L^{p(\cdot)}(\Omega; \mathbb{C}^{N\times n})$. 
\end{lemma}
\begin{proof}
By the definition of the complex inner product in $\mathbb{C}^{N\times n}$ and operator $\mathbb{A}_{p(\cdot)}^\mu$, we can rewrite the left-hand side of~\eqref{est-lem-Psi} as
\begin{align}\label{5.1a}
\mathtt{LHS}\eqref{est-lem-Psi} &=  \int_{\Omega}\mathtt{Re}({\alpha}(x)) (\mu^2 + |\eta|^2)^{\frac{p(x)-2}{2}} |\eta|^2  dx \notag \\
&\qquad - \mathtt{Re}\left(\int_{\Omega}  {\alpha}(x) \langle\mathbb{A}_{p(\cdot)}^{\mu}(x,\eta),\zeta\rangle dx\right) - \mathtt{Re} \left(\int_{\Omega} \langle |\mathbf{F}|^{p(x)-2}\mathbf{F}, \eta- \zeta \rangle  dx\right) \notag \\
& =: \mathbb{I} - \mathbb{II} - \mathbb{III}.
\end{align}
We estimate $\mathbb{I}$, $\mathbb{II}$ and $\mathbb{III}$ separately. By the ellipticity condition~\eqref{elip-cond}, we obtain the following lower bound for the first term $\mathbb{I}$:
\begin{align}\label{5.5a}
\mathbb{I} = & \int_{\Omega}\mathtt{Re}({\alpha}(x)) (\mu^2 + |\eta|^2)^{\frac{p(x)-2}{2}} |\eta|^2  dx \ge \gamma_1 \int_{\Omega}  (\mu^2 + |\eta|^2)^{\frac{p(x)-2}{2}} 
|\eta|^2  dx.
\end{align}
Let us decompose the domain $\Omega$ into two disjoint measurable subsets
\begin{align*}
\Omega_1 =\{2\le p(\cdot) \le p_{M}\}\cap \Omega \quad\text{and}\quad \Omega_2=\{ p_{m} \le p(\cdot)< 2\} \cap \Omega.
\end{align*}
For any $\delta_1\in(0,1)$, Young's inequality yields
\begin{align*}
\int_{\Omega_2} |\eta|^{p(x)}  dx
&= \int_{\Omega_2} \left[(\mu^2 + |\eta|^2)^{\frac{p(x)-2}{2}} 
|\eta|^2 \right]^\frac{p(x)}{2} (\mu^2 + |\eta|^2)^{\frac{(2-p(x))p(x)}{4}}  dx \notag \\
&\le\int_{\Omega_2}\delta_1^{1-\frac{2}{p(x)}} (\mu^2 + |\eta|^2)^{\frac{p(x)-2}{2}}
|\eta|^2  dx +\delta_1\int_{\Omega_2}(\mu^2 + |\eta|^2)^{\frac{p(x)}{2}} dx \\
&\le \delta_1^{1-\frac{2}{p_{m}}}\int_{\Omega_2} (\mu^2 + |\eta|^2)^{\frac{p(x)-2}{2}}
|\eta|^2  dx  + \delta_1\int_{\Omega_2} \left( |\eta|^{p(x)}+\mu^{p(x)} \right) dx.
\end{align*}
On the other hand, there holds
\begin{align}
\int_{\Omega_1} |\eta|^{p(x)}  dx
\le \int_{\Omega_1}  (\mu^2 + |\eta|^2)^{\frac{p(x)-2}{2}} 
|\eta|^2  dx.\notag
\end{align}
Combining two above estimates tells us that
\begin{align}\label{3.4d}
\int_{\Omega} |\eta|^{p(x)}  dx &\le \left(\mathbf{1}_{\{p_{m}<2\}} \delta_1^{1-\frac{2}{p_{m}}}+\mathbf{1}_{\{p_{m}\ge2\}}\right)\int_{\Omega} (\mu^2 + |\eta|^2)^{\frac{p(x)-2}{2}} |\eta|^2  dx \notag\\
&\qquad+\mathbf{1}_{\{p_{m}<2\}}\delta_1\int_{\Omega} \left( |\eta|^{p(x)}+\mu^{p(x)} \right) dx \notag \\
& \le C(\delta_1)\int_{\Omega} (\mu^2 + |\eta|^2)^{\frac{p(x)-2}{2}} |\eta|^2  dx + \delta_1\int_{\Omega} \left( |\eta|^{p(x)}+\mu^{p(x)} \right) dx.
\end{align}
Substituting~\eqref{3.4d} into~\eqref{5.5a}, we then arrive at
\begin{align}\label{5.3}
\int_{\Omega}\mathtt{Re}({\alpha}(x)) (\mu^2 + |\eta|^2)^{\frac{p(x)-2}{2}} 
|\eta|^2  dx \ge \gamma_1 \left( \frac{1-\delta_1}{C(\delta_1)}\int_{\Omega} |\eta|^{p(x)} dx - \frac{\delta_1}{C(\delta_1)}\int_{\Omega} \mu^{p(x)}  dx\right).
\end{align}

We now estimate $\mathbb{II}$. By~\eqref{elip-cond} and~\eqref{new-cond}, the coefficient ${\alpha}$ is bounded, say $|{\alpha}(x)| \le C(c_0,\gamma_0,\gamma_2)$ for a.e. $x\in\Omega$. Hence, for any $\delta_2\in(0,1)$, applying Young's inequality again, we obtain
\begin{align}\label{5.5b}
\mathbb{II} = \mathtt{Re}\left(\int_{\Omega}  {\alpha}(x)\langle\mathbb{A}_{p(\cdot)}^{\mu}(x,\eta),\zeta\rangle dx\right)
&\le \int_{\Omega}  |{\alpha}(x)||\mathbb{A}_{p(\cdot)}^{\mu}(x,\eta)|
|\zeta| dx\notag\\
&\le C\int_{\Omega}  (\mu^2 + |\eta|^2)^{\frac{p(x)-1}{2}} |\zeta| dx \notag\\
&\le C\int_{\Omega}\left( \delta_2(\mu^2 + |\eta|^2)^{\frac{p(x)}{2}} + \delta_2^{1-p_{M}}|\zeta|^{p(x)} \right) dx \notag\\
&\le \delta_2 C \int_{\Omega}|\eta|^{p(x)} dx + C(\delta_2)\int_{\Omega} \left(|\zeta|^{p(x)} +\mu^{p(x)} \right) dx,
\end{align}
for every $\delta_2  \in(0,1)$. Finally, the last term on the right-hand side of~\eqref{5.1a} can be estimated as follows:
\begin{align}
\mathbb{III} = \mathtt{Re} \left(\int_{\Omega} \langle |\mathbf{F}|^{p(x)-2}\mathbf{F}, \eta- \zeta\rangle   dx\right) & \le \int_{\Omega} |\mathbf{F}|^{p(x)-1}|\eta-\zeta|  dx \notag \\
&\le \delta_2\int_{\Omega} |\eta-\zeta|^{p(x)} dx + C(\delta_2)\int_{\Omega} |\mathbf{F}|^{p(x)} dx \notag\\
&\le \delta_2 C \int_{\Omega} |\eta|^{p(x)} dx + C(\delta_2)\int_{\Omega} \left( |\mathbf{F}|^{p(x)} + |\zeta|^{p(x)} \right) dx.\label{est-III}
\end{align}
Substituting~\eqref{5.3},~\eqref{5.5b} and~\eqref{est-III} into~\eqref{5.1a} with $\delta_1 = \frac{1}{2}$ and $\delta_2>0$ sufficiently small, it yields
\begin{align}\notag 
\mathtt{LHS}\eqref{est-lem-Psi} & \ge  \frac{1}{C}\int_{\Omega} |\eta|^{p(x)} dx-C\int_{\Omega} \left( |\mathbf{F}|^{p(x)} + |\zeta|^{p(x)} +\mu^{p(x)} \right) dx \notag \\
& \ge \frac{1}{C}\int_{\Omega} |\eta - \zeta|^{p(x)}  dx - C\int_{\Omega} \left( |\mathbf{F}|^{p(x)} + |\zeta|^{p(x)} + \mu^{p(x)} \right) dx,\notag
\end{align}
where the last inequality follows from $|\eta|^{p(x)}\ge2^{1-p_M}|\eta-\zeta|^{p(x)}-|\zeta|^{p(x)}$. This gives~\eqref{est-lem-Psi}, and the proof is complete.
\end{proof}

\subsection{Proof of Theorem~\ref{theo-exist}}

The proof of Theorem~\ref{theo-exist} is based on a Galerkin approximation scheme. We first establish uniform a priori estimates for the approximate solutions and then pass to a weakly convergent subsequence. A Minty-Browder-type argument is subsequently employed to identify the weak limit and show that it solves the original problem. Particular attention is paid to the difficulties arising from the complex-valued coefficient ${\alpha}$ and the variable exponent $p(\cdot)$, as well as to the roles of condition~\eqref{new-cond} and the structural properties of $\mathbb{A}^\mu_{p(\cdot)}$ in addressing these difficulties. 

We shall make use of the following result from~\cite[Lemma 4.5]{KV25}, which is a key tool in the proof of our existence result.
\begin{lemma}\label{l_exist}
Let $k \ge 1$ be an integer and let $\Psi: \mathbb{C}^k \to \mathbb{C}^k$ be continuous. Suppose that there is a real number $\rho > 0$ such that $\mathtt{Re} \big(\langle \Psi(z), z \rangle\big) \ge 0$ for all $z \in \{y \in \mathbb{C}^k: \, |y| = \rho\}$. Then, the equation $\Psi(w) = 0$ has a solution $w \in \bar{B}_{\rho}(\mathbf{0})$.
\end{lemma}

\noindent
\begin{proof}[Proof of Theorem~\ref{theo-exist}]

The proof is rather long, so we will divide it into several steps.\\
{\textit{Step 1: Determining the constant $c_0$.}} We first explain how the constant $c_0$ is determined and clarify the role of condition~\eqref{new-cond} in establishing the existence of a weak solution to~\eqref{eq-main}. The argument relies on Lemma~\ref{l_exist}, which requires the real part of
\begin{align}\notag
{\alpha}(x) \langle \mathbb{A}_{p(\cdot)}^{\mu}(x,\mathbf{Z}_1) - \mathbb{A}_{p(\cdot)}^{\mu}(x,\mathbf{Z}_2), \mathbf{Z}_1 - \mathbf{Z}_2 \rangle,
\end{align}
to be non-negative, for every $x \in \Omega$ and $\mathbf{Z}_1, \mathbf{Z}_2 \in \mathbb{C}^{N\times n}$. Using the notation in~\eqref{eq:Z} and~\eqref{inner-C}, it is easy to check that
\begin{align}
\mathtt{Re} & \left({\alpha}(x) \langle \mathbb{A}_{p(\cdot)}^{\mu}(x,\mathbf{Z}_1) - \mathbb{A}_{p(\cdot)}^{\mu}(x,\mathbf{Z}_2), \mathbf{Z}_1 - \mathbf{Z}_2 \rangle\right) \notag \\
& \qquad = \mathtt{Re}\left({\alpha}(x)\right) \mathtt{Re} \left( \langle \mathbb{A}_{p(\cdot)}^{\mu}(x,\mathbf{Z}_1) - \mathbb{A}_{p(\cdot)}^{\mu}(x,\mathbf{Z}_2), \mathbf{Z}_1 - \mathbf{Z}_2 \rangle\right) \notag \\
& \qquad \qquad \qquad - \mathtt{Im}\left({\alpha}(x)\right) \mathtt{Im} \left( \langle \mathbb{A}_{p(\cdot)}^{\mu}(x,\mathbf{Z}_1) - \mathbb{A}_{p(\cdot)}^{\mu}(x,\mathbf{Z}_2), \mathbf{Z}_1 - \mathbf{Z}_2 \rangle\right) \notag \\
& \qquad = \mathtt{Re}\left({\alpha}(x)\right) \left[ \left(\widehat{\mathbb{A}_{p(\cdot)}^{\mu}}(x,\mathbf{Z}_1) - \widehat{\mathbb{A}_{p(\cdot)}^{\mu}}(x,\mathbf{Z}_2)\right) : \left(\widehat{\mathbf{Z}_1} - \widehat{\mathbf{Z}_2}\right)\right] \notag \\
& \qquad \qquad \qquad - \mathtt{Im}\left({\alpha}(x)\right) \left[ \left(\widehat{\mathbb{A}_{p(\cdot)}^{\mu}}(x,\mathbf{Z}_1) - \widehat{\mathbb{A}_{p(\cdot)}^{\mu}}(x,\mathbf{Z}_2)\right) : \left(\widetilde{\mathbf{Z}_1} - \widetilde{\mathbf{Z}_2}\right)\right],\label{comp-inner}
\end{align}
where ``$:$'' is denoted by~\eqref{inner-real}. To simplify the notation inside the square brackets of~\eqref{comp-inner}, we introduce the following real-valued vector field $\mathbb{B}_{p(\cdot)}^{\mu}: \Omega \times \mathbb{R}^{2N \times n} \to \mathbb{R}^{2N \times n}$ defined by
\begin{align}\label{def-Wp}
\Omega \times \mathbb{R}^{2N \times n} \ni (x,z) \mapsto \mathbb{B}_{p(\cdot)}^{\mu}(x,z) = (\mu^2 + |z|^{2})^{\frac{p(x)-2}{2}}z,
\end{align}
and a function $\mathcal{N}: \Omega \times \mathbb{R}^{2N \times n} \times \mathbb{R}^{2N \times n} \to [0,\infty)$ given by
\begin{align}\label{def-Nxyz}
\Omega \times \mathbb{R}^{2N \times n} \times \mathbb{R}^{2N \times n} \ni (x,y,z)  \mapsto \mathcal{N}(x,y,z) = \left(\mu^2 + |y|^2 + |z|^2\right)^{\frac{p(x)-2}{2}}|y - z|^2.
\end{align}
In terms of these two operators, we can rewrite the equality~\eqref{comp-inner} as
\begin{align}
\mathtt{Re} & \left({\alpha}(x) \langle \mathbb{A}_{p(\cdot)}^{\mu}(x,\mathbf{Z}_1) - \mathbb{A}_{p(\cdot)}^{\mu}(x,\mathbf{Z}_2), \mathbf{Z}_1 - \mathbf{Z}_2 \rangle\right) \notag \\
& \qquad = \mathtt{Re}\left({\alpha}(x)\right) \left[ \left(\mathbb{B}_{p(\cdot)}^{\mu}(x,\widehat{\mathbf{Z}_1}) - \mathbb{B}_{p(\cdot)}^{\mu}(x,\widehat{\mathbf{Z}_2})\right) : \left(\widehat{\mathbf{Z}_1} - \widehat{\mathbf{Z}_2}\right)\right] \notag \\
& \qquad \qquad \qquad - \mathtt{Im}\left({\alpha}(x)\right) \left[ \left(\mathbb{B}_{p(\cdot)}^{\mu}(x,\widehat{\mathbf{Z}_1}) - \mathbb{B}_{p(\cdot)}^{\mu}(x,\widehat{\mathbf{Z}_2})\right) : \left(\widetilde{\mathbf{Z}_1} - \widetilde{\mathbf{Z}_2}\right)\right].\label{comp-inner-2}
\end{align}
On the other hand, it is well-known that there exist two constants $c_1,c_2>0$ depending only on $p_{m},p_{M}, n$ and $N$ such that
\begin{align}\label{basic-ineq}
c_1  \le \frac{\left(\mathbb{B}_{p(\cdot)}^{\mu}(x,\widehat{\mathbf{Z}_1}) - \mathbb{B}_{p(\cdot)}^{\mu}(x,\widehat{\mathbf{Z}_2})\right) : (\widehat{\mathbf{Z}_1} - \widehat{\mathbf{Z}_2})}{\mathcal{N}(x,\widehat{\mathbf{Z}_1},\widehat{\mathbf{Z}_2})},
\end{align}
and 
\begin{align}\label{basic-ineq-2}
\frac{\left|\left(\mathbb{B}_{p(\cdot)}^{\mu}(x,\widehat{\mathbf{Z}_1}) - \mathbb{B}_{p(\cdot)}^{\mu}(x,\widehat{\mathbf{Z}_2})\right)\right| \left|(\widehat{\mathbf{Z}_1} - \widehat{\mathbf{Z}_2})\right|}{\mathcal{N}(x,\widehat{\mathbf{Z}_1},\widehat{\mathbf{Z}_2})} \le c_2,
\end{align}
for all $\widehat{\mathbf{Z}_1}\neq\widehat{\mathbf{Z}_2}$ in $\mathbb{R}^{2N\times n}$, $x\in\Omega$ and $\mu\in[0,1]$. Here, $c_1$ and $c_2$ denote the sharp constants satisfying~\eqref{basic-ineq}, representing the infimum and supremum of the quotient, respectively. On the other hand, by notations in~\eqref{eq:Z}-\eqref{inner-C} and the fact that $\left(\widetilde{\mathbf{Z}_1} - \widetilde{\mathbf{Z}_2}\right):(\widehat{\mathbf{Z}_1} - \widehat{\mathbf{Z}_2}) = 0$, we observe that
\begin{align}
& \left| \left(\mathbb{B}_{p(\cdot)}^{\mu}(x,\widehat{\mathbf{Z}_1}) - \mathbb{B}_{p(\cdot)}^{\mu}(x,\widehat{\mathbf{Z}_2})\right) : \left(\widetilde{\mathbf{Z}_1} - \widetilde{\mathbf{Z}_2}\right)\right|^2 \notag\\
& \qquad \qquad = \left|\left(\mathbb{B}_{p(\cdot)}^{\mu}(x,\widehat{\mathbf{Z}_1}) - \mathbb{B}_{p(\cdot)}^{\mu}(x,\widehat{\mathbf{Z}_2})\right)\right|^2 \left|(\widehat{\mathbf{Z}_1} - \widehat{\mathbf{Z}_2})\right|^2  \notag \\
& \qquad \qquad \qquad \qquad  - \left|\left(\mathbb{B}_{p(\cdot)}^{\mu}(x,\widehat{\mathbf{Z}_1}) - \mathbb{B}_{p(\cdot)}^{\mu}(x,\widehat{\mathbf{Z}_2})\right) : (\widehat{\mathbf{Z}_1} - \widehat{\mathbf{Z}_2})\right|^2. \label{est-B-new}
\end{align}
Substituting~\eqref{basic-ineq}-\eqref{basic-ineq-2} into~\eqref{est-B-new} and~\eqref{comp-inner-2}, one gets
\begin{align}
\mathtt{Re} & \left({\alpha}(x) \langle \mathbb{A}_{p(\cdot)}^{\mu}(x,\mathbf{Z}_1) - \mathbb{A}_{p(\cdot)}^{\mu}(x,\mathbf{Z}_2), \mathbf{Z}_1 - \mathbf{Z}_2 \rangle\right) \notag \\
& \qquad \ge \left(c_1\mathtt{Re}\left({\alpha}(x)\right) - \sqrt{c_2^2-c_1^2}\left|\mathtt{Im}\left({\alpha}(x)\right)\right|\right) \mathcal{N}(x,\widehat{\mathbf{Z}_1},\widehat{\mathbf{Z}_2}) \notag \\
& \qquad = c_1 \big(\mathtt{Re}\left({\alpha}(x)\right) - c_0\left|\mathtt{Im}\left({\alpha}(x)\big)\right|\right) \mathcal{N}(x,\widehat{\mathbf{Z}_1},\widehat{\mathbf{Z}_2}),\label{est-RE-new}
\end{align}
where the constant $c_0$ is defined by
\begin{align}\label{c_0}
c_0 = \sqrt{\left(\frac{c_2}{c_1}\right)^2-1}.
\end{align} 
It follows from~\eqref{est-RE-new} and condition~\eqref{new-cond} that
\begin{equation*}
\mathtt{Re}\Big({\alpha}(x)\,\big\langle\mathbb{A}_{p(\cdot)}^{\mu}(x,\mathbf{Z}_1)-\mathbb{A}_{p(\cdot)}^{\mu}(x,\mathbf{Z}_2),\,\mathbf{Z}_1-\mathbf{Z}_2\big\rangle\Big)\ge0
\end{equation*}
for all $x\in\Omega$ and $\mathbf{Z}_1,\mathbf{Z}_2\in\mathbb{C}^{N\times n}$. Henceforth, we assume that condition~\eqref{new-cond} holds for some $\gamma_0\in (0,\gamma_2]$. We emphasize that the condition $\gamma_0>0$ is imposed to ensure strict monotonicity, which will in turn yield the uniqueness of solutions in the final step of the proof.

{\textit{Step 2: Constructing a sequence of approximate solutions.}} We first prove that there exists a weak solution $\mathbf{u}\in\mathbf{g}+W^{1,p(\cdot)}_0(\Omega;\mathbb{C}^N)$ to~\eqref{weak-solution}. Since $W^{1,p(\cdot)}_0(\Omega; \mathbb{R}^N)$ is a separable space. Applying this to the real and imaginary parts, we see that $W^{1,p(\cdot)}_0(\Omega;\mathbb{C}^N)=W^{1,p(\cdot)}_0(\Omega;\mathbb{R}^N)+i\ W^{1,p(\cdot)}_0(\Omega;\mathbb{R}^N)$ is separable as well. Hence, there exists a linearly independent sequence $\{\boldsymbol{\varphi}_j\}_{j\in\mathbb{N}}$ whose linear span is dense in $W^{1,p(\cdot)}_0(\Omega;\mathbb{C}^N)$. The main idea is to establish a sequence of approximate solutions $\{\mathbf{u}_j\}_{j \in \mathbb{N}} \subset \mathbf{g} + W^{1,p(x)}_0(\Omega; \mathbb{C}^N)$ to~\eqref{weak-solution}. More precisely, for each fixed $k\in\mathbb{N}$, we denote $W_k := \operatorname{span}\{\boldsymbol{\varphi}_1,\boldsymbol{\varphi}_2,\ldots,\boldsymbol{\varphi}_k\}$, consisting of all linear combinations of $\{\boldsymbol{\varphi}_1,\boldsymbol{\varphi}_2,\ldots,\boldsymbol{\varphi}_k\}$ over $\mathbb{C}$. We then find a function $\mathbf{u}_k \in \mathbf{g} + W_k$, which solves the following variational problem
\begin{align}\label{5.4a}
\int_\Omega {\alpha}(x)
\langle \mathbb{A}_{p(\cdot)}^{\mu}(x,\mathrm{D}\mathbf{u}_k), \mathrm{D}\boldsymbol{\varphi} \rangle dx   
= 	\int_\Omega \langle |\mathbf{F}|^{p(x)-2}\mathbf{F}, \mathrm{D}\boldsymbol{\varphi} \rangle  dx , \qquad \forall \boldsymbol{\varphi}\in W_k.
\end{align}
The existence of such $\mathbf{u}_k$ will follow from Lemma~\ref{l_exist}, applied to the map induced by the left-hand side of~\eqref{5.4a} on the coefficients in the basis $\{\boldsymbol{\varphi}_j\}_{1\le j\le k}$. To this end, we consider the following map $\sigma:\mathbb{C}^k\to\mathbf{g}+W_k$ as follows
\begin{align*}
\sigma(z)=\mathbf{g}+\sum_{j=1}^{k}z_j\boldsymbol{\varphi}_j,\qquad z=(z_1,z_2,\dots,z_k)\in\mathbb{C}^k.
\end{align*}
Let $\Psi=(\Psi_1,...,\Psi_k): \mathbb{C}^k \to \mathbb{C}^k$ be a vector field defined componentwise by
\begin{align*}
\Psi_j(z) := \int_{\Omega} \left({\alpha}(x) \langle \mathbb{A}_{p(\cdot)}^{\mu}(x,\mathrm{D}\sigma(z)), \mathrm{D}\boldsymbol{\varphi}_j \rangle 
- \langle |\mathbf{F}|^{p(x)-2}\mathbf{F}, \mathrm{D}\boldsymbol{\varphi}_j \rangle \right)
dx,
\end{align*}
for $1\le j\le k$. By dominated convergence, $\Psi$ is continuous. Moreover, since $\mathrm{D}\sigma(z)-\mathrm{D}\mathbf{g}=\sum_{j}^{k} z_j\mathrm{D}\boldsymbol{\varphi}_j$, a direct computation gives
\begin{align*}
\langle \Psi(z), z \rangle  = \int_{\Omega} \left({\alpha}(x) \langle\mathbb{A}_{p(\cdot)}^{\mu}(x,\mathrm{D}\sigma(z)),\mathrm{D}\sigma(z)-\mathrm{D}\mathbf{g} \rangle
- \langle |\mathbf{F}|^{p(x)-2}\mathbf{F}, \mathrm{D}\sigma(z)-\mathrm{D}\mathbf{g} \rangle \right) dx.
\end{align*}
Thanks to Lemma~\ref{lem-Psi-z}, one has
\begin{align}\label{Re-est-new}
\mathtt{Re} \big(\langle \Psi(z), z \rangle\big) & \ge \frac{1}{C}\int_{\Omega}   
|\mathrm{D}\sigma(z)-\mathrm{D}\mathbf{g}|^{p(x)}  dx \notag \\
& \qquad - C\int_{\Omega} \left( |\mathbf{F}|^{p(x)} + |\mathrm{D}\mathbf{g}|^{p(x)} +\mu^{p(x)} \right) dx.
\end{align}
For any $z\in \mathbb{C}^k\backslash\{\mathbf{0}\}$, since $|z|^{p_{m}} \le |z|^{p(x)} + 1$,  it yields 
\begin{align*}
\mathtt{Re} \big(\langle \Psi(z), z \rangle\big) &\ge \frac{1}{C}\int_{\Omega}   
|z|^{p(x)} \left|\mathrm{D}\sigma\left(\frac{z}{|z|}\right)-\mathrm{D}\mathbf{g}\right|^{p(x)}  dx \notag \\
& \qquad \qquad - C\int_{\Omega} \left( |\mathbf{F}|^{p(x)} + |\mathrm{D}\mathbf{g}|^{p(x)} +\mu^{p(x)} \right) dx\\
&\ge \frac{1}{C} \left(|z|^{p_{m}}-1\right)\min_{\upsilon \in \mathbb{C}^k, |\upsilon| = 1}\int_{\Omega}   
|\mathrm{D}\sigma( \upsilon)-\mathrm{D}\mathbf{g}|^{p(x)}  dx \notag \\
& \qquad \qquad - C\int_{\Omega} \left( |\mathbf{F}|^{p(x)} + |\mathrm{D}\mathbf{g}|^{p(x)} +\mu^{p(x)} \right) dx.
\end{align*}
Since the functions $\boldsymbol{\varphi}_j$, $1\le j\le k$, are linearly independent and belong to $W_0^{1,p(\cdot)}(\Omega;\mathbb{C}^N)$, Poincar\'e's inequality yields
$$\min_{\upsilon \in \mathbb{C}^k, |\upsilon| = 1}\int_{\Omega}   
|\mathrm{D}\sigma( \upsilon)-\mathrm{D}\mathbf{g}|^{p(x)}  dx>0,$$ 
and hence $\mathtt{Re}\big(\langle\Psi(z),z\rangle\big) \ge 0$ for all $|z|$ sufficiently large. According to Lemma~\ref{l_exist}, the equation $\Psi(z)=0$ admits at least one solution $w_k\in\mathbb{C}^k$. Now, let us define 
$$\mathbf{u}_k := \sigma(w_k) \in \mathbf{g}+W_k.$$
Thus, it follows from~\eqref{Re-est-new} that
\begin{align*}
0=\mathtt{Re} \big(\langle \Psi(w_k), w_k \rangle\big) & \ge \frac{1}{C}\int_{\Omega} |\mathrm{D}\mathbf{u}_k-\mathrm{D}\mathbf{g}|^{p(x)} dx \\
& \qquad \qquad -C\int_{\Omega} \left( |\mathbf{F}|^{p(x)} + |\mathrm{D}\mathbf{g}|^{p(x)} +\mu^{p(x)} \right) dx.
\end{align*}
This inequality guarantees that the sequence $\{\mathbf{u}_k-\mathbf{g}\}_{k \in \mathbb{N}}$ is bounded in $W^{1,p(x)}_0(\Omega; \mathbb{C}^N)$. Hence, there exists $\mathbf{u}\in\mathbf{g}+W^{1,p(x)}_0(\Omega; \mathbb{C}^N)$ such that
\begin{align}
\mathbf{u}_k-\mathbf{g} \rightharpoonup \mathbf{u}-\mathbf{g}\qquad\text{weakly in}\ W^{1,p(x)}_0(\Omega; \mathbb{C}^N).\label{5.4}
\end{align}
On the other hand, for every $x \in \Omega$, it is possible to estimate
\begin{align*}
\left|{\alpha}(x)\mathbb{A}_{p(\cdot)}^{\mu}(x,\mathrm{D}\mathbf{u}_k)\right|^{p'(x)}\le C(\mu^2 + |\mathrm{D}\mathbf{u}_k|^2)^\frac{p(x)}{2}\le C\left(\mu^{p(x)}+|\mathrm{D}\mathbf{u}_k|^{p(x)}\right),
\end{align*}
which guarantees that 
\begin{align}
{\alpha}(\cdot)\mathbb{A}_{p(\cdot)}^{\mu}(\cdot,\mathrm{D}\mathbf{u}_k) \rightharpoonup \boldsymbol{\chi}\qquad\text{weakly in}\ L^{p'(x)}(\Omega; \mathbb{C}^{N\times n}). \label{5.5}
\end{align}

{\textit{Step 3: Passing to the limit.}}
Combining~\eqref{5.4a},~\eqref{5.5} and the density of $\displaystyle{\bigcup_{k=1}^\infty W_k}$ in $W^{1,p(x)}_0(\Omega; \mathbb{C}^N)$, the following equation
\begin{align}\label{5.9}
\int_\Omega \langle \boldsymbol{\chi}, \mathrm{D}\boldsymbol{\varphi} \rangle   
dx = 	\int_\Omega \langle |\mathbf{F}|^{p(x)-2}\mathbf{F}, \mathrm{D}\boldsymbol{\varphi} \rangle  dx
\end{align}
holds for every $\boldsymbol{\varphi} \in W_0^{1,p(x)}(\Omega; \mathbb{C}^N)$. Thus, to conclude that $\mathbf{u}$ is a weak solution to~\eqref{eq-main}, it suffices to verify that 
$$-\mathrm{div}\big(\boldsymbol{\chi}\big) =	-\mathrm{div}\left({\alpha}(x)\mathbb{A}_{p(\cdot)}^{\mu}(x,\mathrm{D}\mathbf{u})\right) \mbox{ in } W^{-1,p'(x)}(\Omega; \mathbb{C}^N).$$ 
In other words, we need to show that the following variational formula
\begin{align}\label{5.7}
\int_\Omega \langle \boldsymbol{\chi}, \mathrm{D}\boldsymbol{\varphi} \rangle dx=
\int_\Omega  \langle {\alpha}(x) \mathbb{A}_{p(\cdot)}^{\mu}(x, \mathrm{D}\mathbf{u}), 
\mathrm{D}\boldsymbol{\varphi} \rangle dx
\end{align}
holds for all $\boldsymbol{\varphi}\in W^{1,p(x)}_0(\Omega; \mathbb{C}^N)$. Indeed, for every $\boldsymbol{\phi}\in \mathbf{g}+W_k$, we have
\begin{align}\label{5.14b-a}
& \mathtt{Re} \left(\int_\Omega {\alpha}(x)\langle\mathbb{A}_{p(\cdot)}^{\mu}(x, \mathrm{D}\mathbf{u}_k) - \mathbb{A}_{p(\cdot)}^{\mu}(x, \mathrm{D}\boldsymbol{\phi}), 
\mathrm{D}\mathbf{u}_k - \mathrm{D}\boldsymbol{\phi} \rangle dx \right)\notag\\
&\qquad= \int_\Omega \mathtt{Re}({\alpha}(x)) \mathtt{Re} \big(\langle\mathbb{A}_{p(\cdot)}^{\mu}(x, \mathrm{D}\mathbf{u}_k) - \mathbb{A}_{p(\cdot)}^{\mu}(x, \mathrm{D}\boldsymbol{\phi}), \mathrm{D}\mathbf{u}_k - \mathrm{D}\boldsymbol{\phi} \rangle\big) dx\notag\\
&\qquad\qquad -\int_\Omega \mathtt{Im}({\alpha}(x)) \mathtt{Im}\big(\langle\mathbb{A}_{p(\cdot)}^{\mu}(x, \mathrm{D}\mathbf{u}_k) - \mathbb{A}_{p(\cdot)}^{\mu}(x, \mathrm{D}\boldsymbol{\phi}), \mathrm{D}\mathbf{u}_k - \mathrm{D}\boldsymbol{\phi} \rangle\big) dx\notag\\
& \qquad =: \mathbb{I}_1 - \mathbb{I}_2.
\end{align}
We now use the definitions of $\mathbb{B}_{p(\cdot)}^{\mu}$, $\mathcal{N}$ in~\eqref{def-Wp}-\eqref{def-Nxyz} and the inner product in~\eqref{inner-C}. Thanks to first inequality in~\eqref{basic-ineq}, one can find a lower bound of $\mathbb{I}_1$ as follows
\begin{align}
\mathbb{I}_1 & = \int_\Omega \mathtt{Re}({\alpha}(x)) \mathtt{Re}\big(\langle\mathbb{A}_{p(\cdot)}^{\mu}(x, \mathrm{D}\mathbf{u}_k) - \mathbb{A}_{p(\cdot)}^{\mu}(x, \mathrm{D}\boldsymbol{\phi}), \mathrm{D}\mathbf{u}_k - \mathrm{D}\boldsymbol{\phi} \rangle\big) dx \notag \\
& = \int_\Omega \mathtt{Re}({\alpha}(x)) \left[ \left( \mathbb{B}_{p(\cdot)}^{\mu}(x, \widehat{\mathrm{D}\mathbf{u}_k}) - \mathbb{B}_{p(\cdot)}^{\mu}(x, \widehat{\mathrm{D}\boldsymbol{\phi}})\right) : \left( \widehat{\mathrm{D}\mathbf{u}_k} - \widehat{\mathrm{D}\boldsymbol{\phi}} \right)\right] dx \notag \\
& \ge \int_\Omega c_1\mathtt{Re}({\alpha}(x)) \mathcal{N}\left(x, \widehat{\mathrm{D}\mathbf{u}_k}, \widehat{\mathrm{D}\boldsymbol{\phi}} \right) dx.\label{I1-est0}
\end{align}
In order to find an upper bound of the remain term $\mathbb{I}_2$, we first use the formula~\eqref{inner-C} and then  apply the second inequality in~\eqref{basic-ineq} to arrive
\begin{align}
|\mathbb{I}_2| & \le \int_\Omega |\mathtt{Im}({\alpha}(x))| \left|\mathtt{Im}\left(\langle\mathbb{A}_{p(\cdot)}^{\mu}(x, \mathrm{D}\mathbf{u}_k) - \mathbb{A}_{p(\cdot)}^{\mu}(x, \mathrm{D}\boldsymbol{\phi}), \mathrm{D}\mathbf{u}_k - \mathrm{D}\boldsymbol{\phi} \rangle\right)\right| dx \notag \\
& = \int_\Omega |\mathtt{Im}({\alpha}(x))| \left|\left( \mathbb{B}_{p(\cdot)}^{\mu}(x, \widehat{\mathrm{D}\mathbf{u}_k}) - \mathbb{B}_{p(\cdot)}^{\mu}(x, \widehat{\mathrm{D}\boldsymbol{\phi}})\right) : \left( \widetilde{\mathrm{D}\mathbf{u}_k} - \widetilde{\mathrm{D}\boldsymbol{\phi}} \right)\right| dx \notag \\
& \le \int_\Omega \sqrt{c_2^2-c_1^2} |\mathtt{Im}({\alpha}(x))| \mathcal{N}\left(x, \widehat{\mathrm{D}\mathbf{u}_k}, \widehat{\mathrm{D}\boldsymbol{\phi}} \right) dx.\label{I1-est00}
\end{align}
Substituting~\eqref{I1-est0} and~\eqref{I1-est00} into~\eqref{5.14b-a}, thanks to~\eqref{new-cond}, one obtains
\begin{align}\label{5.14b}
& \mathtt{Re}\left(\int_\Omega {\alpha}(x)\langle\mathbb{A}_{p(\cdot)}^{\mu}(x, \mathrm{D}\mathbf{u}_k) - \mathbb{A}_{p(\cdot)}^{\mu}(x, \mathrm{D}\boldsymbol{\phi}), 
\mathrm{D}\mathbf{u}_k - \mathrm{D}\boldsymbol{\phi} \rangle dx\right) \notag\\
& \qquad \ge \int_\Omega \left( c_1 \mathtt{Re}({\alpha}(x))- \sqrt{c_2^2-c_1^2}|\mathtt{Im}({\alpha}(x))| \right) \mathcal{N}\left(x, \widehat{\mathrm{D}\mathbf{u}_k}, \widehat{\mathrm{D}\boldsymbol{\phi}} \right) dx \notag \\
& \qquad\ge c_1	\int_\Omega \Big(\mathtt{Re}({\alpha}(x))- c_0|\mathtt{Im}({\alpha}(x))|\Big)(\mu^2 + |\mathrm{D}\mathbf{u}_k|^2 + |\mathrm{D}\boldsymbol{\phi}|^2)^{\frac{p(x)-2}{2}} |\mathrm{D}\mathbf{u}_k - \mathrm{D}\boldsymbol{\phi}|^2 dx\notag\\
& \qquad\ge c_1\gamma_0	\int_\Omega (\mu^2 + |\mathrm{D}\mathbf{u}_k|^2 + |\mathrm{D}\boldsymbol{\phi}|^2)^{\frac{p(x)-2}{2}} |\mathrm{D}\mathbf{u}_k - \mathrm{D}\boldsymbol{\phi}|^2 dx \notag \\
& \qquad \ge 0,
\end{align}
where $c_0$ is defined by~\eqref{c_0}. On the other hand, testing~\eqref{5.4a} by $\mathbf{u}_k-\mathbf{g}$,  we deduce that
\begin{align*}
\int_\Omega {\alpha}(x)\langle\mathbb{A}_{p(\cdot)}^{\mu}(x, \mathrm{D}\mathbf{u}_k), 
\mathrm{D}\mathbf{u}_k - \mathrm{D}\mathbf{g} \rangle dx= \int_\Omega \langle |\mathbf{F}|^{p(x)-2}\mathbf{F}, \mathrm{D}\mathbf{u}_k - \mathrm{D}\mathbf{g}  \rangle  dx. 
\end{align*}
Combining this identity with~\eqref{5.14b}, it yields 
\begin{align}
\mathtt{Re} & \left(\int_\Omega \langle |\mathbf{F}|^{p(x)-2}\mathbf{F}, \mathrm{D}\mathbf{u}_k - \mathrm{D}\mathbf{g}  \rangle  dx\right) + \mathtt{Re}\left(\int_\Omega {\alpha}(x)\langle\mathbb{A}_{p(\cdot)}^{\mu}(x, \mathrm{D}\mathbf{u}_k), \mathrm{D}\mathbf{g} - \mathrm{D}\boldsymbol{\phi} \rangle dx\right) \notag \\
&\qquad \qquad \ge \mathtt{Re}\left(\int_\Omega {\alpha}(x)\langle\mathbb{A}_{p(\cdot)}^{\mu}(x, \mathrm{D}\boldsymbol{\phi}), \mathrm{D}\mathbf{u}_k - \mathrm{D}\boldsymbol{\phi} \rangle dx\right).\label{NP-1}
\end{align}
Letting $k\to\infty$ in~\eqref{NP-1} and taking~\eqref{5.4} and~\eqref{5.5} into account, we obtain
\begin{align*}
\mathtt{Re} & \left(\int_\Omega \langle |\mathbf{F}|^{p(x)-2}\mathbf{F}, \mathrm{D}\mathbf{u} - \mathrm{D}\mathbf{g}  \rangle  dx\right) + \mathtt{Re}\left(\int_\Omega \langle \boldsymbol{\chi}, \mathrm{D}\mathbf{g} - \mathrm{D}\boldsymbol{\phi} \rangle dx\right) \\
&\qquad \qquad \ge \mathtt{Re}\left(\int_\Omega {\alpha}(x)\langle\mathbb{A}_{p(\cdot)}^{\mu}(x, \mathrm{D}\boldsymbol{\phi}), \mathrm{D}\mathbf{u} - \mathrm{D}\boldsymbol{\phi} \rangle dx\right).
\end{align*}
Testing~\eqref{5.9} by $\mathbf{u} - \mathbf{g}$, it allows us to conclude that
\begin{align}\label{5.14a}
\mathtt{Re}\left(\int_\Omega \langle \boldsymbol{\chi}, \mathrm{D}\mathbf{u} - \mathrm{D}\boldsymbol{\phi} \rangle dx\right)\ge
\mathtt{Re}\left(\int_\Omega {\alpha}(x)\langle \mathbb{A}_{p(\cdot)}^{\mu}(x, \mathrm{D}\boldsymbol{\phi}), \mathrm{D}\mathbf{u} - \mathrm{D}\boldsymbol{\phi} \rangle dx\right).
\end{align}

Thanks to the density of $\displaystyle{\bigcup_{k=1}^\infty W_k}$ in $W^{1,p(x)}_0(\Omega; \mathbb{C}^N)$, a standard density argument shows that~\eqref{5.14a} also holds for any $\boldsymbol{\phi}\in \mathbf{g}+W^{1,p(x)}_0(\Omega; \mathbb{C}^N)$. For this reason, for any $\boldsymbol{\varphi}\in W^{1,p(x)}_0(\Omega; \mathbb{C}^N)$ and $\epsilon>0$, we may choose $\mathbf{u} + \epsilon \boldsymbol{\varphi}$ and $\mathbf{u} - \epsilon \boldsymbol{\varphi}$ successively as test functions in~\eqref{5.14a}. Passing $\epsilon \to 0^+$, we then obtain
\begin{align*}
\mathtt{Re}\left(\int_\Omega \langle \boldsymbol{\chi}, \mathrm{D}\boldsymbol{\varphi} \rangle dx\right) = \mathtt{Re}\left(\int_\Omega {\alpha}(x)\langle \mathbb{A}_{p(\cdot)}^{\mu}(x, \mathrm{D}\mathbf{u}), \mathrm{D}\boldsymbol{\varphi} \rangle dx\right).
\end{align*}
To obtain the identity corresponding to the imaginary part, one tests the equation with $\mathbf{u} \pm i\epsilon \boldsymbol{\varphi}$ in turn. Observing that $\mathtt{Re}(-i\xi)=\mathtt{Im}(\xi)$ for every $\xi\in\mathbb{C}$, it follows that
\begin{align*}
\mathtt{Im}\left(\int_\Omega \langle \boldsymbol{\chi}, \mathrm{D}\boldsymbol{\varphi} \rangle dx\right) = \mathtt{Im}\left(\int_\Omega {\alpha}(x)\langle \mathbb{A}_{p(\cdot)}^{\mu}(x, \mathrm{D}\mathbf{u}), \mathrm{D}\boldsymbol{\varphi} \rangle dx\right).
\end{align*}
Hence,~\eqref{5.7} holds for every $\boldsymbol{\varphi}\in W^{1,p(x)}_0(\Omega; \mathbb{C}^N)$. We may conclude that $\mathbf{u}\in \mathbf{g}+W^{1,p(x)}_0(\Omega; \mathbb{C}^N)$ is a weak solution to~\eqref{eq-main}.

{\textit{Step 4: Uniqueness of the solution.}}
We next prove the uniqueness. Indeed, let $\mathbf{v}\in\mathbf{g}+W^{1,p(x)}_0(\Omega; \mathbb{C}^N)$ be another weak solution to~\eqref{weak-solution}, with the same data $\mathbf{F}$, $\mathbf{g}$ and $\mu$. By employing Young's inequality and an argument similar to that of Lemma~\ref{lem-Psi-z}, we show that
\begin{align}
\int_{\Omega} |\mathrm{D}\mathbf{u} - \mathrm{D}\mathbf{v}|^{p(x)} dx & \le \delta \int_{\Omega} \left( |\mathrm{D}\mathbf{u}|^{p(x)} + \mu^{p(x)} \right) dx \notag \\
& \qquad + C(\delta) \int_\Omega (\mu^2 + |\mathrm{D}\mathbf{u}|^2 + |\mathrm{D}\mathbf{v}|^2)^{\frac{p(x)-2}{2}} |\mathrm{D}\mathbf{u} - \mathrm{D}\mathbf{v}|^2 dx,\notag
\end{align}
for all $\delta \in (0,1)$. On the other hand, by choosing $\mathbf{u}-\mathbf{v} \in W^{1,p(x)}_0(\Omega; \mathbb{C}^N)$ as a test function and proceeding as in the proof of~\eqref{5.14b}, we obtain
\begin{align*}
0&=\mathtt{Re}\left(\int_\Omega {\alpha}(x)\langle \mathbb{A}_{p(\cdot)}^{\mu}(x, \mathrm{D}\mathbf{u}) - \mathbb{A}_{p(\cdot)}^{\mu}(x, \mathrm{D}\mathbf{v}), \mathrm{D}\mathbf{u} - \mathrm{D}\mathbf{v} \rangle dx\right)\\
&\ge c_1\gamma_0 \int_\Omega (\mu^2 + |\mathrm{D}\mathbf{u}|^2 + |\mathrm{D}\mathbf{v}|^2)^{\frac{p(x)-2}{2}} |\mathrm{D}\mathbf{u} - \mathrm{D}\mathbf{v}|^2 dx.
\end{align*}
Combining the above two inequalities yields
\begin{align}
\int_{\Omega} |\mathrm{D}\mathbf{u} - \mathrm{D}\mathbf{v}|^{p(x)} dx & \le \delta \int_{\Omega} \left( |\mathrm{D}\mathbf{u}|^{p(x)} + \mu^{p(x)} \right) dx,\notag
\end{align}
which implies $\mathbf{v}\equiv \mathbf{u}$ by sending $\delta \to 0^+$. 

{\textit{Step 5: Standard global estimate.}} Finally, we prove the global estimate~\eqref{eq-global}. Testing~\eqref{weak-solution} with $\boldsymbol{\varphi}=\mathbf{u}-\mathbf{g}\in W_0^{1,p(\cdot)}(\Omega;\mathbb{C}^N)$, we obtain
\begin{align}\label{6.4}
\fint_{\Omega}{\alpha}(x) (\mu^2 + |\mathrm{D}\mathbf{u}|^2)^{\frac{p(x)-2}{2}}
|\mathrm{D}\mathbf{u}|^2 dx & = \fint_{\Omega} \langle {\alpha}(x) (\mu^2 + |\mathrm{D}\mathbf{u}|^2)^{\frac{p(x)-2}{2}} \mathrm{D}\mathbf{u}, \mathrm{D}\mathbf{g}\rangle dx \notag \\
& \qquad \qquad + \fint_\Omega \langle |\mathbf{F}|^{p(x)-2}\mathbf{F}, \mathrm{D}\mathbf{u} - \mathrm{D}\mathbf{g} \rangle  dx.
\end{align}
An analogous argument in the proof of~\eqref{5.3}, we obtain the following lower bound for the real part of the left-hand side of~\eqref{6.4}:\begin{align}\notag 
\mathtt{Re} \left(\fint_{\Omega} {\alpha}(x) (\mu^2 + |\mathrm{D}\mathbf{u}|^2)^{\frac{p(x)-2}{2}} |\mathrm{D}\mathbf{u}|^2 dx \right) \ge \frac{1}{C}\fint_{\Omega} |\mathrm{D}\mathbf{u}|^{p(x)} dx - C\fint_{\Omega} \mu^{p(x)} dx.
\end{align}
The real parts of the remaining two terms, involving $\mathrm{D}\mathbf{g}$ and $\mathbf{F}$, are estimated by Young's inequality. Specifically, for any $\delta\in(0,1)$, we have
\begin{align*}
\mathtt{Re} & \left(\fint_{\Omega} \langle |\mathbf{F}|^{p(x)-2}\mathbf{F}, \mathrm{D}\mathbf{u} - \mathrm{D}\mathbf{g} \rangle dx\right) \\
& \qquad \qquad \le \fint_{\Omega} |\mathbf{F}|^{p(x)-1}|\mathrm{D}\mathbf{u} - \mathrm{D}\mathbf{g}| dx \\
& \qquad \qquad \le \delta \fint_{\Omega} |\mathrm{D}\mathbf{u}|^{p(x)}dx + C(\delta) \fint_{\Omega} \left(|\mathbf{F}|^{p(x)}+ |\mathrm{D}\mathbf{g}|^{p(x)}\right) dx,
\end{align*}
and
\begin{align*}
\mathtt{Re} & \left(\fint_{\Omega} \langle {\alpha}(x) (\mu^2 + |\mathrm{D}\mathbf{u}|^2)^{\frac{p(x)-2}{2}} \mathrm{D}\mathbf{u}, \mathrm{D}\mathbf{g}\rangle dx\right) \\
& \qquad \qquad \le \fint_{\Omega} |{\alpha}(x)| (\mu^2 + |\mathrm{D}\mathbf{u}|^2)^{\frac{p(x)-1}{2}} |\mathrm{D}\mathbf{g}| dx \\
& \qquad \qquad \le \delta \fint_{\Omega} |\mathrm{D}\mathbf{u}|^{p(x)}dx + C(\delta) \fint_{\Omega} \left(\mu^{p(x)}+ |\mathrm{D}\mathbf{g}|^{p(x)}\right) dx.
\end{align*}
Substituting the above estimates into~\eqref{6.4} and choosing $\delta\in(0,1)$ small enough, depending only on $\texttt{data}$, so that the terms $\delta\int_\Omega|\mathrm{D}\mathbf{u}|^{p(x)} dx$ can be absorbed into the left-hand side, we arrive at
\begin{align*}
\int_\Omega|\mathrm{D}\mathbf{u}|^{p(x)} dx &\le C\int_\Omega\Big(|\mathbf{F}|^{p(x)}+|\mathrm{D}\mathbf{g}|^{p(x)}+1\Big)dx,
\end{align*}
where $C$ depends only on $\texttt{data}$ and is independent of $\mu\in[0,1]$. The proof is complete.
\end{proof}

\section{Local approximation via limiting problems}\label{sec:CP}

\subsection{Interior higher integrability}

\begin{lemma}\label{lem-higher}
Given $p$ satisfies~\eqref{eq:pMm} and the log-H\"older condition~\eqref{eq-log-holder}-\eqref{eq-kappa}, and $\mu\in[0,1]$. Let $x_0\in \Omega$ and let $0<\xi<r_0/4$ such that $B_{2\xi}(x_0) \Subset \Omega$, where $0<r_0<\operatorname{diam}(\Omega)$. Let $\mathbf{w} \in W^{1,p(\cdot)} (B_{2\xi}(x_0);\mathbb{C}^N)$ be the weak solution to the following problem
\begin{align}\label{lem-RH-eq}
-\mathrm{div}\left({\alpha}(x) \mathbb{A}_{p(\cdot)}^{\mu}(x,\mathrm{D}\mathbf{w})\right) = 0, \ \text{in}\ B_{2\xi}(x_0).
\end{align}
Then there exist constants $\theta_0>1$, $\epsilon_0>0$ and $d_{\mathrm{BMO}}\in(0,1)$, depending only on $\texttt{data}$, such that if $\Omega$ is $(\epsilon_0,r_0)$-Reifenberg flat and ${\alpha}$ satisfies~\eqref{eq:BMO} with the pair $(d_{\mathrm{BMO}},r_0)$, then
\begin{align}\label{lem-RH-w}
\left(\fint_{\Omega_{\varrho}(y)}|\mathrm{D}\mathbf{w}|^{\theta p(x)} dx\right)^{\frac{1}{\theta}} \le C(\texttt{data}) \fint_{\Omega_{2\varrho}(y)}{(|\mathrm{D}\mathbf{w}|^{p(x)}+1) dx}.
\end{align}
holds for all $0<\theta\le\theta_0$ and $B_{2\varrho}(y) \subset  B_{2\xi}(x_0)$. 
\end{lemma}
\begin{proof}
To establish the higher integrability estimate~\eqref{lem-RH-w} for the solution $\mathbf{w}$ to~\eqref{lem-RH-eq}, we derive a reverse H\"older inequality and then apply a local Gehring-type argument, using the Reifenberg flatness of $\Omega$. We start with a Caccioppoli-type inequality for the weak solution $\mathbf{w}$. Let $B_{2\varrho}(y) \subset B_{2\xi}(x_0)$ be an arbitrary ball. We first consider the interior case when $B_{2\varrho}(y) \subset \Omega$. We choose a standard cut-off function $\eta \in C_0^\infty(B_{2\varrho}(y);\mathbb{R})$ such that 
\begin{align}\label{choose-eta}
\eta \equiv 1 \mbox{ in } B_{\varrho}(y), \ 0 \le \eta \le 1, \mbox{ and } |\mathrm{D}\eta| \le \frac{C}{\varrho}.
\end{align} 
We test the weak formulation of~\eqref{lem-RH-eq} with $\boldsymbol{\phi} = (\mathbf{w} - (\mathbf{w})_{2\varrho})\eta^{p_M}$,  where $(\mathbf{w})_{2\varrho}$ denotes the integral average of $\mathbf{w}$ over $B_{2\varrho}(y)$. Computing the gradient of $\boldsymbol{\phi}$, we obtain 
$$\mathrm{D}\boldsymbol{\phi} = \eta^{p_M} \mathrm{D}\mathbf{w} + {p_M}\eta^{p_M-1} (\mathbf{w} - (\mathbf{w})_{2\varrho}) \mathrm{D}\eta.$$ 
Substituting this into the weak formulation of~\eqref{lem-RH-eq} and taking the real part, it yields
\begin{align}
\mathtt{Re} & \left(\int_{B_{2\varrho}(y)} \eta^{p_M} \langle {\alpha}(x) \mathbb{A}_{p(\cdot)}^{\mu}(x,\mathrm{D}\mathbf{w}), \mathrm{D}\mathbf{w} \rangle dx\right) \notag
\\
& \qquad \qquad = \mathtt{Re}\left(- {p_M} \int_{B_{2\varrho}(y)} \eta^{p_M-1} \langle {\alpha}(x) \mathbb{A}_{p(\cdot)}^{\mu}(x,\mathrm{D}\mathbf{w}),  (\mathbf{w} - (\mathbf{w})_{2\varrho}) \mathrm{D}\eta \rangle dx\right).\label{RH-proof-1}
\end{align}
As in the proof of~\eqref{5.14b}, assumption~\eqref{new-cond} yields the following lower bound for the real part of the left-hand side:
\begin{align*}
\mathtt{LHS}\eqref{RH-proof-1} &= \mathtt{Re}\left(\int_{B_{2\varrho}(y)} \eta^{p_M} \langle {\alpha}(x) \mathbb{A}_{p(\cdot)}^{\mu}(x,\mathrm{D}\mathbf{w}), \mathrm{D}\mathbf{w} \rangle dx\right) \\
&\ge c_1 \gamma_0 \int_{B_{2\varrho}(y)} \eta^{p_M} (|\mathrm{D}\mathbf{w}|^2 + \mu^2)^{\frac{p(x)-2}{2}} |\mathrm{D}\mathbf{w}|^2 dx.
\end{align*}
To estimate the right-hand side of~\eqref{RH-proof-1}, we use~\eqref{choose-eta} and Young's inequality with a small parameter $\varepsilon\in(0,1)$ to absorb the resulting gradient term into the left-hand side, as
\begin{align*}
\mathtt{RHS}\eqref{RH-proof-1}  & \le \left|{p_M} \int_{B_{2\varrho}(y)} \eta^{p_M-1} \langle {\alpha}(x) \mathbb{A}_{p(\cdot)}^{\mu}(x,\mathrm{D}\mathbf{w}),  (\mathbf{w} - (\mathbf{w})_{2\varrho}) \mathrm{D}\eta \rangle dx\right| \\
& \le \varepsilon \int_{B_{2\varrho}(y)} \eta^{\frac{(p_M-1)p(x)}{p(x)-1}} (|\mathrm{D}\mathbf{w}|^2 + \mu^2)^{\frac{p(x)-2}{2}} |\mathrm{D}\mathbf{w}|^2  dx \\
& \qquad \qquad \qquad  + C(\varepsilon) \int_{B_{2\varrho}(y)} \left|\frac{\mathbf{w} - (\mathbf{w})_{2\varrho}}{\varrho}\right|^{p(x)} dx\\
& \le \varepsilon \int_{B_{2\varrho}(y)} \eta^{p_M} (|\mathrm{D}\mathbf{w}|^2 + \mu^2)^{\frac{p(x)-2}{2}} |\mathrm{D}\mathbf{w}|^2  dx \\
& \qquad \qquad \qquad + C(\varepsilon) \int_{B_{2\varrho}(y)} \left|\frac{\mathbf{w} - (\mathbf{w})_{2\varrho}}{\varrho}\right|^{p(x)} dx.
\end{align*}
Here, we note that the last inequality follows from the fact that 
$$\frac{(p_M-1)p(x)}{p(x)-1} \ge p_M$$ 
for every $x \in B_{2\varrho}(y)$. Consequently, in the interior case $B_{2\varrho}(y)\subset\Omega$ we obtain the following Caccioppoli-type inequality
\begin{align}\label{Cacci-ineq}
\fint_{B_{\varrho}(y)} |\mathrm{D}\mathbf{w}|^{p(x)} dx \le C \fint_{B_{2\varrho}(y)} \left( \left|\frac{\mathbf{w} - (\mathbf{w})_{2\varrho}}{\varrho}\right|^{p(x)} + 1 \right) dx.
\end{align}
By the variable exponent Poincar\'e-Sobolev inequality, there exists a constant $\theta_1 > 1$ such that $\mathbf{w} - (\mathbf{w})_{2\varrho}$ satisfies the following integral estimate 
\begin{align}\label{PS-ineq}
\fint_{B_{2\varrho}(y)} \left|\frac{\mathbf{w} - (\mathbf{w})_{2\varrho}}{\varrho}\right|^{p(x)} dx \le C \left(\fint_{B_{2\varrho}(y)} |\mathrm{D}\mathbf{w}|^{\frac{p(x)}{\theta_1}} dx\right)^{\theta_1}.
\end{align}
Combining~\eqref{Cacci-ineq} and~\eqref{PS-ineq}, in the interior case $B_{2\varrho}(y)\subset\Omega$ we obtain the following reverse H\"older inequality:
\begin{align}\label{RH-interior}
\int_{B_{\varrho}(y)} |\mathrm{D}\mathbf{w}|^{p(x)} dx \le  C \left(\fint_{B_{2\varrho}(y)} |\mathrm{D}\mathbf{w}|^{\frac{p(x)}{\theta_1}} dx + 1\right)^{\theta_1}.
\end{align}
Finally, invoking Gehring's lemma, it concludes~\eqref{lem-RH-w} from~\eqref{RH-interior}. This completes the proof of the lemma.  
\end{proof}

\subsection{Comparison arguments}

We now come to a series of comparison procedures, the main tools for desired results in Theorem~\ref{theo-CZ-Lp} and~\ref{theo-CZ-Orlicz}.

\begin{lemma}
\label{lem-comp}
Given $p$ satisfies~\eqref{eq:pMm} and the log-H\"older condition~\eqref{eq-log-holder}-\eqref{eq-kappa} with constant $\kappa$, $\mu\in[0,1]$, and $\mathbf{F},\mathrm{D}\mathbf{g}\in L^{p(\cdot)}(\Omega;\mathbb{C}^{N\times n})$. Let $\mathbf{u}\in\mathbf{g}+W_0^{1,p(\cdot)}(\Omega;\mathbb{C}^N)$ be a weak solution to~\eqref{eq-main} under the assumptions of Theorem~\ref{theo-exist}. Let $x_0\in \Omega$ and $0<\xi<r_0/8$, where $0<r_0<\operatorname{diam}(\Omega)$. Then, if assumption $(\mathtt{AH})$ satisfies then there is $\mathbf{z}\in W^{1,p(\cdot)}(\Omega_{2\xi}(x_0);\mathbb{C}^{N})$ such that
\begin{align}\label{ReH-ineq}
\sup_{x\in \Omega_{\xi}(x_0)} |\mathrm{D}\mathbf{z}(x)|^{p(x)} \le C\left[\fint_{\Omega_{8\xi}(x_0)}|\mathrm{D}\mathbf{u}|^{p(x)} dx +  \fint_{\Omega_{8\xi}(x_0)}\left(|\mathbf{F}|^{p(x)} + |\mathrm{D}\mathbf{g}|^{p(x)} + 1\right)dx\right].
\end{align}
Moreover, there exists constants $\vartheta,\hat{\vartheta}\in(0,1)$ such that
\begin{align}\label{Comp-ineq}
\fint_{\Omega_{2\xi}(x_0)} |\mathrm{D}\mathbf{u}-\mathrm{D}\mathbf{z}|^{p(x)} dx & \le C\Bigg[\left(\delta+\left([{\alpha}]_{\mathrm{BMO}}^{r_0}\right)^{\vartheta} +\kappa^{\hat{\vartheta}}\right) \fint_{\Omega_{8\xi}(x_0)} |\mathrm{D}\mathbf{u}|^{p(x)} dx \notag \\
& \qquad \qquad + C_{\delta,\kappa}\fint_{\Omega_{8\xi}(x_0)} \left(|\mathbf{F}|^{p(x)} + |\mathrm{D}\mathbf{g}|^{p(x)} + 1\right) dx\Bigg],
\end{align}
for every $\delta \in (0,1)$ small enough, where $C=C(\texttt{data})$ and $C_{\delta,\kappa}$ depends only on $\delta$, $\kappa$ and $\texttt{data}$.
\end{lemma}
\begin{proof} 
We first consider the interior case, when $x_0$ is sufficiently far from the boundary of the domain $\Omega$. Namely, we assume that $B_{8\xi}(x_0) \subset \Omega$, in which the proof consists of four steps. The remaining boundary case $B_{8\xi}(x_0) \cap \partial \Omega \neq \emptyset$ will be addressed at the end of the proof, where the Reifenberg domain assumption is employed.

{\textit{Step 1: Comparison with a homogeneous problem.}} Let $\mathbf{w} \in \mathbf{u} - \mathbf{g} + W^{1,p(\cdot)}_0(B_{8\xi}(x_0);\mathbb{C}^N)$ to be the unique weak solution to the Dirichlet problem
\begin{align}\label{3.3}
\begin{cases}
-\mathrm{div}\left({\alpha}(x) \mathbb{A}_{p(\cdot)}^{\mu}(x,\mathrm{D}\mathbf{w})\right) = 0, & \text{in}\ B_{8\xi}(x_0), \\[6pt]
\mathbf{w} = \mathbf{u} - \mathbf{g}, & \text{on}\ \partial B_{8\xi}(x_0).
\end{cases}
\end{align}
We extend $\mathbf{w}$ to $\Omega$ by setting $\mathbf w_{\mathbf u}=\mathbf{w}$ in $B_{8\xi}(x_0)$ and $\mathbf w_{\mathbf u}=\mathbf{u}-\mathbf{g}$ in $\Omega\setminus B_{8\xi}(x_0)$, so that $\mathbf{u}-\mathbf{g}-\mathbf w_{\mathbf u}\in W_0^{1,p(\cdot)}(B_{8\xi}(x_0);\mathbb{C}^N)$. Testing the weak formulations of~\eqref{eq-main} and~\eqref{3.3} with $\boldsymbol{\phi}=\mathbf{u}-\mathbf{g}-\mathbf w_{\mathbf u}$ and subtracting, we obtain
\begin{align*}
\fint_{B_{8\xi}(x_0)} & {\alpha}(x)\langle \mathbb{A}_{p(\cdot)}^{\mu}(x,\mathrm{D}\mathbf{u})
- \mathbb{A}_{p(\cdot)}^{\mu}(x,\mathrm{D}\mathbf{w}), \mathrm{D}\mathbf{u} - \mathrm{D}\mathbf{w} \rangle dx \\
& \qquad = \fint_{B_{8\xi}(x_0)} {\alpha}(x)\langle \mathbb{A}_{p(\cdot)}^{\mu}(x,\mathrm{D}\mathbf{u}) - \mathbb{A}_{p(\cdot)}^{\mu}(x,\mathrm{D}\mathbf{w}), \mathrm{D}\mathbf{g}\rangle dx \\
& \qquad \qquad \qquad \qquad + \fint_{B_{8\xi}(x_0)} \langle |\mathbf{F}|^{p(x)-2}\mathbf{F} , \mathrm{D}\mathbf{u}-\mathrm{D}\mathbf{w} -\mathrm{D}\mathbf{g}\rangle dx.
\end{align*}
Similar to the argument in~\eqref{5.14b} and making use of condition~\eqref{new-cond}, taking the real part of the left-hand side gives
\begin{align}\label{3.5a}
\mathtt{Re} & \left(\fint_{B_{8\xi}(x_0)} {\alpha}(x)\langle \mathbb{A}_{p(\cdot)}^{\mu}(x,\mathrm{D}\mathbf{u}) - \mathbb{A}_{p(\cdot)}^{\mu}(x,\mathrm{D}\mathbf{w}), \mathrm{D}\mathbf{u} - \mathrm{D}\mathbf{w} \rangle  dx\right) \notag\\
&\qquad \qquad \ge c_1\gamma_0 \fint_{B_{8\xi}(x_0)} (\mu^2 + |\mathrm{D}\mathbf{u}|^2 + |\mathrm{D}\mathbf{w}|^2)^{\frac{p(x)-2}{2}} |\mathrm{D}\mathbf{u} - \mathrm{D}\mathbf{w}|^2 dx,
\end{align}
which yields
\begin{align}
c_1\gamma_0 \fint_{B_{8\xi}(x_0)} & (\mu^2 + |\mathrm{D}\mathbf{u}|^2 + |\mathrm{D}\mathbf{w}|^2)^{\frac{p(x)-2}{2}} |\mathrm{D}\mathbf{u} - \mathrm{D}\mathbf{w}|^2 dx \notag \\
& \le \mathtt{Re} \left(\fint_{B_{8\xi}(x_0)} {\alpha}(x)\langle \mathbb{A}_{p(\cdot)}^{\mu}(x,\mathrm{D}\mathbf{u}) - \mathbb{A}_{p(\cdot)}^{\mu}(x,\mathrm{D}\mathbf{w}), \mathrm{D}\mathbf{g}\rangle dx\right) \notag \\
& \qquad \qquad \qquad + \mathtt{Re} \left(\fint_{B_{8\xi}(x_0)} \langle |\mathbf{F}|^{p(x)-2}\mathbf{F} , \mathrm{D}\mathbf{u}-\mathrm{D}\mathbf{w} -\mathrm{D}\mathbf{g}\rangle dx\right).\label{NEW-1}
\end{align}
Moreover, thanks to assumption~\eqref{elip-cond} and Young's inequality, one bounds
\begin{align}
\mathtt{Re} & \left(\fint_{B_{8\xi}(x_0)} {\alpha}(x) \langle \mathbb{A}_{p(\cdot)}^{\mu}(x,\mathrm{D}\mathbf{u}) - \mathbb{A}_{p(\cdot)}^{\mu}(x,\mathrm{D}\mathbf{w}), \mathrm{D}\mathbf{g}\rangle dx\right) \notag \\
& \qquad \le C \fint_{B_{8\xi}(x_0)} (\mu^2 + |\mathrm{D}\mathbf{u}|^2)^{\frac{p(x)-1}{2}}  |\mathrm{D}\mathbf{g}| dx  + C \fint_{B_{8\xi}(x_0)} (\mu^2 + |\mathrm{D}\mathbf{w}|^2)^{\frac{p(x)-1}{2}} |\mathrm{D}\mathbf{g}| dx \notag \\
& \qquad \le \delta_1 \fint_{B_{8\xi}(x_0)} \left( |\mathrm{D}\mathbf{u}|^{p(x)} + |\mathrm{D}\mathbf{w}|^{p(x)}\right) dx + C({\delta_1}) \fint_{B_{8\xi}(x_0)} (\mu^{p(x)} + |\mathrm{D}\mathbf{g}|^{p(x)}) dx, \notag
\end{align}
for every $\delta_1 \in (0,1)$. In a similar way, there holds
\begin{align*}
\mathtt{Re} & \left(\fint_{B_{8\xi}(x_0)}\langle |\mathbf{F}|^{p(x)-2}\mathbf{F} , \mathrm{D}\mathbf{u}-\mathrm{D}\mathbf{w} - \mathrm{D}\mathbf{g} \rangle dx \right) \\
& \qquad \qquad \le \fint_{B_{8\xi}(x_0)}|\mathbf{F}|^{p(x)-1}|\mathrm{D}\mathbf{u}-\mathrm{D}\mathbf{w} - \mathrm{D}\mathbf{g}| dx \\
& \qquad \qquad \le \delta_1 \fint_{B_{8\xi}(x_0)} |\mathrm{D}\mathbf{u}-\mathrm{D}\mathbf{w}|^{p(x)} dx + C({\delta_1}) \fint_{B_{8\xi}(x_0)} \left( |\mathbf{F}|^{p(x)} + |\mathrm{D}\mathbf{g}|^{p(x)}\right) dx.
\end{align*}
Substituting the above two estimates into~\eqref{NEW-1}, we deduce that
\begin{align}\label{3.8a}
c_1\gamma_0\fint_{B_{8\xi}(x_0)} & (\mu^2 + |\mathrm{D}\mathbf{u}|^2 + |\mathrm{D}\mathbf{w}|^2)^{\frac{p(x)-2}{2}} |\mathrm{D}\mathbf{u} - \mathrm{D}\mathbf{w}|^2 dx \notag\\
& \le \delta_1 \fint_{B_{8\xi}(x_0)} \left(|\mathrm{D}\mathbf{u}|^{p(x)} + |\mathrm{D}\mathbf{w}|^{p(x)}\right) dx + \delta_1 \fint_{B_{8\xi}(x_0)} |\mathrm{D}\mathbf{u}-\mathrm{D}\mathbf{w}|^{p(x)} dx \notag \\
&\qquad\qquad  + C({\delta_1}) \fint_{B_{8\xi}(x_0)} \left(|\mathbf{F}|^{p(x)} + |\mathrm{D}\mathbf{g}|^{p(x)} + 1 \right) dx \notag \\
& \le \delta_1 C\fint_{B_{8\xi}(x_0)} |\mathrm{D}\mathbf{u}|^{p(x)} dx + \delta_1 C\fint_{B_{8\xi}(x_0)} |\mathrm{D}\mathbf{u}-\mathrm{D}\mathbf{w}|^{p(x)} dx \notag \\
&\qquad\qquad  + C({\delta_1}) \fint_{B_{8\xi}(x_0)} \left(|\mathbf{F}|^{p(x)} + |\mathrm{D}\mathbf{g}|^{p(x)} + 1 \right) dx.
\end{align}
Arguing as in the proof of~\eqref{3.4d}, we obtain
\begin{align}\label{4.9a}
\mathfrak{J}_{\mathbf{u}-\mathbf{w}} & := \fint_{B_{8\xi}(x_0)} |\mathrm{D}\mathbf{u}-\mathrm{D}\mathbf{w} |^{p(x)} dx \notag\\
& \le C({\delta_2}) \fint_{B_{8\xi}(x_0)} (\mu^2 + |\mathrm{D}\mathbf{u}|^2 + |\mathrm{D}\mathbf{w}|^2)^{\frac{p(x)-2}{2}} |\mathrm{D}\mathbf{u} - \mathrm{D}\mathbf{w}|^2 dx \notag\\
&\qquad \qquad + \delta_2 \fint_{B_{8\xi}(x_0)}  (\mu^2 + |\mathrm{D}\mathbf{u}|^2 + |\mathrm{D}\mathbf{w}|^2)^{\frac{p(x)}{2}} dx \notag\\
&\le C({\delta_2}) \fint_{B_{8\xi}(x_0)} (\mu^2 + |\mathrm{D}\mathbf{u}|^2 + |\mathrm{D}\mathbf{w}|^2)^{\frac{p(x)-2}{2}} |\mathrm{D}\mathbf{u} - \mathrm{D}\mathbf{w}|^2 dx 
\notag	\\
&\qquad \qquad + \delta_2 C \fint_{B_{8\xi}(x_0)} \left(|\mathrm{D}\mathbf{u}-\mathrm{D}\mathbf{w}|^{p(x)}+|\mathrm{D}\mathbf{u}|^{p(x)} + 1\right) dx,
\end{align}	
for every $\delta_2 \in (0,1)$. Combining~\eqref{3.8a} and~\eqref{4.9a}, one can find suitable values of $\delta_1,\delta_2 \in (0,1)$ depending on $\delta$ such that the following inequality
\begin{align}\label{u-w}
\mathfrak{J}_{\mathbf{u}-\mathbf{w}} & \le \delta \fint_{B_{8\xi}(x_0)}|\mathrm{D}\mathbf{u}|^{p(x)}dx + C(\delta) \fint_{B_{8\xi}(x_0)} \left(|\mathbf{F}|^{p(x)} + |\mathrm{D}\mathbf{g}|^{p(x)} + 1 \right) dx,
\end{align}
holds for any $\delta\in(0,1)$.

{\textit{Step 2: Freezing the coefficient ${\alpha}$.}} Next, let $\mathbf{v} \in \mathbf{w} + W^{1,p(x)}_0(B_{4\xi}(x_0);\mathbb{C}^{N})$ denote the unique solution of the system
\begin{align}\label{3.8}
\begin{cases}
-\mathrm{div}\left({\alpha}_{4\xi}\mathbb{A}_{p(\cdot)}^{\mu}(x,\mathrm{D}\mathbf{v})\right) = 0, & \text{in}\ B_{4\xi}(x_0), \\[6pt]
\mathbf{v} = \mathbf{w}, & \text{on}\ \partial B_{4\xi}(x_0),
\end{cases}
\end{align}
where ${\alpha}_{4\xi} = ({\alpha})_{B_{4\xi}(x_0)}$ denotes the average of ${\alpha}$ over $B_{4\xi}(x_0)$. Testing~\eqref{3.3} and~\eqref{3.8} by $\mathbf{v} - \mathbf{w}$, one gets that 
\begin{align}
\fint_{B_{4\xi}(x_0)} {\alpha}_{4\xi} & \langle \mathbb{A}_{p(\cdot)}^{\mu}(x,\mathrm{D}\mathbf{v})
- \mathbb{A}_{p(\cdot)}^{\mu}(x,\mathrm{D}\mathbf{w}), \mathrm{D}\mathbf{v} - \mathrm{D}\mathbf{w} \rangle dx \notag \\
& \qquad = \fint_{B_{4\xi}(x_0)} \left({\alpha}(x)-{\alpha}_{4\xi}\right)\langle \mathbb{A}_{p(\cdot)}^{\mu}(x,\mathrm{D}\mathbf{w}), \mathrm{D}\mathbf{v} - \mathrm{D}\mathbf{w} \rangle dx.\label{v-w-est1}
\end{align}
Proceeding as in the proof of~\eqref{3.5a}, one similarly obtains that
\begin{align}\label{4.14a}
& \fint_{B_{4\xi}(x_0)} {\alpha}_{4\xi} \langle \mathbb{A}_{p(\cdot)}^{\mu}(x,\mathrm{D}\mathbf{v})
- \mathbb{A}_{p(\cdot)}^{\mu}(x,\mathrm{D}\mathbf{w}), \mathrm{D}\mathbf{v} - \mathrm{D}\mathbf{w} \rangle dx \notag \\
& \qquad \ge \left(c_1 \mathtt{Re}({\alpha}_{4\xi}) - \sqrt{c_2^2-c_1^2}|\mathtt{Im}({\alpha}_{4\xi})| \right) \fint_{B_{4\xi}(x_0)} (\mu^2 + |\mathrm{D}\mathbf{v}|^2 + |\mathrm{D}\mathbf{w}|^2)^{\frac{p(x)-2}{2}} |\mathrm{D}\mathbf{v} - \mathrm{D}\mathbf{w}|^2 dx \notag\\
& \qquad \ge c_1\gamma_0 \fint_{B_{4\xi}(x_0)} (\mu^2 + |\mathrm{D}\mathbf{v}|^2 + |\mathrm{D}\mathbf{w}|^2)^{\frac{p(x)-2}{2}} |\mathrm{D}\mathbf{v} - \mathrm{D}\mathbf{w}|^2 dx. 
\end{align}
We emphasize that the final estimate in~\eqref{4.14a} is a consequence of assumption~\eqref{new-cond}, which guarantees that
\begin{align*}
\mathtt{Re}({\alpha}_{4\xi}) - c_0|\mathtt{Im}({\alpha}_{4\xi})| & = \fint_{B_{4\xi}(x_0)} \mathtt{Re}({\alpha}(x))dx - c_0 \left|\fint_{B_{4\xi}(x_0)} \mathtt{Im}({\alpha}(x))dx\right| \\
& \ge \fint_{B_{4\xi}(x_0)} \mathtt{Re}({\alpha}(x))dx - c_0 \fint_{B_{4\xi}(x_0)} |\mathtt{Im}({\alpha}(x))|dx \\
& \ge \gamma_0.
\end{align*}
Combining~\eqref{v-w-est1} with~\eqref{4.14a}, it yields
\begin{align}
c_1\gamma_0\fint_{B_{4\xi}(x_0)} & (\mu^2 + |\mathrm{D}\mathbf{v}|^2 + |\mathrm{D}\mathbf{w}|^2)^{\frac{p(x)-2}{2}} |\mathrm{D}\mathbf{v} - \mathrm{D}\mathbf{w}|^2 dx \notag \\
& \qquad \le \fint_{B_{4\xi}(x_0)} \left|{\alpha}(x)-{\alpha}_{4\xi}\right| \left|\mathbb{A}_{p(\cdot)}^{\mu}(x,\mathrm{D}\mathbf{w})\right| \left|\mathrm{D}\mathbf{v} - \mathrm{D}\mathbf{w}\right| dx \notag \\
& \qquad \le \fint_{B_{4\xi}(x_0)} \left|{\alpha}(x)-{\alpha}_{4\xi}\right| \left(\mu^2+|\mathrm{D}\mathbf{w}|^2\right)^{\frac{p(x)-1}{2}} \left|\mathrm{D}\mathbf{v} - \mathrm{D}\mathbf{w}\right| dx.\label{u-w-200}
\end{align}
Now, we consider the case $p_{m}<2$. Similar to~\eqref{4.9a}, we infer that
\begin{align}
\mathfrak{J}_{\mathbf{w}-\mathbf{v}}  := \fint_{B_{4\xi}(x_0)} & |\mathrm{D}\mathbf{w} - \mathrm{D}\mathbf{v}|^{p(x)} dx \le \frac{\epsilon}{2}\fint_{B_{4\xi}(x_0)} \big(\mu^{p(x)}+ |\mathrm{D}\mathbf{w}|^{p(x)}\big) dx \notag \\
& \qquad + C\epsilon^{1-\frac{2}{p_{m}}} \fint_{B_{4\xi}(x_0)} (\mu^2 + |\mathrm{D}\mathbf{v}|^2 + |\mathrm{D}\mathbf{w}|^2)^{\frac{p(x)-2}{2}} |\mathrm{D}\mathbf{v} - \mathrm{D}\mathbf{w}|^2 dx, \notag
\end{align}
for any $\epsilon\in(0,1)$. Combining this inequality with~\eqref{u-w-200} and then applying Young's inequality with $\hat{\epsilon}=\epsilon^{\frac{2}{p_{m}}-1}$, we obtain
\begin{align}
\mathfrak{J}_{\mathbf{w}-\mathbf{v}} &\le
\frac{\epsilon}{2}\fint_{B_{4\xi}(x_0)} \big(\mu^{p(x)}+ |\mathrm{D}\mathbf{w}|^{p(x)}\big) dx  + \frac{\epsilon^{1-\frac{2}{p_{m}}}\hat{\epsilon}}{2} \mathfrak{J}_{\mathbf{w}-\mathbf{v}} \notag \\
& \qquad  + C \frac{\epsilon^{1-\frac{2}{p_{m}}}}{\hat{\epsilon}^{\frac{1}{p_{m}-1}}}  \fint_{B_{4\xi}(x_0)} \left|{\alpha}(x)-{\alpha}_{4\xi}\right|^{\frac{p(x)}{p(x)-1}} \left(\mu^2+|\mathrm{D}\mathbf{w}|^2\right)^{\frac{p(x)}{2}} dx \notag \\
&\le \frac{\epsilon}{2}\fint_{B_{4\xi}(x_0)} \big(\mu^{p(x)}+ |\mathrm{D}\mathbf{w}|^{p(x)}\big) dx  + \frac{1}{2} \mathfrak{J}_{\mathbf{w}-\mathbf{v}} \notag \\
& \qquad + C\epsilon^{\frac{p_{m}-2}{p_{m}-1}} \fint_{B_{4\xi}(x_0)} \left|{\alpha}(x)-{\alpha}_{4\xi}\right|^{\frac{p(x)}{p(x)-1}} \left(\mu^2+|\mathrm{D}\mathbf{w}|^2\right)^{\frac{p(x)}{2}} dx, \notag
\end{align} 
which leads to
\begin{align}
\mathfrak{J}_{\mathbf{w}-\mathbf{v}} &\le \epsilon\fint_{B_{4\xi}(x_0)} \big(\mu^{p(x)}+ |\mathrm{D}\mathbf{w}|^{p(x)}\big) dx \notag \\
& \qquad + C\epsilon^{\frac{p_{m}-2}{p_{m}-1}} \fint_{B_{4\xi}(x_0)} \left|{\alpha}(x)-{\alpha}_{4\xi}\right|^{\frac{p(x)}{p(x)-1}} \left(\mu^2+|\mathrm{D}\mathbf{w}|^2\right)^{\frac{p(x)}{2}} dx. \label{v-w-300}
\end{align}
By the higher integrability result in Lemma~\ref{lem-higher}, there exists $\theta_0>1$ such that
\begin{align}\label{RH-w}
\left(\fint_{B_{4\xi}(x_0)}|\mathrm{D}\mathbf{w}|^{\theta p(x)} dx\right)^{\frac{1}{\theta}} \le C \fint_{B_{8\xi}(x_0)}{(|\mathrm{D}\mathbf{w}|^{p(x)}+1) dx},
\end{align}
for every $0< \theta \le \theta_0$. Completely similarly, the function $\mathbf{v}$ also satisfies a corresponding reverse H\"older inequality. Without loss of generality, we also assume that the following inequality holds for all $0< \theta \le \theta_0$:
\begin{align}\label{RH-v}
\left(\fint_{B_{2\xi}(x_0)}|\mathrm{D}\mathbf{v}|^{\theta p(x)} dx\right)^{\frac{1}{\theta}} \le C \fint_{B_{4\xi}(x_0)}{(|\mathrm{D}\mathbf{v}|^{p(x)}+1) dx}.
\end{align}
To estimate the last term on the $\mathtt{RHS}$ of~\eqref{v-w-300}, we use H\"older's inequality to yield
\begin{align}
& \mathfrak{J}_{\mathbf{w}-\mathbf{v}} \le \epsilon\fint_{B_{4\xi}(x_0)} \big(\mu^{p(x)}+ |\mathrm{D}\mathbf{w}|^{p(x)}\big) dx \notag \\
& \quad  + C\epsilon^{\frac{p_{m}-2}{p_{m}-1}} \left(\fint_{B_{4\xi}(x_0)} \left|{\alpha}(x)-{\alpha}_{4\xi}\right|^{\frac{p(x)\theta}{(p(x)-1)(\theta-1)}} dx \right)^{\frac{\theta-1}{\theta}} \left(\fint_{B_{4\xi}(x_0)}\left(\mu^2+|\mathrm{D}\mathbf{w}|^2\right)^{\frac{p(x)\theta}{2}} dx\right)^{\frac{1}{\theta}}. \notag
\end{align}
Thanks to reverse H\"older inequality~\eqref{RH-w} and noting that the function ${\alpha}$ is bounded, it follows that
\begin{align}\label{v-w-400}
\mathfrak{J}_{\mathbf{w}-\mathbf{v}} \le C\left(\epsilon + \epsilon^{\frac{p_{m}-2}{p_{m}-1}} \left([{\alpha}]^{r_0}_{\mathrm{BMO}}\right)^{\frac{\theta-1}{\theta}}\right)\fint_{B_{8\xi}(x_0)}\left(|\mathrm{D}\mathbf{w}|^{p(x)}+1\right) dx.
\end{align}
Choosing $\epsilon$ satisfying $\epsilon = \epsilon^{\frac{p_{m}-2}{p_{m}-1}} \left([{\alpha}]^{r_0}_{\mathrm{BMO}}\right)^{\frac{\theta-1}{\theta}}$, or $\epsilon = \left([{\alpha}]^{r_0}_{\mathrm{BMO}} \right)^{\frac{(\theta-1)(p_{m}-1)}{\theta} }$ in~\eqref{v-w-400}, one gets
\begin{align}\label{v-w-a}
\mathfrak{J}_{\mathbf{w}-\mathbf{v}} \le C\left([{\alpha}]^{r_0}_{\mathrm{BMO}}\right)^{\frac{(\theta-1)(p_{m}-1)}{\theta}}\fint_{B_{8\xi}(x_0)}\left(|\mathrm{D}\mathbf{w}|^{p(x)}+1\right) dx.
\end{align}
Here, note that $\epsilon \in(0,1)$ provided $[{\alpha}]^{r_0}_{\mathrm{BMO}} \le d_{\mathrm{BMO}}$ is small enough. In the case $p_{m}\ge 2$, we have
\begin{align}
\mathfrak{J}_{\mathbf{w}-\mathbf{v}} \le C\fint_{B_{4\xi}(x_0)} (\mu^2 + |\mathrm{D}\mathbf{v}|^2 + |\mathrm{D}\mathbf{w}|^2)^{\frac{p(x)-2}{2}} |\mathrm{D}\mathbf{v} - \mathrm{D}\mathbf{w}|^2 dx. \notag
\end{align}
Thus, a similar estimate to~\eqref{v-w-a} can also be obtained for this case
\begin{equation}
\mathfrak{J}_{\mathbf{w}-\mathbf{v}} \le C\left([{\alpha}]^{r_0}_{\mathrm{BMO}}\right)^{\frac{\theta-1}{\theta}}\fint_{B_{8\xi}(x_0)}\left(|\mathrm{D}\mathbf{w}|^{p(x)}+1\right) dx.\label{v-w-a-new}
\end{equation}
Taking into account~\eqref{v-w-a} and~\eqref{v-w-a-new} along with the following fact
\begin{align}\label{est-w-new}
\fint_{B_{8\xi}(x_0)} |\mathrm{D}\mathbf{w}|^{p(x)} dx \le C \left(\fint_{B_{8\xi}(x_0)} |\mathrm{D}\mathbf{u}|^{p(x)} dx + \fint_{B_{8\xi}(x_0)} |\mathbf{F}|^{p(x)} + |\mathrm{D}\mathbf{g}|^{p(x)} dx + 1\right), 
\end{align}
we conclude that
\begin{align}\label{v-w-500}
\mathfrak{J}_{\mathbf{w}-\mathbf{v}} & \le C\left([{\alpha}]^{r_0}_{\mathrm{BMO}}\right)^{\vartheta}\fint_{B_{8\xi}(x_0)} |\mathrm{D}\mathbf{u}|^{p(x)} dx  + C \fint_{B_{8\xi}(x_0)} \left(|\mathbf{F}|^{p(x)} + |\mathrm{D}\mathbf{g}|^{p(x)} + 1\right) dx,
\end{align}
where $\vartheta$ is a constant given by
\begin{equation*}
\vartheta = \frac{(\theta-1)\min\{p_{m}-1,1\}}{\theta} \in (0,1).
\end{equation*}

{\textit{Step 3: Localizing and freezing the exponent $p$.}} Next, we introduce the comparison function $\mathbf{z} \in \mathbf{v} + W_0^{1,p_2}(B_{2\xi}(x_0);\mathbb{C}^N)$ as the unique solution to problem
\begin{align}\label{4.19}
\begin{cases}
-\mathrm{div}\left({\alpha}_{4\xi}\mathbb{A}_{p_2}^{\mu}(\mathrm{D}\mathbf{z})\right) = 0, & \text{in}\ B_{2\xi}(x_0), \\[6pt]
\mathbf{z} = \mathbf{v}, & \text{on}\ \partial B_{2\xi}(x_0),
\end{cases}
\end{align}
where $p_2 :=\displaystyle{\sup_{x\in B_{2\xi}(x_0)}p(x)}$ and the new operator $\mathbb{A}_{p_2}^{\mu}: \mathbb{C}^{N\times n} \to \mathbb{C}^{N\times n}$ is defined by
\begin{align}
\mathbb{A}_{p_2}^{\mu}(\eta) := (\mu^2 + |\eta|^{2})^{\frac{p_2-2}{2}}\eta, \quad \eta \in \mathbb{C}^{N\times n}.\notag
\end{align}
Testing~\eqref{3.8} and~\eqref{4.19} by $\mathbf{z} - \mathbf{v}$, we obtain
\begin{align}\label{v-z-test}
\fint_{B_{2\xi}(x_0)} {\alpha}_{4\xi} & \langle \mathbb{A}_{p_2}^{\mu}(\mathrm{D}\mathbf{z})
- \mathbb{A}_{p_2}^{\mu}(\mathrm{D}\mathbf{v}), \mathrm{D}\mathbf{z} - \mathrm{D}\mathbf{v} \rangle dx \notag \\
& \qquad = \fint_{B_{2\xi}(x_0)} {\alpha}_{4\xi}\langle \mathbb{A}_{p(\cdot)}^{\mu}(x,\mathrm{D}\mathbf{v})-\mathbb{A}_{p_2}^{\mu}(\mathrm{D}\mathbf{v}), \mathrm{D}\mathbf{z} - \mathrm{D}\mathbf{v} \rangle dx.
\end{align}
In the same manner as the proof of~\eqref{3.5a}, we have
\begin{align}\notag
K:=\mathtt{Re} & \left(\fint_{B_{2\xi}(x_0)}  {\alpha}_{4\xi}\langle \mathbb{A}_{p_2}^{\mu}(\mathrm{D}\mathbf{z}) - \mathbb{A}_{p_2}^{\mu}(\mathrm{D}\mathbf{v}), \mathrm{D}\mathbf{z} - \mathrm{D}\mathbf{v} \rangle dx\right)\\
& \qquad \ge c_1\gamma_0 \fint_{B_{2\xi}(x_0)} (\mu^2 + |\mathrm{D}\mathbf{z}|^2 + |\mathrm{D}\mathbf{v}|^2)^{\frac{p_2-2}{2}} |\mathrm{D}\mathbf{z} - \mathrm{D}\mathbf{v}|^2 dx. \label{est-K-1}
\end{align}
Similar to the preceding argument, we only need to consider the case $p_{m} < 2$; the remaining case is simpler and can be omitted. Then, for any $\psi\in(0,1)$, we obtain
\begin{align}\label{4.23}
\mathfrak{J}_{\mathbf{v}-\mathbf{z}} := \fint_{B_{2\xi}(x_0)} |\mathrm{D}\mathbf{v} - \mathrm{D}\mathbf{z}|^{p_2} dx
&\le \frac{\psi}{2}\fint_{B_{2\xi}(x_0)} \big(\mu^{p_2}+ |\mathrm{D}\mathbf{v}|^{p_2}\big) dx \notag \\
&\quad + C\psi^{1-\frac{2}{p_{m}}} \fint_{B_{2\xi}(x_0)} (\mu^2 + |\mathrm{D}\mathbf{z}|^2 + |\mathrm{D}\mathbf{v}|^2)^{\frac{p_2-2}{2}} |\mathrm{D}\mathbf{z} - \mathrm{D}\mathbf{v}|^2 dx \notag\\
&\le \frac{\psi}{2}\fint_{B_{2\xi}(x_0)} \big(\mu^{p_2}+ |\mathrm{D}\mathbf{v}|^{p_2}\big) dx + C\psi^{1-\frac{2}{p_{m}}} K.
\end{align}
In view of~\eqref{v-z-test} and~\eqref{est-K-1}, $K$ can be estimated by
\begin{align}
K&\le C\fint_{B_{2\xi}(x_0)} \left|(\mu^2 + |\mathrm{D}\mathbf{v}|^{2})^{\frac{p(x)-2}{2}}-(\mu^2 + |\mathrm{D}\mathbf{v}|^{2})^{\frac{p_2-2}{2}}\right| |\mathrm{D}\mathbf{v}||\mathrm{D}\mathbf{z}-\mathrm{D}\mathbf{v}| dx \notag\\
&\le C\fint_{B_{2\xi}(x_0)} \left|\phi(p(x))-\phi(p_2)\right||\mathrm{D}\mathbf{z}-\mathrm{D}\mathbf{v}| dx,\label{4.34-abc}
\end{align}
where the function $\phi:(1,\infty)\to\mathbb{R}$ is defined  by
\begin{align}\notag
\phi(t)= (\mu^2 + |\mathrm{D}\mathbf{v}|^{2})^{\frac{t-1}{2}}, \quad t > 1.
\end{align}
Differentiating $\phi$ with respect to $t$ gives
\begin{align}\notag
\phi'(t) = \frac{1}{2} (\mu^2+|\mathrm{D}\mathbf{v}|^2)^{\frac{t-1}{2}}\ln\big(\mu^2+|\mathrm{D}\mathbf{v}|^2\big).
\end{align}
The Mean Value Theorem yields a number $\zeta(x)$ lying between $p(x)$ and $p_2$ for which
\begin{align}
\phi(p(x))-\phi(p_2) &=\phi'(\zeta(x))(p(x)-p_2) \notag\\
&=\frac{1}{2}\left(p(x)-p_2\right) (\mu^2+|\mathrm{D}\mathbf{v}|^2)^{\frac{\zeta(x)-1}{2}} \ln(\mu^2+|\mathrm{D}\mathbf{v}|^2).\notag
\end{align}
By splitting the analysis into two cases, $0 \le t \le 1$ and $t > 1$, it follows that the following inequalities
\begin{align}
t^{\frac{\zeta(x)-1}{2}}|\ln t|&\le \sup_{0\le t\le 1}\left(- t^{\frac{\zeta(x)-1}{2}}\ln t\right)+ t^{\frac{p_2-1}{2}}\ln (e+t) \notag\\
&=\frac{2}{(\zeta(x)-1)e}+ t^{\frac{p_2-1}{2}}\ln (e+t) \notag\\
&\le \frac{2}{(p_{m}-1)e}+ t^{\frac{p_2-1}{2}}\ln (e+t),\notag
\end{align}
hold for all $t \ge 0$. Consequently,
\begin{align}\label{4.34-new}
|\phi(p(x))-\phi(p_2)| \le C\omega(4\xi) \left[1+(\mu^2+|\mathrm{D}\mathbf{v}|^2)^{\frac{p_2-1}{2}}\ln\left(e+\mu^2+|\mathrm{D}\mathbf{v}|^2\right)\right].
\end{align}
Substituting~\eqref{4.34-new} into~\eqref{4.34-abc}, it yields
\begin{align}\label{4.34}
K&\le C\omega(4\xi)\fint_{B_{2\xi}(x_0)} \left[1+(\mu^2+|\mathrm{D}\mathbf{v}|^2)^{\frac{p_2-1}{2}}\ln\left(e+\mu^2+|\mathrm{D}\mathbf{v}|^2\right)\right] |\mathrm{D}\mathbf{z}-\mathrm{D}\mathbf{v}|dx\notag \\
&\le C\omega(4\xi)\fint_{B_{2\xi}(x_0)} \left[1+|\mathrm{D}\mathbf{v}|^{p_2-1}\ln\left(e+|\mathrm{D}\mathbf{v}|\right)\right] |\mathrm{D}\mathbf{z}-\mathrm{D}\mathbf{v}|dx.
\end{align}
We recall that for any $\varepsilon>0$, there exists constants $C>0$ depending on $\varepsilon,p_{m},p_{M}$ such that
\begin{equation}\label{3.17}
|t_1||t_2|^{p(x)-1}\ln (e+|t_2|) \le \varepsilon |t_1|^{p(x)}\ln (e+|t_1|) + C |t_2|^{p(x)}\ln (e+|t_2|),
\end{equation}
for all $t_1,t_2\in\mathbb{R}$. This inequality is well-known as Young's inequality associated with the Musielak--Orlicz function $(x,t) \mapsto \vert{}t\vert{}^{p(x)}\ln (e+t)$ on $\Omega\times\mathbb{R}^{+}$. Applying~\eqref{3.17}, we obtain
\begin{align}\label{4.36}
&\fint_{B_{2\xi}(x_0)} |\mathrm{D}\mathbf{v}|^{p_2-1}\ln\left(e+|\mathrm{D}\mathbf{v}|\right) |\mathrm{D}\mathbf{z}-\mathrm{D}\mathbf{v}|dx \notag\\
&\qquad\le C\left(\fint_{B_{2\xi}(x_0)} |\mathrm{D}\mathbf{v}|^{p_2}\ln\left(e+|\mathrm{D}\mathbf{v}|\right) dx + \fint_{B_{2\xi}(x_0)} |\mathrm{D}\mathbf{z}|^{p_2}\ln\left(e+|\mathrm{D}\mathbf{z}|\right)dx\right).
\end{align}
Furthermore, using the classical version of Young's inequality, it yields
\begin{align}\label{4.37}
\fint_{B_{2\xi}(x_0)} |\mathrm{D}\mathbf{z}-\mathrm{D}\mathbf{v}| dx &\le C\left( 1+ \fint_{B_{2\xi}(x_0)} |\mathrm{D}\mathbf{v}|^{p_2}+|\mathrm{D}\mathbf{z}|^{p_2} dx \right).
\end{align}
Substituting~\eqref{4.36} and~\eqref{4.37} into~\eqref{4.34}, one gets
\begin{align}\label{4.38}
K&\le C\omega(4\xi) \left(1+\fint_{B_{2\xi}(x_0)} |\mathrm{D}\mathbf{v}|^{p_2}\ln\left(e+|\mathrm{D}\mathbf{v}|\right) dx + \fint_{B_{2\xi}(x_0)} |\mathrm{D}\mathbf{z}|^{p_2}\ln\left(e+|\mathrm{D}\mathbf{z}|\right)dx\right) \notag \\
& =: C\omega(4\xi) \left(1 + K_1 + K_2\right).
\end{align}

To estimate the $\mathtt{RHS}$ of~\eqref{4.38}, we recall the following result, which can be found in~\cite[Lemma 2.10]{PN-JMAA-25} or~\cite[Lemma 3.13]{PN-JGEA-25}. Let $\delta>1$, there exists $C(\delta)>0$ such that
\begin{equation}\label{3.19}
\int_B |f(x)|\ln\big(e+{|f(x)|}/{(f)_B}\big) dx \le C(\delta) \left( \int_B |f(x)|^{\delta} dx \right)^{\frac{1}{\delta}},
\end{equation}
for every $f\in L^{\delta}(B)$ and any ball $B$ in $\mathbb{R}^n$. Denoting $(\mathrm{D}\mathbf{v})^{p_2}_{2\xi} = (|\mathrm{D}\mathbf{v}|^{p_2})_{B_{2\xi}(x_0)}$, we now estimate $K_1$ by considering two cases $(\mathrm{D}\mathbf{v})^{p_2}_{2\xi}<1$ and $(\mathrm{D}\mathbf{v})^{p_2}_{2\xi}\ge1$. In the first case $(\mathrm{D}\mathbf{v})^{p_2}_{2\xi}<1$, thanks to~\eqref{3.19}, there holds
\begin{align}
K_1 := \fint_{B_{2\xi}(x_0)} |\mathrm{D}\mathbf{v}|^{p_2}\ln\left(e+|\mathrm{D}\mathbf{v}|\right) dx
&\le 2\fint_{B_{2\xi}(x_0)} |\mathrm{D}\mathbf{v}|^{p_2}\ln\left(e+ |\mathrm{D}\mathbf{v}|^{p_2}\right) dx \notag\\ 
&\le 2\fint_{B_{2\xi}(x_0)} |\mathrm{D}\mathbf{v}|^{p_2}\ln\left(e+ \frac{|\mathrm{D}\mathbf{v}|^{p_2}}{(\mathrm{D}\mathbf{v})^{p_2}_{2\xi}}\right) dx \notag\\
&\le C\left(\fint_{B_{2\xi}(x_0)} |\mathrm{D}\mathbf{v}|^{p_2\theta}dx\right)^\frac{1}{\theta}.\label{est-K1-1}
\end{align}
The log-H\"older continuity~\eqref{eq-log-holder} yields that
\begin{align}\notag
p_2\le p(x)+\omega(8\xi) \le p(x)(1+\omega(8\xi)), \mbox{ for all } x\in B_{4\xi}(x_0).
\end{align}
Then, by the continuity of $\omega$, we may choose $\theta$ sufficiently close to $1$ such that $(1+\omega(8\xi)) \theta \le \theta_0$, and apply the reverse H\"older inequality~\eqref{RH-v} to obtain
\begin{align}\label{4.46a}
\left(\fint_{B_{2\xi}(x_0)} |\mathrm{D}\mathbf{v}|^{p_2\theta}dx\right)^\frac{1}{\theta}&\le1+\left(\fint_{B_{2\xi}(x_0)} |\mathrm{D}\mathbf{v}|^{p(x)(1+\omega(8\xi))\theta}dx\right)^\frac{1}{\theta}\notag\\
&\le 1+ \left(\fint_{B_{4\xi}(x_0)} |\mathrm{D}\mathbf{v}|^{p(x)}dx\right)^{1+\omega(8\xi)}.
\end{align}
In view of the global estimate~\eqref{eq-global} in Theorem~\ref{theo-exist}, together with~\eqref{u-w} and~\eqref{v-w-500}, we observe
\begin{align}\label{4.47a}
\int_{B_{4\xi}(x_0)}|\mathrm{D}\mathbf{v}|^{p(x)} dx\le C,
\end{align}
which, combined with~\eqref{eq-kappa}, implies that
\begin{align}
\left(\fint_{B_{4\xi}(x_0)} |\mathrm{D}\mathbf{v}|^{p(x)}dx\right)^{\omega(8\xi)}&= \left(\frac{C}{(8\xi)^n}\int_{B_{4\xi}(x_0)} |\mathrm{D}\mathbf{v}|^{p(x)}dx\right)^{\omega(8\xi)} \notag \\
& \le Ce^{n\ln\left(\frac{1}{8\xi}\right)\omega(8\xi)} \notag \\
& \le C.\notag
\end{align}
Inserting this into~\eqref{4.46a} yields
\begin{align}\label{4.48}
\left(\fint_{B_{2\xi}(x_0)} |\mathrm{D}\mathbf{v}|^{p_2\theta}dx\right)^\frac{1}{\theta} \le C\left(1+\fint_{B_{4\xi}(x_0)} |\mathrm{D}\mathbf{v}|^{p(x)}dx\right).
\end{align}
Substituting~\eqref{4.46a} and~\eqref{4.48} into~\eqref{est-K1-1}, we obtain that
\begin{align}\label{est-K1-2}
K_1 = \fint_{B_{2\xi}(x_0)} |\mathrm{D}\mathbf{v}|^{p_2}\ln\left(e+|\mathrm{D}\mathbf{v}|\right) dx \le C\left(1+\fint_{B_{4\xi}(x_0)} |\mathrm{D}\mathbf{v}|^{p(x)}dx\right).
\end{align}
In the remain case $(\mathrm{D}\mathbf{v})^{p_2}_{2\xi}\ge1$, using fundamental computations, we can estimate as follows
\begin{align}
K_1 &\le 2\fint_{B_{2\xi}(x_0)} |\mathrm{D}\mathbf{v}|^{p_2}\ln\left(e(\mathrm{D}\mathbf{v})^{p_2}_{2\xi}+|\mathrm{D}\mathbf{v}|^{p_2}\right) \notag\\
&=2\fint_{B_{2\xi}(x_0)} |\mathrm{D}\mathbf{v}|^{p_2}\ln\left(e+ \frac{|\mathrm{D}\mathbf{v}|^{p_2}}{(\mathrm{D}\mathbf{v})^{p_2}_{2\xi}}\right) dx + \ln((\mathrm{D}\mathbf{v})^{p_2}_{2\xi})\fint_{B_{2\xi}(x_0)}|\mathrm{D}\mathbf{v}|^{p_2}dx \notag\\
&\le C\left(1+\ln((\mathrm{D}\mathbf{v})^{p_2}_{2\xi})\right)\left(1+\fint_{B_{4\xi}(x_0)} |\mathrm{D}\mathbf{v}|^{p(x)}dx\right).\notag
\end{align}
By~\eqref{4.47a}, it follows that
\begin{align}
1+\ln(|\mathrm{D}\mathbf{v}|_{2\xi}^{p_2}) &= 1+ \ln\left( \int_{B_{2\xi}(x_0)}|\mathrm{D}\mathbf{v}|^{p_2} dx \right) -\ln|B_{2\xi}(x_0)| \notag\\
&\le C+n\ln\left(\frac{1}{2\xi}\right) \notag \\
& \le C\ln\left(\frac{1}{4\xi}\right),\notag
\end{align}
provided that $\xi<1/4$. Consequently,
\begin{align}
K_1 \le C\ln\left(\frac{1}{4\xi}\right)\left(1+\fint_{B_{4\xi}(x_0)} |\mathrm{D}\mathbf{v}|^{p(x)}dx\right).\label{est-K1-3}
\end{align}
A combination of the estimates in~\eqref{est-K1-2} and~\eqref{est-K1-3} allows us to conclude that~\eqref{est-K1-3} holds in both cases.

We next estimate the second term $K_2 = \fint_{B_{2\xi}(x_0)} |\mathrm{D}\mathbf{z}|^{p_2}\ln\left(e+|\mathrm{D}\mathbf{z}|\right)dx$. By testing~\eqref{4.19} by $\mathbf{z} - \mathbf{v}$, it is easy to show that
\begin{align}\label{4.52}
\fint_{B_{2\xi}(x_0)} |\mathrm{D}\mathbf{z}|^{p_2}dx \le C\left(1+\fint_{B_{2\xi}(x_0)} |\mathrm{D}\mathbf{v}|^{p_2}dx\right).	
\end{align}
Then, thanks to the Calder\'on-Zygmund estimate in~\cite[Theorem 1.4]{CNP-27}, one obtains
\begin{align}\notag
\left(\fint_{B_{2\xi}(x_0)} |\mathrm{D}\mathbf{z}|^{p_2\theta}dx\right)^\frac{1}{\theta}
&\le \fint_{B_{2\xi}(x_0)} (1+|\mathrm{D}\mathbf{z}|^{p_2})dx + \left(\fint_{B_{2\xi}(x_0)} |\mathrm{D}\mathbf{v}|^{p_2\theta} dx\right)^\frac{1}{\theta} \\
&\le C\left(1+\fint_{B_{4\xi}(x_0)} |\mathrm{D}\mathbf{v}|^{p(x)}dx\right).\notag
\end{align}
Thus, similarly to~\eqref{est-K1-3}, it is possible to check that
\begin{align}\label{est-K2}
K_2 &\le C\ln\left(\frac{1}{4\xi}\right)\left(1+\fint_{B_{4\xi}(x_0)} |\mathrm{D}\mathbf{v}|^{p(x)}dx\right).
\end{align}	
Hence, substituting~\eqref{est-K1-3} and~\eqref{est-K2} into~\eqref{4.38}, it yields
\begin{align}\notag
K &\le C\omega(4\xi)\ln\left(\frac{1}{4\xi}\right)\left(1+ \fint_{B_{4\xi}(x_0)}|\mathrm{D}\mathbf{v}|^{p(x)}dx\right) \\
& \le C\kappa \left(1+ \fint_{B_{4\xi}(x_0)}|\mathrm{D}\mathbf{v}|^{p(x)}dx\right). \label{est-K-final}	
\end{align}
We emphasize that the last inequality comes from the assumption~\eqref{eq-kappa}. Inserting~\eqref{est-K-final} into~\eqref{4.23}, we get that
\begin{align} 
\mathfrak{J}_{\mathbf{v}-\mathbf{z}}  & \le 1 + \fint_{B_{2\xi}(x_0)} |\mathrm{D}\mathbf{z} - \mathrm{D}\mathbf{v}|^{p_2} dx \notag \\ 
&\le 1 + \frac{\psi}{2}\fint_{B_{2\xi}(x_0)} \big(\mu^{p_2} + |\mathrm{D}\mathbf{v}|^{p_2}\big) dx  + C\psi^{1-\frac{2}{p_{m}}}\kappa \left(1 + \fint_{B_{4\xi}(x_0)} |\mathrm{D}\mathbf{v}|^{p(x)} dx\right).\notag
\end{align}
By choosing a suitable $\psi$ analogously to the choice of $\kappa$, we obtain
\begin{align}\label{v-z-0}
\mathfrak{J}_{\mathbf{v}-\mathbf{z}} \le 1+C\kappa^{\hat{\vartheta}}\left(1+ \fint_{B_{4\xi}(x_0)}|\mathrm{D}\mathbf{v}|^{p(x)}dx\right),
\end{align}
where the constant $\hat{\vartheta}$ is determined by
\begin{align}\notag
\hat{\vartheta}=\min\left\{1,\frac{p_{m}}{2}\right\}\in(0,1].
\end{align}
Combining~\eqref{v-z-0} with~\eqref{est-w-new} and the following standard comparison
\begin{align*}
\fint_{B_{4\xi}(x_0)}|\mathrm{D}\mathbf{v}|^{p(x)}dx \le C \left(1 + \fint_{B_{4\xi}(x_0)}|\mathrm{D}\mathbf{w}|^{p(x)}dx\right),
\end{align*}
we obtain
\begin{align}\label{v-z}
\mathfrak{J}_{\mathbf{v}-\mathbf{z}} &\le C\kappa^{\hat{\vartheta}} \fint_{B_{8\xi}(x_0)}|\mathrm{D}\mathbf{u}|^{p(x)}dx  + C \fint_{B_{8\xi}(x_0)} \left(|\mathbf{F}|^{p(x)} + |\mathrm{D}\mathbf{g}|^{p(x)} + 1\right)dx.
\end{align}
Using estimate~\eqref{v-z} together with~\eqref{u-w} and~\eqref{v-w-500}, we arrive at~\eqref{Comp-ineq}.

{\textit{Step 4: Inheriting results from the real-valued system.}} Finally, by setting the real-valued vector $\widehat{\mathbf{z}} = (\mathtt{Re}(\mathbf{z}),\mathtt{Im}(\mathbf{z}))\in\mathbb{R}^{2N}$, it follows from~\eqref{4.19} that $\widehat{\mathbf{z}}$ solves the real-valued system with constant coefficients
\begin{align*}
-\mathrm{div}\left((\mu^2 + |\mathrm{D}\widehat{\mathbf{z}}|^{2})^{\frac{p_2-2}{2}}\mathrm{D}\widehat{\mathbf{z}}\right) = 0, \quad \text{in}\ B_{2\xi}(x_0).
\end{align*}
In light of Uhlenbeck's classical regularity results~\cite{U77} for $p$-Laplace-type systems, the gradient $\mathrm{D}\widehat{\mathbf{z}}$ is locally bounded. Specifically,
\begin{align}\notag
\sup_{x \in B_{\xi}(x_0)} |\mathrm{D}\widehat{\mathbf{z}}(x)|^{p_2} \le C \fint_{B_{2\xi}(x_0)}{(|\mathrm{D}\widehat{\mathbf{z}}|^{p_2}+ \mu^{p_2}) dx}.
\end{align}
Since $|\mathrm{D}\widehat{\mathbf{z}}|=|\mathrm{D}\mathbf{z}|$, this inequality can be equivalently rewritten as
\begin{align}\label{sup-1}
\sup_{x \in B_{\xi}(x_0)} |\mathrm{D}\mathbf{z}(x)|^{p_2} \le C \fint_{B_{2\xi}(x_0)}{(|\mathrm{D}\mathbf{z}|^{p_2}+ \mu^{p_2}) dx}.
\end{align}
On the other hand, it follows from~\eqref{u-w},~\eqref{v-w-500} and~\eqref{4.52} that
\begin{align}
\fint_{B_{2\xi}(x_0)}|\mathrm{D}\mathbf{z}|^{p_2} dx&\le 	C\fint_{B_{2\xi}(x_0)}\left(|\mathrm{D}\mathbf{v}|^{p_2} +1\right)dx \notag
\\& \le C\fint_{B_{4\xi}(x_0)}\left(|\mathrm{D}\mathbf{v}|^{p(x)} +1\right)dx \notag\\
&\le C \fint_{B_{8\xi}(x_0)}|\mathrm{D}\mathbf{u}|^{p(x)}dx + C\fint_{\Omega_{8\xi}(x_0)}\left(|\mathbf{F}|^{p(x)} + |\mathrm{D}\mathbf{g}|^{p(x)} + 1\right)dx.\label{sup-2}
\end{align}	
We may deduce~\eqref{ReH-ineq} from~\eqref{sup-1} and~\eqref{sup-2}, observing that 
$$|\mathrm{D}\mathbf{z}(x)|^{p(x)} \le 1 + |\mathrm{D}\mathbf{z}(x)|^{p_2}, \mbox{ for all } x \in B_{\xi}(x_0).$$ 
To finish the proof, it remains to consider the boundary case $B_{8\xi}(x_0)\cap\partial\Omega\neq\emptyset$. Here the assumption $(\epsilon_0,r_0)$-Reifenberg flat on domain $\Omega$ is prescribed, where $\epsilon_0=\epsilon_0(\mathrm{data})>0$ sufficiently small, together with the log-H\"older continuity of $p(\cdot)$ and the smallness of the BMO seminorm of $\alpha$ (through $(\mathtt{AH})$). The ingredients specific to the complex-coefficient setting, namely the ellipticity condition and the resulting comparison estimates, have already been treated in the interior case above. In the geometric part of the argument, the boundary estimates on Reifenberg flat domains follow the same lines as in the real-coefficient case. To help the reader follow the argument, we summarize some of the main differences between the estimates near the boundary and the interior estimates. Further details of this boundary analysis can be found in~\cite{BW2004} or~\cite{TN23}. 

Since $\Omega$ is $(\epsilon_0,r_0)$-Reifenberg flat, $\Omega$ satisfies the measure density condition. In order words, there exists a constant $c=c(n,\epsilon_0)>0$ such that the following inequality
\begin{align*}
\min\left\{\frac{\left|B_{r}(y)\cap \Omega\right|}{\left|B_{r}(y)\right|}, \ \frac{\left|B_{r}(y)\cap \left(\mathbb{R}^n\setminus \Omega\right)\right|}{\left|B_{r}(y)\right|}\right\} \ge c(n,\epsilon_0)
\end{align*}
holds for every $0<r<r_0$ and $y \in \Omega$.   On the other hand, for some $y_0 \in B_{8\xi}(x_0)\cap\partial\Omega$, there exists a coordinate system $\{y_1,y_2,\dots,y_n\}$, with new origin $\mathbf{0}\in\Omega$, such that $y_0 = \left(0,0,\dots,0,-2\epsilon_0^{\prime} \xi\right)$ and
\begin{align*}
B_{2\xi}(\mathbf{0})\cap\left\{y_n>-4\epsilon_0^{\prime} \xi\right\} \supset \Omega_{2\xi}:= \Omega \cap B_{2\xi}(\mathbf{0}) \supset \big[B_{2\xi}(\mathbf{0})\big]^+,
\end{align*}
where $\epsilon_0^{\prime} := \frac{\epsilon_0}{1-\epsilon_0}$. The measure density condition allows us to establish the boundary version of Lemma~\ref{lem-higher}. We then repeat Steps~1-4 of the preceding argument in the boundary setting, replacing the interior balls $B_r(x_0)$ by the corresponding intersections $\Omega_r(x_0):=\Omega\cap B_r(x_0)$. The only crucial modification is that system~\eqref{4.19}  is replaced by the following problem on a half-ball, obtained after a suitable choice of coordinates and a further comparison argument that uses the smallness of $\epsilon_0$:
\begin{align}\notag 
-\mathrm{div}\left({\alpha}_{4\xi}\mathbb{A}_{p_2}^{\mu}(\mathrm{D}\mathbf{z})\right) = 0 \ \text{in}\ \big[B_{2\xi}(\mathbf{0})\big]^+, \mbox{ and } \ \ \mathbf{z} = 0 \ \text{ on }\ B_{2\xi}(\mathbf{0}) \cap \{y_n = 0\}.
\end{align}
For this problem, the $L^\infty$-estimate for $\mathrm{D}\mathbf{z}$ in~\eqref{sup-1} remains valid on $[B_{\xi}(\mathbf{0})]^+$. Collecting all the estimates, we obtain the boundary versions of both~\eqref{ReH-ineq} and~\eqref{Comp-ineq}. This completes the proof.
\end{proof}

\section{Proofs of main regularity results}
\label{sec:proof}

\subsection{A key distributional estimate}

Corresponding to $\mathbf{M}_{\beta}$ defined in~\eqref{Mbeta}, we introduce the following two truncated fractional maximal operators of order $\beta$, with truncated parameter $\rho>0$ as follows
\begin{align*}
\mathbf{M}_{\beta}^{\rho} (f)(y) = \sup_{0<\varrho<\rho} \left(\varrho^{\beta} \fint_{B_{\varrho}(y)}{|f(x)| dx}\right), \quad \mathbf{T}_{\beta}^{\rho} (f)(y) = \sup_{\varrho\ge \rho}\left(\varrho^\beta \fint_{B_{\varrho}(y)}{|f(x)| dx}\right).
\end{align*}

\begin{lemma}\label{lem-cut-off}
Let $f \in L^1_{\mathrm{loc}}(\mathbb{R}^n,\mathbb{R})$, $\beta \in [0,n)$ and $\lambda>0$. Assume that 
\begin{align}\label{cut-off-cond}
\mathbf{M}_{\beta}(f)(x_1) \le \sigma\lambda, \mbox{ for some } x_1 \in B_{\rho}(x_0) \mbox{ and } \sigma \in \left(0,3^{\beta-n}\right).
\end{align}
Then, the following inequality holds
\begin{align}\label{ineq-cut-off}
\left|\left\{\mathbf{M}_{\beta} (f)>\lambda\right\}\cap B_{\rho}(x_0)\right| \le \left|\left\{\mathbf{M}_{\beta}^{\rho} (f_{\Omega_{2\rho}(x_0)}) > \lambda\right\}\cap B_{\rho}(x_0)\right|.
\end{align}
\end{lemma}
\begin{proof}
Let $\upsilon\in B_{\rho}(x_0)$. By the definition of the cut-off fractional maximal operators, one has $\mathbf{M}_{\beta} (f)(\upsilon)=\max\{\mathbf{M}_{\beta}^{\rho} (f)(\upsilon),\mathbf{T}_\beta^\rho (f)(\upsilon)\}$, which yields
\begin{align}\label{est-T}
\left|\left\{\mathbf{M}_{\beta} (f) > \lambda\right\}\cap B_{\rho}(x_0)\right| & \le |\{\mathbf{M}_{\beta}^{\rho} (f) > \lambda\}\cap B_{\rho}(x_0)| \notag \\
& \qquad \qquad + |\{\mathbf{T}_\beta^\rho (f) > \lambda\} \cap B_{\rho}(x_0)|.
\end{align}
For every $\varrho\ge \rho$, we observe that $B_{\varrho}(\upsilon)\subset B_{3\varrho}(x_1)$. It deduces
\begin{align*}
\mathbf{T}_\beta^\rho (f)(\upsilon) &= \sup_{\varrho\ge \rho} \frac{\varrho^\beta}{|B_{\varrho}(\upsilon)|} \int_{B_{\varrho}(\upsilon)}|f(x)| dx \\
& \le 3^{-\beta}\sup_{\varrho\ge \rho} \frac{|B_{3\varrho}(x_1)|}{|B_{\varrho}(\upsilon)|} (3\varrho)^\beta\fint_{B_{3\varrho}(x_1)}|f(x)| dx \\
& \le 3^{n-\beta}	\mathbf{M}_{\beta} (f)(x_1).
\end{align*}
Thanks to~\eqref{cut-off-cond}, one concludes that $|\{\mathbf{T}_\beta^\rho (f) > \lambda\}\cap B_{\rho}(x_0)| = 0$,
which, by~\eqref{est-T}, yields 
\begin{align}\label{est-T-new}
\left|\left\{\mathbf{M}_{\beta} (f) > \lambda\right\}\cap B_{\rho}(x_0)\right| & \le |\{\mathbf{M}_{\beta}^{\rho} (f) > \lambda\}\cap B_{\rho}(x_0)|.
\end{align}
Moreover, it is possible to rewrite
\begin{align*}
\mathbf{M}_{\beta}^{\rho} (f)(\upsilon) = \sup_{0<\varrho< \rho} \left(\varrho^\beta \fint_{B_{\varrho}(\upsilon)}\chi_{\Omega_{2\rho}(x_0)}|f(x)| dx\right) = \mathbf{M}_{\beta}^{\rho} (f_{\Omega_{2\rho}(x_0)})(\upsilon).
\end{align*}
Consequently, we obtain~\eqref{ineq-cut-off} from~\eqref{est-T-new}.
\end{proof}

A key tool in proving our main results is the following covering lemma, which was developed in~\cite{CC1995,CP1998,AM2007}.
\begin{lemma}\label{lem:Vitali}
Let $\Omega$ be a $(\epsilon_0, r_0)$-Reifenberg flat and let $\varepsilon \in (0,1)$. For any measurable sets $\Lambda_1 \subset \Lambda_2 \subset \Omega$ and $R_0 \in (0, r_0]$ satisfying $|\Lambda_1| \le \varepsilon |B_{R_0}(0)|$, suppose that the implication
\begin{align*}
\Omega_{\rho}(x_0) \not\subset \Lambda_2 \implies |B_{\rho}(x_0)\cap \Lambda_1| \le \varepsilon |B_{\rho}(x_0)|
\end{align*}
holds for every $x_0 \in \Omega$ and $\rho \in (0, R_0]$. 
Consequently, the estimate $|\Lambda_1| \leq C\varepsilon |\Lambda_2|$ holds for some $C > 0$ independent of $\varepsilon$ and $R_0$.
\end{lemma}

\begin{theorem}\label{theo-LV}
Let $\beta \in [0,n)$, $\mathbf{F} \in L^p(\Omega;\mathbb{C}^{N \times n})$, $\mathbf{g} \in W^{1,p}(\Omega;\mathbb{C}^{N})$ and $\mathbf{u} \in \mathbf{g} + W_0^{1,p}(\Omega;\mathbb{C}^{N})$ be a weak solution to~\eqref{eq-main} under assumptions of Theorem~\ref{theo-exist}. Then, for every $\varepsilon \in (0,1)$, there exist constants 
\begin{align}\label{const}
\begin{cases}\sigma=\sigma(\beta,\texttt{data}) \in (0,1), \ d_{\mathrm{BMO}}=d_{\mathrm{BMO}}(\varepsilon,\beta,\texttt{data})>0,\\
\pi_{\varepsilon}=\pi_{\varepsilon}(\varepsilon,d_{\mathrm{BMO}},\beta,\texttt{data})>0, \ \lambda_{0,\varepsilon} = \lambda_{0,\varepsilon}(\varepsilon,d_{\mathrm{BMO}},\beta,\texttt{data})>0,\end{cases}
\end{align}
such that if $[{\alpha}]^{r_0}_{\mathrm{BMO}} \le d_{\mathrm{BMO}}$ and $\Omega$ is $(\epsilon_0,r_0)$-Reifenberg flat for some $0<r_0<\mathrm{diam}(\Omega)$, the following level-set estimate 
\begin{align}\label{LV-ineq}
\left|\left\{\mathbf{M}_{\beta}\left(|\mathrm{D}\mathbf{u}|^{p(\cdot)}\right) > \lambda\right\}\cap \Omega\right| & \le C \varepsilon \left|\left\{\mathbf{M}_{\beta}\left(|\mathrm{D}\mathbf{u}|^{p(\cdot)}\right) > \sigma\lambda\right\}\cap \Omega\right| \notag \\
& \qquad \qquad + \left|\left\{ \mathbf{M}_{\beta}\left(|\mathbf{F}|^{p(\cdot)}  + |\mathrm{D}\mathbf{g}|^{p(\cdot)}\right) > \pi_{\varepsilon}\lambda\right\}\cap \Omega\right|
\end{align}
holds for all $\lambda \ge \lambda_{0,\varepsilon}$.
\end{theorem}
\begin{proof}
First, for simplicity of notation, let us introduce several subsets of $\Omega$ as follows, where the constants in~\eqref{const} are to be determined later
\begin{align}\notag 
\begin{cases}
\Lambda^1_{\lambda} := \left\{\mathbf{M}_{\beta}\left(|\mathrm{D}\mathbf{u}|^{p(\cdot)}\right) > \lambda\right\} \cap \Omega, \\
\Lambda^2_{\lambda,\sigma} := \left\{\mathbf{M}_{\beta}\left(|\mathrm{D}\mathbf{u}|^{p(\cdot)}\right) > \sigma\lambda\right\}\cap \Omega, \\
\mathcal{F}_{\lambda,\pi_{\varepsilon}} := \left\{\mathbf{M}_{\beta}\left(|\mathbf{F}|^{p(\cdot)} + |\mathrm{D}\mathbf{g}|^{p(\cdot)}\right) > \pi_{\varepsilon}\lambda\right\}\cap \Omega, \\ 
\mathcal{G}_{\lambda,\pi_{\varepsilon}} := \Omega \setminus \mathcal{F}_{\lambda,\pi_{\varepsilon}} = \left\{\mathbf{M}_{\beta}\left(|\mathbf{F}|^{p(\cdot)} + |\mathrm{D}\mathbf{g}|^{p(\cdot)}\right) \le \pi_{\varepsilon}\lambda\right\}\cap \Omega.
\end{cases}
\end{align}
With these measurable subsets, the goal inequality~\eqref{LV-ineq} can be equivalent rewritten as
\begin{align}\label{LV-ineq-KK}
|\Lambda^1_{\lambda}| \le C\varepsilon |\Lambda^2_{\lambda,\sigma}| + \left|\mathcal{F}_{\lambda,\pi_{\varepsilon}}\right|.
\end{align}
Observe that $\Lambda^1_{\lambda} = \left(\Lambda^1_{\lambda} \cap \mathcal{G}_{\lambda,\pi_{\varepsilon}}\right) \cup \left(\Lambda^1_{\lambda} \cap \mathcal{F}_{\lambda,\pi_{\varepsilon}}\right)$, which yields $|\Lambda^1_{\lambda}| \le \left|\Lambda^1_{\lambda} \cap \mathcal{G}_{\lambda,\pi_{\varepsilon}}\right| + \left|\mathcal{F}_{\lambda,\pi_{\varepsilon}}\right|$. For this reason, to obtain~\eqref{LV-ineq-KK}, it is sufficient to show that
\begin{align}\label{VW-ineq}
\left|\Lambda^1_{\lambda} \cap \mathcal{G}_{\lambda,\pi_{\varepsilon}}\right| \le C\varepsilon |\Lambda^2_{\lambda,\sigma}|.
\end{align}
We shall prove~\eqref{VW-ineq} by applying Lemma~\ref{lem:Vitali} with $\Lambda_1 = \Lambda^1_{\lambda} \cap \mathcal{G}_{\lambda,\pi_{\varepsilon}}$ and $\Lambda_2 = \Lambda^2_{\lambda,\sigma}$. Indeed, it is easy to see that $\Lambda^1_{\lambda} \cap \mathcal{G}_{\lambda,\pi_{\varepsilon}} \subset \Lambda^1_{\lambda} \subset \Lambda^2_{\lambda,\sigma}$ since $\sigma \in (0,1)$. To apply Lemma~\ref{lem:Vitali}, we need to show that the following two statements are valid
\begin{align}\label{state-1}
|\Lambda^1_{\lambda} \cap \mathcal{G}_{\lambda,\pi_{\varepsilon}}| &\le \varepsilon |B_{R_0}(0)|, \mbox{ for some } R_0 \in (0,r_0], \\
\Omega \cap B_{\rho}(x_0) \not\subset \Lambda^2_{\lambda,\sigma} &\Longrightarrow |B_{\rho}(x_0)\cap \Lambda^1_{\lambda} \cap \mathcal{G}_{\lambda,\pi_{\varepsilon}}| < \varepsilon |B_{\rho}(x_0)|, \label{state-2}
\end{align}
for all $x_0 \in \Omega$ and $\rho \in (0,R_0]$. For the sake of clarity, this process is divided into the following steps, corresponding to the verification of the two aforementioned statements.\\

\textit{Step 1.} We now verify the first statement~\eqref{state-1}. Let us fix $R_0 = r_0/8$ and assume that $\Lambda^1_{\lambda} \cap \mathcal{G}_{\lambda,\pi_{\varepsilon}} \neq \emptyset$. Thus, by the definition of $\mathbf{M}_{\beta}$ in~\eqref{Mbeta},  there exists $\nu_1\in\Omega$ such that
\begin{align}\notag
\sup_{\rho>0} \rho^{\beta} \fint_{B_{\rho}(\nu_1)} \left(|\mathbf{F}|^{p(x)} + |\mathrm{D}\mathbf{g}|^{p(x)}\right)  dx\le \pi_{\varepsilon}\lambda.
\end{align}
Covering $\Omega$ by the ball $B_{2\mathrm{diam}(\Omega)}(\nu_1)$, it yields
\begin{align}\label{3.15}
\int_{\Omega} \left(|\mathbf{F}|^{p(x)} + |\mathrm{D}\mathbf{g}|^{p(x)}\right) dx \le [\mathrm{diam}(\Omega)]^{-\beta} \left|B_{2\mathrm{diam}(\Omega)}(\nu_1)\right| \pi_{\varepsilon}\lambda.
\end{align} 
On the other hand, we recall to the boundedness property of fractional maximal operators in Lebesgue spaces, which can be found in the literature, such as~\cite{PNJDE}. It is stated that the following weak-type inequality
\begin{align}\label{lem:bound-M-beta}
\sup_{\tau>0} \tau \left|\left\{\mathbf{M}_{\beta}(f)>\tau\right\}\right|^{\frac{n-\beta}{n}} \le C \int_{\mathbb{R}^n}|f(x)| dx
\end{align}
holds for any $f \in L^{1}(\mathbb{R}^n)$, where the constant $C$ only depends on $n$ and $\beta$. By applying inequalities~\eqref{lem:bound-M-beta} and~\eqref{eq-global}, one gets
\begin{align}\label{3.17-AA}
|\Lambda^1_{\lambda} \cap \mathcal{G}_{\lambda,\pi_{\varepsilon}}| & \le  \left(\frac{C}{\lambda} \int_\Omega|\mathrm{D}\mathbf{u}|^{p(x)} dx\right)^{\frac{n}{n-\beta}} \notag \\
&  \le  \left[\frac{C}{\lambda}\int_\Omega{\left(|\mathbf{F}|^{p(x)} + |\mathrm{D}\mathbf{g}|^{p(x)}+ 1\right)dx}\right]^{\frac{n}{n-\beta}}.
\end{align}
Let us now define a good-$\lambda$ as follows
\begin{align}\label{good-lamb}
\lambda_{0,\varepsilon} = \frac{1}{[\mathrm{diam}(\Omega)]^{-\beta} \left|B_{2\mathrm{diam}(\Omega)}(0)\right| \pi_{\varepsilon}}.
\end{align}
From now on, we always assume that $\lambda \ge \lambda_{0,\varepsilon}$. Combining~\eqref{3.15} and~\eqref{3.17-AA}, it yields
\begin{align*}
|\Lambda^1_{\lambda} \cap \mathcal{G}_{\lambda,\pi_{\varepsilon}}| & \le \left[\frac{C}{\lambda}\left([\mathrm{diam}(\Omega)]^{-\beta} \left|B_{2\mathrm{diam}(\Omega)}(0)\right| \pi_{\varepsilon}\lambda + 1\right)\right]^{\frac{n}{n-\beta}} \\
& \le \left[2C[\mathrm{diam}(\Omega)]^{-\beta} \left|B_{2\mathrm{diam}(\Omega)}(0)\right| \pi_{\varepsilon}\right]^{\frac{n}{n-\beta}} \\
& \le C \pi_{\varepsilon}^{\frac{n}{n-\beta}}  \left|B_{\mathrm{diam}(\Omega)}(0)\right| \\
& \le C_1 \pi_{\varepsilon}^{\frac{n}{n-\beta}} \left|B_{R_0}(0)\right|.
\end{align*}
We emphasize that the constant $C_1$ continues to depend only on $n$, $\beta$, and the ratio $\mathrm{diam}(\Omega)/r_0$. Choosing $\pi_{\varepsilon}$ small enough such that $C_1 \pi_{\varepsilon}^{\frac{n}{n-\beta}} \le \varepsilon$ yields~\eqref{state-1}. The proof of Step 1 is complete.\\

\textit{Step 2.} To finish, let us now prove~\eqref{state-2}. For given point $x_0 \in \Omega$ and $\rho \in (0,R_0]$, and let us assume that $\Omega \cap B_{\rho}(x_0) \not\subset \Lambda^2_{\lambda,\sigma}$. Thus, there exists $\nu_2 \in \Omega \cap B_{\rho}(x_0)$ such that
\begin{align}\label{3.19a-new}
\mathbf{M}_{\beta}\left(|\mathrm{D}\mathbf{u}|^{p(\cdot)}\right)(\nu_2) \le \sigma\lambda.
\end{align}
Under assumption~\eqref{3.19a-new}, it allows us to apply Lemma~\ref{lem-cut-off} to get that
\begin{align}\label{3.19-II}
\left|B_{\rho}(x_0)\cap\Lambda^1_{\lambda} \cap \mathcal{G}_{\lambda,\pi_{\varepsilon}}\right| \le \left|\left\{\mathbf{M}_{\beta}^{\rho} \left(|\mathrm{D}\mathbf{u}|^{p(x)}_{\Omega_{2\rho}(x_0)}\right) > \lambda\right\}\cap B_{\rho}(x_0)\right|.
\end{align}
To conclude~\eqref{state-2}, we only need to prove that
\begin{align}\label{3.18}
|B_{\rho}(x_0)\cap\Lambda^1_{\lambda} \cap \mathcal{G}_{\lambda,\pi_{\varepsilon}}| \le \varepsilon |B_{\rho}(x_0)|.	
\end{align}
This inequality is trivial if the set on the left-hand side is empty. So, we can assume that $B_{\rho}(x_0)\cap\Lambda^1_{\lambda} \cap \mathcal{G}_{\lambda,\pi_{\varepsilon}} \neq \emptyset$. Consequently, there exists $\nu_3\in \Omega \cap B_{\rho}(x_0)$ such that
\begin{align}\label{3.19a}
\mathbf{M}_{\beta}\left(|\mathbf{F}|^{p(\cdot)} + |\mathrm{D}\mathbf{g}|^{p(\cdot)}\right)(\nu_3) \le \pi_{\varepsilon}\lambda.
\end{align}
Thanks to Lemma~\ref{lem-comp}, under assumption $(\mathtt{AH})$ for some small constants $d_{\mathrm{BMO}},\epsilon_0,r_0 \in (0,1)$, one can find $\mathbf{z}\in W^{1,p(x)}(\Omega_{4\rho}(x_0);\mathbb{C}^{N})$ satisfying the following gradient estimate
\begin{align}\label{v-Linf}
\sup_{x\in \Omega_{2\rho}(x_0)} |\mathrm{D}\mathbf{z}(x)|^{p(x)} \le C \fint_{\Omega_{16\rho}(x_0)} \left(|\mathrm{D}\mathbf{u}|^{p(x)} + |\mathbf{F}|^{p(x)} + |\mathrm{D}\mathbf{g}|^{p(x)} + 1\right)dx.
\end{align}
Moreover, there exists constants $\vartheta,\hat{\vartheta}\in(0,1)$ such that
\begin{align}\label{u-v-p}
\fint_{\Omega_{4\rho}(x_0)} |\mathrm{D}\mathbf{u}-\mathrm{D}\mathbf{z}|^{p(x)} dx & \le C \left(\delta+\left([{\alpha}]_{\mathrm{BMO}}^{r_0}\right)^{\vartheta} +\kappa^{\hat{\vartheta}}\right) \fint_{\Omega_{16\rho}(x_0)} |\mathrm{D}\mathbf{u}|^{p(x)} dx \notag \\
& \qquad \qquad + C_{\delta,\kappa}\fint_{\Omega_{16\rho}(x_0)} \left(|\mathbf{F}|^{p(x)} + |\mathrm{D}\mathbf{g}|^{p(x)} + 1\right) dx,
\end{align}
for every $\delta \in (0,d_{\mathrm{BMO}})$. Since $\Omega_{16\rho}(x_0) \subset \Omega_{17\rho}(\nu_2)$, inequality~\eqref{3.19a-new} gives us
\begin{align}\label{est-u}
\fint_{\Omega_{16\rho}(x_0)}|\mathrm{D}\mathbf{u}|^{p(x)}dx & \le \frac{|\Omega_{17\rho}(\nu_2)|}{|\Omega_{16\rho}(x_0)|} \fint_{\Omega_{17\rho}(\nu_2)}|\mathrm{D}\mathbf{u}|^{p(x)}dx \notag \\
& \le C \rho^{-\beta}\mathbf{M}_{\beta}\left(|\mathrm{D}\mathbf{u}|^{p(\cdot)}\right)(\nu_2) \notag \\
& \le C\sigma |B_{\rho}(x_0)|^{-\frac{\beta}{n}}\lambda.
\end{align}
We recall that the $(\epsilon_0,r_0)$-Reifenberg flat assumption ensures that the ratio $\frac{\vert{}\Omega_{17\rho}(\nu_2)\vert{}}{\vert{}\Omega_{16\rho}(x_0)\vert{}}$ is comparable to the ratio of the corresponding balls. Similarly, inequality~\eqref{3.19a} implies to
\begin{align}\notag
\fint_{\Omega_{16\rho}(x_0)}\left(|\mathbf{F}|^{p(x)} + |\mathrm{D}\mathbf{g}|^{p(x)}\right)dx &\le C \rho^{-\beta}\mathbf{M}_{\beta}\left(|\mathbf{F}|^{p(\cdot)} + |\mathrm{D}\mathbf{g}|^{p(\cdot)}\right)(\nu_3)  \\
&\le C\pi_{\varepsilon} |B_{\rho}(x_0)|^{-\frac{\beta}{n}}\lambda.\notag
\end{align}
Moreover, the choice of $\lambda_{0,\varepsilon}$ in~\eqref{good-lamb} ensures that 
\begin{align}\notag
1 \le C\pi_{\varepsilon} \left|B_{\rho}(x_0)\right|^{- \frac{\beta}{n}}  \lambda_{0,\varepsilon} \le C \pi_{\varepsilon} \left|B_{\rho}(x_0)\right|^{- \frac{\beta}{n}} \lambda,
\end{align}
which yields
 \begin{align}\label{est-F}
\fint_{\Omega_{16\rho}(x_0)}\left(|\mathbf{F}|^{p(x)} + |\mathrm{D}\mathbf{g}|^{p(x)} + 1\right)dx \le C\pi_{\varepsilon} |B_{\rho}(x_0)|^{-\frac{\beta}{n}}\lambda.
\end{align}
We emphasize that the condition $\lambda \ge \lambda_{0,\varepsilon}$ is standing throughout. Replacing~\eqref{est-u} and~\eqref{est-F} into~\eqref{v-Linf} and~\eqref{u-v-p} in turn yields the following two estimates
\begin{align}\label{z-Linf-new}
\sup_{x\in \Omega_{2\rho}(x_0)} |\mathrm{D}\mathbf{z}(x)|^{p(x)} \le C\left(\sigma + \pi_{\varepsilon}\right) |B_{\rho}(x_0)|^{-\frac{\beta}{n}}\lambda,
\end{align}
and
\begin{align}\label{u-v-p-new}
\fint_{\Omega_{4\rho}(x_0)} |\mathrm{D}\mathbf{u}-\mathrm{D}\mathbf{z}|^{p(x)} dx \le \Bigg[C\left(\delta+\left([{\alpha}]_{\mathrm{BMO}}^{r_0}\right)^{\vartheta} +\kappa^{\hat{\vartheta}}\right) \sigma + C_{\delta,\kappa} \pi_{\varepsilon} \Bigg] |B_{\rho}(x_0)|^{-\frac{\beta}{n}}\lambda.
\end{align}
Since $|\mathrm{D}\mathbf{u}|^{p(x)}\le 2^{p_{M}-1}\left(|\mathrm{D}\mathbf{u}-\mathrm{D}\mathbf{z}|^{p(x)}+|\mathrm{D}\mathbf{z}|^{p(x)}\right)$, it yields
\begin{align*}
\mathbf{M}_{\beta}^{\rho} \left(|\mathrm{D}\mathbf{u}|^{p(x)}_{\Omega_{2\rho}(x_0)}\right)\le 2^{p_{M}-1}\left[\mathbf{M}_{\beta}^{\rho} \left(|\mathrm{D}\mathbf{u}-\mathrm{D}\mathbf{z}|^{p(x)}_{\Omega_{2\rho}(x_0)}\right) + \mathbf{M}_{\beta}^{\rho} \left(|\mathrm{D}\mathbf{z}|^{p(x)}_{\Omega_{2\rho}(x_0)}\right)\right].
\end{align*}
Combining this inequality with~\eqref{3.19-II}, we have
\begin{align}\label{3.34-x}
\left|B_{\rho}(x_0)\cap\Lambda^1_{\lambda} \cap \mathcal{G}_{\lambda,\pi_{\varepsilon}}\right| & \le \left|\left\{\mathbf{M}_{\beta}^{\rho} \left(|\mathrm{D}\mathbf{z}|^{p(x)}_{\Omega_{2\rho}(x_0)}\right) > 2^{-p_{M}}\lambda\right\} \cap B_{\rho}(x_0)\right|  \notag \\
& \qquad \qquad + \left|\left\{\mathbf{M}_{\beta}^{\rho} \left(|\mathrm{D}\mathbf{u}-\mathrm{D}\mathbf{z}|^{p(x)}_{\Omega_{2\rho}(x_0)}\right) > 2^{-p_{M}}\lambda\right\}\cap B_{\rho}(x_0)\right| \notag \\
& =: \mathbb{J}_0 +  \mathbb{J}.
\end{align}
For every $\upsilon\in B_{\rho}(x_0)$, we have $B_{\varrho}(\upsilon) \subset B_{2\rho}(x_0)$ for each $0<\varrho < \rho$, which allows us to present
\begin{align*}
\mathbf{M}_{\beta}^{\rho} \left(|\mathrm{D}\mathbf{z}|^{p(x)}_{\Omega_{2\rho}(x_0)}\right)(\upsilon) & = \sup_{0<\varrho< \rho}\varrho^\beta \fint_{B_{\varrho}(\upsilon)}\chi_{\Omega_{2\rho}(x_0)}|\mathrm{D}\mathbf{z}|^{p(x)} dx.
\end{align*}
By~\eqref{z-Linf-new} with small values of $\sigma$ and $\pi_{\varepsilon}$, one obtains
\begin{align*}
\mathbf{M}_{\beta}^{\rho} \left(|\mathrm{D}\mathbf{z}|^{p(x)}_{\Omega_{2\rho}(x_0)}\right)(\upsilon) & \le \rho^\beta	\sup_{x \in \Omega_{2\rho}(x_0)} |\mathrm{D}\mathbf{z}(x)|^{p(x)} \\
& \le  C\left(\sigma + \pi_{\varepsilon}\right) \rho^\beta |B_{\rho}(x_0)|^{-\frac{\beta}{n}}\lambda \\
& \le  C_2\left(\sigma + \pi_{\varepsilon}\right) \lambda \\
& \le 2^{-p_{M}} \lambda,
\end{align*}
where the constant $C_2$ depends only on $\mathtt{data}$. For this reason, we conclude that
\begin{align*}
\mathbb{J}_0 = \left|\left\{\mathbf{M}_{\beta}^{\rho} \left(|\mathrm{D}\mathbf{z}|^{p(x)}_{\Omega_{2\rho}(x_0)}\right) > 2^{-p_{M}}\lambda\right\} \cap B_{\rho}(x_0)\right| = 0.
\end{align*}
On the other hand, we apply~\eqref{lem:bound-M-beta} to estimate the term $\mathbb{J}$ in~\eqref{3.34-x}. By~\eqref{u-v-p-new}, it deduces
\begin{align}\label{3.41}
\left|B_{\rho}(x_0)\cap\Lambda^1_{\lambda} \cap \mathcal{G}_{\lambda,\pi_{\varepsilon}}\right| & \le \left|\left\{\mathbf{M}_{\beta}^{\rho} \left(|\mathrm{D}\mathbf{u}-\mathrm{D}\mathbf{z}|^{p(x)}_{\Omega_{2\rho}(x_0)}\right) > 2^{-p_{M}}\lambda\right\}\right| \notag \\ 
& \le \left( \frac{C |B_{\rho}(x_0)|}{2^{-p_{M}}\lambda}\fint_{\Omega_{2\rho}(x_0)}|\mathrm{D}\mathbf{u}-\mathrm{D}\mathbf{z}|^{p(x)} dx\right)^{\frac{n}{n-\beta}} \notag \\
& \le \Bigg[C_3\left(\delta+\left([{\alpha}]_{\mathrm{BMO}}^{r_0}\right)^{\vartheta} +\kappa^{\hat{\vartheta}}\right) \sigma + C_{\delta,\kappa} \pi_{\varepsilon} \Bigg]^\frac{n}{n-\beta}|B_{\rho}(x_0)|.
\end{align}
The conclusion of~\eqref{3.18} can be implied from~\eqref{3.41} by choosing $\delta, \kappa, [{\alpha}]_{\mathrm{BMO}}^{r_0}$ and $\pi_{\varepsilon}$ small enough such that 
\begin{align*}
\Bigg[C_3\left(\delta+\left([{\alpha}]_{\mathrm{BMO}}^{r_0}\right)^{\vartheta} +\kappa^{\hat{\vartheta}}\right) \sigma + C_{\delta,\kappa} \pi_{\varepsilon} \Bigg]^\frac{n}{n-\beta} \le \varepsilon.
\end{align*}
The proof is now complete.
\end{proof}

\subsection{Proof of Theorem~\ref{theo-CZ-Lp}}

\begin{proof} 
Let $\varepsilon\in(0,1)$, by Theorem~\ref{theo-LV} with $\beta=0$, we obtain a key level-set inequality under assumption $(\mathtt{AH})$. In other words, one can find constants $d_{\mathrm{BMO}},\epsilon_0,\kappa>0$, depending only on $\varepsilon$ and $\texttt{data}$ (see~\eqref{const}), such that if $p$ satisfies the log-H\"older condition~\eqref{eq-log-holder}-\eqref{eq-kappa} with this $\kappa$, $\Omega$ is $(\epsilon_0,r_0)$-Reifenberg flat for some $0<r_0<\mathrm{diam}(\Omega)$, and ${\alpha}$ satisfies~\eqref{eq:BMO} with the pair $(d_{\mathrm{BMO}},r_0)$, then the following inequality holds:
\begin{align}\label{CZ-Lp-est1}
\left|\left\{\mathbf{M}\left(|\mathrm{D}\mathbf{u}|^{p(\cdot)}\right) > \lambda\right\}\cap \Omega\right| & \le C \varepsilon \left|\left\{\mathbf{M}\left(|\mathrm{D}\mathbf{u}|^{p(\cdot)}\right) > \sigma\lambda\right\}\cap \Omega\right| \notag \\
& \qquad \qquad + \left|\left\{ \mathbf{M}\left(|\mathbf{F}|^{p(\cdot)}  + |\mathrm{D}\mathbf{g}|^{p(\cdot)}\right) > \pi_{\varepsilon}\lambda\right\}\cap \Omega\right|
\end{align}
holds for any $\lambda \ge \lambda_{0,\varepsilon}$. Let us fix $\gamma >1$. For every $k>0$, multiplying both sides of~\eqref{CZ-Lp-est1} by $\gamma \lambda^{\gamma-1}$ and and integrating with respect to $\lambda$ over $(\lambda_{0,\varepsilon},\lambda_{0,\varepsilon} + k)$, one obtains
\begin{align}\notag
\int_{\lambda_{0,\varepsilon}}^{\lambda_{0,\varepsilon} + k} \gamma \lambda^{\gamma-1} & \left|\left\{\mathbf{M}\left(|\mathrm{D}\mathbf{u}|^{p(\cdot)}\right) > \lambda\right\}\cap \Omega\right| d\lambda \notag \\
& \le C \varepsilon \int_{\lambda_{0,\varepsilon}}^{\lambda_{0,\varepsilon} + k} \gamma \lambda^{\gamma-1}\left|\left\{\mathbf{M}\left(|\mathrm{D}\mathbf{u}|^{p(\cdot)}\right) > \sigma\lambda\right\}\cap \Omega\right| d\lambda \notag \\
& \qquad \qquad + \int_{\lambda_{0,\varepsilon}}^{\lambda_{0,\varepsilon} + k} \gamma \lambda^{\gamma-1} \left|\left\{\mathbf{M}\left(|\mathbf{F}|^{p(\cdot)}  + |\mathrm{D}\mathbf{g}|^{p(\cdot)}\right) > \pi_{\varepsilon}\lambda\right\}\cap \Omega\right| d\lambda. \notag
\end{align}
By a change of variables and, if necessary, an extension of the integration interval, we obtain\begin{align}\notag
\int_{0}^{\lambda_{0,\varepsilon} + k} \gamma \lambda^{\gamma-1} & \left|\left\{\mathbf{M}\left(|\mathrm{D}\mathbf{u}|^{p(\cdot)}\right) > \lambda\right\}\cap \Omega\right| d\lambda \notag \\
& \le \lambda_{0,\varepsilon} |\Omega| + C \sigma^{-\gamma} \varepsilon  \int_{0}^{\lambda_{0,\varepsilon} + k} \gamma \lambda^{\gamma-1}\left|\left\{\mathbf{M}\left(|\mathrm{D}\mathbf{u}|^{p(\cdot)}\right) > \lambda\right\}\cap \Omega\right| d\lambda \notag  \\
& \qquad \qquad + \pi_{\varepsilon}^{-\gamma}\int_{0}^{\infty} \gamma \lambda^{\gamma-1} \left|\left\{\mathbf{M}\left(|\mathbf{F}|^{p(\cdot)}  + |\mathrm{D}\mathbf{g}|^{p(\cdot)}\right) > \lambda\right\}\cap \Omega\right| d\lambda,\notag
\end{align}
which yields that
\begin{align}\notag
\left(1 - C \sigma^{-\gamma} \varepsilon \right) & \int_{0}^{\lambda_{0,\varepsilon} + k} \gamma \lambda^{\gamma-1} \left|\left\{\mathbf{M}\left(|\mathrm{D}\mathbf{u}|^{p(\cdot)}\right) > \lambda\right\}\cap \Omega\right| d\lambda \notag \\
& \le \lambda_{0,\varepsilon} |\Omega| + \pi_{\varepsilon}^{-\gamma}\int_{0}^{\infty} \gamma \lambda^{\gamma-1} \left|\left\{\mathbf{M}\left(|\mathbf{F}|^{p(\cdot)}  + |\mathrm{D}\mathbf{g}|^{p(\cdot)}\right) > \lambda\right\}\cap \Omega\right| d\lambda.\label{CZ-Lp-est2}
\end{align}
Since $\sigma$ does not depend on $\varepsilon$, we may choose $\varepsilon=\varepsilon(\gamma,\texttt{data})>0$ so that $1 - C \sigma^{-\gamma} \varepsilon = \frac{1}{2}$ in~\eqref{CZ-Lp-est2}. As the left-hand side of~\eqref{CZ-Lp-est2} is finite for each $k$, the corresponding term can be absorbed. Letting $k\to\infty$ and using the monotone convergence theorem, we obtain
\begin{align}\notag
\int_{0}^{\infty} \gamma \lambda^{\gamma-1} & \left|\left\{\mathbf{M}\left(|\mathrm{D}\mathbf{u}|^{p(\cdot)}\right) > \lambda\right\}\cap \Omega\right| d\lambda \notag \\
& \le C\left(1 + \int_{0}^{\infty} \gamma \lambda^{\gamma-1} \left|\left\{\mathbf{M}\left(|\mathbf{F}|^{p(\cdot)}  + |\mathrm{D}\mathbf{g}|^{p(\cdot)}\right) > \lambda\right\}\cap \Omega\right| d\lambda\right).\label{CZ-Lp-est3}
\end{align}
Thanks to Fubini-Tonelli's theorem, it is easy to verify
\begin{align}\label{int-Phi}
\int_{\Omega} |f(x)|^{\gamma} dx =  \int_{0}^{\infty} \gamma \lambda^{\gamma-1} \left|\left\{|f|> \lambda\right\}\cap \Omega\right| d\lambda.
\end{align}
By the layer-cake representation~\eqref{int-Phi}, inequality~\eqref{CZ-Lp-est3} can be rewritten as
\begin{align}
\int_{\Omega} \left[\mathbf{M}\left(|\mathrm{D}\mathbf{u}|^{p(x)}\right)\right]^{\gamma} dx \le C\left(1 + \int_{\Omega} \left[\mathbf{M}\left(|\mathbf{F}|^{p(x)}  + |\mathrm{D}\mathbf{g}|^{p(x)}\right)\right]^{\gamma} dx\right),\notag
\end{align}
which leads to the desired estimate~\eqref{CZ-Lp} by applying the standard boundedness of $\mathbf{M}$ in $L^{\gamma}(\Omega)$. The proof is complete.
\end{proof}

\subsection{Proof of Theorem~\ref{theo-CZ-Orlicz}}

\begin{proof} 
Given $\varepsilon \in (0,1)$ and $\beta\in[0,n)$. Thanks to Theorem~\ref{theo-LV}, we obtain the level-set inequality~\eqref{LV-ineq} under assumption $(\mathtt{AH})$. More precisely, there exist $d_{\mathrm{BMO}},\epsilon_0,\kappa>0$, depending only on $\varepsilon$, $\beta$ and $\texttt{data}$ (see~\eqref{const}), such that if $p$ satisfies the log-H\"older condition~\eqref{eq-log-holder}-\eqref{eq-kappa} with this $\kappa$, $\Omega$ is $(\epsilon_0,r_0)$-Reifenberg flat for some $0<r_0<\mathrm{diam}(\Omega)$, and ${\alpha}$ satisfies~\eqref{eq:BMO} with the pair $(d_{\mathrm{BMO}},r_0)$, then the following inequality 
\begin{align}\label{LV-CZ-est}
\left|\left\{\mathbf{M}_{\beta}\big(|\mathrm{D}\mathbf{u}|^{p(\cdot)}\big) > \lambda\right\}\cap \Omega\right| & \le C \varepsilon \left|\left\{\frac{1}{\sigma}\mathbf{M}_{\beta}\big(|\mathrm{D}\mathbf{u}|^{p(\cdot)}\big) > \lambda\right\}\cap \Omega\right| \notag \\
& \qquad \qquad + \left|\left\{\frac{1}{\pi_{\varepsilon}} \mathbf{M}_{\beta}\big(|\mathbf{F}|^{p(\cdot)}  + |\mathrm{D}\mathbf{g}|^{p(\cdot)}\big) > \lambda\right\}\cap \Omega\right|
\end{align}
holds for any $\lambda \ge \lambda_{0,\varepsilon}$.  The assumptions on $\mathcal{H}$ (strictly increasing, continuous, $\mathcal{H}(0)=0$ and $\mathcal{H}(\tau)\to\infty$) imply that $\mathcal{H}$ is an increasing bijection on $[0,\infty)$. Replacing $\lambda$ by $\mathcal{H}^{-1}(\tau)$ in~\eqref{LV-CZ-est}, we obtain, for every $\tau\ge\tau_{\varepsilon}:=\mathcal{H}(\lambda_{0,\varepsilon})$, let us replace $\lambda$ by $\mathcal{H}^{-1}(\tau)$ in~\eqref{LV-CZ-est}, one obtains
\begin{align}\label{LV-CZ-est-2}
\left|\left\{\mathcal{H}\left(\mathbf{M}_{\beta}\big(|\mathrm{D}\mathbf{u}|^{p(\cdot)}\big)\right) > \tau\right\}\cap \Omega\right| & \le C \varepsilon \left|\left\{\mathcal{H}\left(\frac{1}{\sigma}\mathbf{M}_{\beta}\big(|\mathrm{D}\mathbf{u}|^{p(\cdot)}\big)\right) > \tau\right\}\cap \Omega\right| \notag \\
& \qquad \qquad + \left|\left\{ \mathcal{H}\left(\frac{1}{\pi_{\varepsilon}} \mathbf{M}_{\beta}\big(|\mathbf{F}|^{p(\cdot)}  + |\mathrm{D}\mathbf{g}|^{p(\cdot)}\big)\right) > \tau\right\}\cap \Omega\right|.
\end{align}
Since $\sigma \in (0,1)$, one can find a unique integer $j \ge 1$ determined by $j = \lceil \log_2(1/\sigma) \rceil$ such that $2^j-1 < {1}/{\sigma} \le 2^j$. Thus, the doubling-property of $\mathcal{H}$ in~\eqref{Phi-cond} gives us
\begin{align*}
\mathcal{H}\left(\frac{\tau}{\sigma}\right) \le \mathcal{H}\left(2^{j} \tau\right) \le c_{\mathcal{H}}^j  \mathcal{H}\left(\tau\right) \le c_{\mathcal{H}}^{\log_2(1/\sigma) + 1} \mathcal{H}\left(\tau\right), \mbox{ for every } \tau \ge 0.
\end{align*}
Applying this inequality to estimate the $\mathtt{RHS}$ of~\eqref{LV-CZ-est-2}, we obtain
\begin{align}\label{LV-CZ-est-3}
& \left|\left\{\mathcal{H}\left(\mathbf{M}_{\beta}\big(|\mathrm{D}\mathbf{u}|^{p(\cdot)}\big)\right) > \tau\right\}\cap \Omega\right|  \le C \varepsilon \left|\left\{\mathcal{H}\left(\mathbf{M}_{\beta}\big(|\mathrm{D}\mathbf{u}|^{p(\cdot)}\big)\right) > \frac{\tau}{c_{\mathcal{H}}^{\log_2(1/\sigma) + 1}}\right\}\cap \Omega\right| \notag \\
& \qquad \qquad \qquad + \left|\left\{ \mathcal{H}\left(\mathbf{M}_{\beta}\big(|\mathbf{F}|^{p(\cdot)}  + |\mathrm{D}\mathbf{g}|^{p(\cdot)}\big)\right) > \frac{\tau}{c_{\mathcal{H}}^{\log_2(1/\pi_{\varepsilon}) + 1}}\right\}\cap \Omega\right|.
\end{align}
Integrating~\eqref{LV-CZ-est-3} over $(\tau_{\varepsilon}, \tau_{\varepsilon} + k)$ for $k>0$, it yields
\begin{align} 
\int_{\tau_{\varepsilon}}^{\tau_{\varepsilon} + k} & \left|\left\{\mathcal{H}\left(\mathbf{M}_{\beta}\big(|\mathrm{D}\mathbf{u}|^{p(\cdot)}\big)\right) > \tau\right\}\cap \Omega\right|  d\tau \notag \\
&  \le C \varepsilon \int_{\tau_{\varepsilon}}^{\tau_{\varepsilon} + k} \left|\left\{\mathcal{H}\left(\mathbf{M}_{\beta}\big(|\mathrm{D}\mathbf{u}|^{p(\cdot)}\big)\right) > \frac{\tau}{c_{\mathcal{H}}^{\log_2(1/\sigma) + 1}}\right\}\cap \Omega\right| d\tau \notag \\
& \qquad \qquad + \int_{\tau_{\varepsilon}}^{\tau_{\varepsilon} + k} \left|\left\{ \mathcal{H}\left(\mathbf{M}_{\beta}\big(|\mathbf{F}|^{p(\cdot)}  + |\mathrm{D}\mathbf{g}|^{p(\cdot)}\big)\right) > \frac{\tau}{c_{\mathcal{H}}^{\log_2(1/\pi_{\varepsilon}) + 1}}\right\}\cap \Omega\right| d\tau.\notag
\end{align}
Adding the same integral term over $(0, \tau_{\varepsilon})$ to both sides and then changing of variables, one gets
\begin{align}\label{LV-CZ-est-4}
\int_{0}^{\tau_{\varepsilon} + k} & \left|\left\{\mathcal{H}\left(\mathbf{M}_{\beta}\big(|\mathrm{D}\mathbf{u}|^{p(\cdot)}\big)\right) > \tau\right\}\cap \Omega\right|  d\tau \notag \\
&  \le |\Omega| \tau_{\varepsilon} +  C c_{\mathcal{H}}^{\log_2(1/\sigma) + 1} \varepsilon \int_{0}^{\frac{\tau_{\varepsilon}}{c_{\mathcal{H}}^{\log_2(1/\sigma) + 1}} + k} \left|\left\{\mathcal{H}\left(\mathbf{M}_{\beta}\big(|\mathrm{D}\mathbf{u}|^{p(\cdot)}\big)\right) > \tau\right\}\cap \Omega\right| d\tau \notag \\
& \qquad + c_{\mathcal{H}}^{\log_2(1/\pi_{\varepsilon}) + 1} \int_{0}^{\frac{\tau_{\varepsilon}}{c_{\mathcal{H}}^{\log_2(1/\pi_{\varepsilon}) + 1}} + k} \left|\left\{ \mathcal{H}\left(\mathbf{M}_{\beta}\big(|\mathbf{F}|^{p(\cdot)}  + |\mathrm{D}\mathbf{g}|^{p(\cdot)}\big)\right) > \tau\right\}\cap \Omega\right| d\tau \notag \\
&  \le |\Omega| \mathcal{H}(\lambda_{0,\varepsilon}) +  C c_{\mathcal{H}}^{\log_2(1/\sigma) + 1} \varepsilon \int_{0}^{\tau_{\varepsilon} + k} \left|\left\{\mathcal{H}\left(\mathbf{M}_{\beta}\big(|\mathrm{D}\mathbf{u}|^{p(\cdot)}\big)\right) > \tau\right\}\cap \Omega\right| d\tau \notag \\
& \qquad + c_{\mathcal{H}}^{\log_2(1/\pi_{\varepsilon}) + 1} \int_{0}^{\infty} \left|\left\{ \mathcal{H}\left(\mathbf{M}_{\beta}\big(|\mathbf{F}|^{p(\cdot)}  + |\mathrm{D}\mathbf{g}|^{p(\cdot)}\big)\right) > \tau\right\}\cap \Omega\right| d\tau.
\end{align}
Let us choose $\varepsilon = \varepsilon_0 \in (0,1)$ such that $C c_{\mathcal{H}}^{\log_2(1/\sigma) + 1} \varepsilon_0 \le \frac{1}{2}$ in~\eqref{LV-CZ-est-4}, it leads to
\begin{align}\label{LV-CZ-est-5}
\int_{0}^{\tau_{\varepsilon_0} + k} & \left|\left\{\mathcal{H}\left(\mathbf{M}_{\beta}\big(|\mathrm{D}\mathbf{u}|^{p(\cdot)}\big)\right) > \tau\right\}\cap \Omega\right|  d\tau \notag \\
&  \le 2|\Omega| \mathcal{H}(\lambda_{\varepsilon_0}) + 2c_{\mathcal{H}}^{\log_2(1/\pi_{\varepsilon_0}) + 1} \int_{0}^{\infty} \left|\left\{ \mathcal{H}\left(\mathbf{M}_{\beta}\big(|\mathbf{F}|^{p(\cdot)}  + |\mathrm{D}\mathbf{g}|^{p(\cdot)}\big)\right) > \tau\right\}\cap \Omega\right| d\tau.
\end{align}
We complete the proof of~\eqref{CZ-Mbeta-ineq} by letting $k \to \infty$ in~\eqref{LV-CZ-est-5} and then applying~\eqref{int-Phi}, which still holds including $\gamma = 1$.
\end{proof}

\begin{remark}
Theorem~\ref{theo-CZ-Lp} is a special case of Theorem~\ref{theo-CZ-Orlicz}, obtained by choosing $\mathcal{H}(\tau)=\tau^{\gamma}$ for some $\gamma>1$ and setting $\beta=0$.
\end{remark}

\section*{Research funding}
This research is funded by Vietnam National Foundation for Science and Technology Development (NAFOSTED), Grant Number: 101.02-2025.03.

\section*{Conflict of Interest}
The authors declared that they have no conflict of interest.

\section*{Declarations}
Data sharing does not apply to this article as no datasets were generated or analysed during the current study. No generative AI tools were used at any stage of the preparation of this manuscript.

\end{document}